\documentclass[a4paper,11pt,reqno]{amsart}
\usepackage{amsfonts}
\usepackage{amsmath}
\usepackage{tikz}
\usetikzlibrary{shapes.geometric, arrows.meta, positioning, fit, backgrounds}
\usepackage{logicproof}
\usepackage{amssymb, amsthm}
\usepackage{graphicx}
\usepackage{tabularx}
\usepackage{enumitem} 
\usepackage{caption}
\usepackage{capt-of}
\usepackage{booktabs}
\usepackage{float}
\usepackage{multirow,dsfont}
\usepackage{booktabs,subcaption}
\usepackage{siunitx}
\usepackage{amsthm}
\usepackage[dvipsnames]{xcolor}
\usepackage{array}
\usepackage{bm}
\usepackage{centernot
}

\newcommand{\X}{\mathcal X}
\newcommand{\Y}{\mathcal Y}

\newcommand{\Sb}{\mathcal S_2(\mathcal H,\mathcal Y)}

\newcommand{\Cx}{C_{\mathcal X}}

\newcommand{\hC}{\widehat C}

\usepackage{enumitem}
\newcolumntype{L}[1]{>{\raggedright\let\newline\\\arraybackslash\hspace{0pt}}m{#1}}
\newcolumntype{C}[1]{>{\centering\let\newline\\\arraybackslash\hspace{0pt}}m{#1}}
\newcolumntype{R}[1]{>{\raggedleft\let\newline\\\arraybackslash\hspace{0pt}}m{#1}}
\usepackage[symbol]{footmisc}
\usepackage[labelfont=bf,format=plain,justification=raggedright,singlelinecheck=false]{caption}
\usepackage{mathrsfs}
\usepackage[]{mdframed}
\usepackage[colorlinks]{hyperref}
\usepackage{tcolorbox}
\usepackage{adjustbox}
\tcbuselibrary{theorems}
\newtcbtheorem[number within=section]{mytheo}{Note}%
{colback=white!5,colframe=black!35!black,fonttitle=\bfseries}{th}
\numberwithin{equation}{section}

\usepackage[margin=20mm]{geometry}
\usepackage{booktabs}
\usepackage{subcaption}
\usepackage{siunitx}
\usepackage{amsthm}
\theoremstyle{remark}
\newtheorem{remark}{Remark}

\usepackage{algorithm}
\usepackage{algpseudocode}

\usepackage{graphicx}
\usepackage{textgreek}

 {
      \theoremstyle{plain}
      \newtheorem{assumption}{Assumption}
  }
\newtheorem{theorem}{Theorem}[section]
\newtheorem{definition}[theorem]{Definition}

\usepackage{amsthm}

\theoremstyle{remark}
\makeatletter
\def\th@remark{%
  \normalfont % body font
  \thm@headfont{\bfseries} % heading font
  \thm@notefont{\bfseries}%
  \thm@headpunct{.}%
}
\makeatother

\newtheorem{corollary}[theorem]{Corollary}
\newtheorem{proposition}{Proposition}

\newtheorem{lemma}[theorem]{Lemma}

\date{}
\title{Robust Operator Learning via Scalable   Huber Regression}

\begin{document}
\maketitle

\author{}

\maketitle

\begin{center}

\author{ Vaibhav Silmana\textsuperscript{1}, 
S. Sivananthan\textsuperscript{2}
}

\maketitle

\begin{center}

 Department of Mathematics, Indian Institute of Technology Delhi, India 

\textsuperscript{1}: \texttt{vibhusilmana@gmail.com}\\
\textsuperscript{2}: \texttt{siva@maths.iitd.ac.in  }

\end{center}

\end{center}

\begin{abstract}
In this paper, we develop a vector-valued Huber regression framework within the setting of vector-valued reproducing kernel Hilbert spaces (vRKHSs). To address the computational bottleneck of kernel methods, which incur  $O(n^3)$ time complexity for each iteration, we equip our framework with Nystr\"om subsampling, reducing the time complexity to $O(nm^2+m^3)$ per iteration, for $m \ll n$ subsampled points, and establish optimal convergence rates for the resulting Nystr\"om-based estimator alongside its full-kernel counterpart. We further propose an aggregation approach that mitigates the risk of choosing a bad threshold.  The proposed methodology combines the flexibility of vector-valued RKHSs for handling high-dimensional and structured outputs with the robustness of adaptive Huber regression and the scalability of Nystr\"om approximation, yielding an estimator well-suited to noisy and outlier-prone data settings. Moreover, the proposed aggregation approach is supported by convergence guarantees. We validate the proposed method through numerical experiments such as image reconstruction and signal denoising, showing strong empirical performance, robustness, and computational efficiency.
\end{abstract}


\section{Introduction}

Regression analysis lies at the heart of statistical learning, with the goal of recovering the functional relationship between an input variable and a response from observed data. The overwhelming majority of classical regression methods, including kernel ridge regression (KRR), are built on the square loss function. Its popularity stems largely from analytical tractability: the square loss admits closed-form solutions, which makes it reliable across a wide range of regression frameworks. Although estimators based on the square loss have been studied extensively in the literature, they are well known to be sensitive to outliers.  Because the square loss penalizes large residuals quadratically, a single corrupted observation can exert disproportionate influence on the fitted estimator, resulting in severely biased predictions. This lack of robustness is a serious practical concern, since real-world data collected from sensors, financial markets, biomedical experiments, and large-scale automated pipelines are routinely contaminated by outliers or measurement errors that KRR is unable to handle.

Robust loss functions that temper the influence of large residuals have long been studied in the statistics literature, and among these, the Huber loss, introduced by Huber~\cite{Huber_1964,hubber_1973}, is the focus of this paper, owing to its hybrid behavior: it behaves quadratically for small residuals, thereby retaining the statistical efficiency of least squares near the bulk of the data, but transitions to a linear penalty beyond a threshold parameter $\sigma$, which caps the influence of large or outlying residuals. However, the existing theoretical and algorithmic developments on Huber regression have been confined almost exclusively to the scalar-valued setting, where the response variable is a single real number. Three recent works study kernel-based Huber regression in an RKHS but differ in their moment and capacity assumptions. Wang et al.~\cite{Huber_semisupervised} assume a Bernstein-type (light-tailed) moment condition together with H\"older's source condition, and show that Tikhonov regularization with additional unlabeled (semi-supervised) data can recover the minimax convergence rate  in the misspecified regime. Tong and Ng~\cite{HUBERANA} relax this to a weak moment condition  but additionally impose an eigenvalue-decay capacity assumption  on the kernel, along with H\"older's source condition, deriving capacity-\emph{dependent} convergence rates for an Ivanov-regularized (norm-constrained) estimator. Tong~\cite{huberacha} instead retains the weak moment condition and H\"older's source condition, but drops the capacity assumption entirely, using a leave-one-out stability analysis of the Tikhonov-regularized estimator to obtain capacity-independent rates under a symmetry assumption on the conditional distribution, which reduce to the minimax-optimal rate  in the finite-variance case.

 In all three works, the entire sample is drawn independently from a single distribution whose conditional tails are controlled through a moment condition (Bernstein-type in~\cite{Huber_semisupervised}, weak in~\cite{HUBERANA,huberacha}), and the target is the regression function of this sampling distribution. Gross outliers, that is, observations that do not follow the data-generating distribution at all, are therefore not covered by these analyses: the target is then the regression function of the uncontaminated distribution, and the outliers need not satisfy any moment condition. For scalar-valued outputs, convergence rates in the presence of such outliers have been obtained for regularized empirical risk minimizers in RKHSs when the labels are corrupted by malicious outliers~\cite{chinot2020erm}, and, more recently, for kernel-based adaptive Huber regression, including a random-feature approximation~\cite{liu2026kernel}. Here, we analyze Huber regression in the vector-valued setting when the sample of size
$n$ is a mixture of $n'$ clean observations, drawn independently from the data-generating
distribution $\rho$, and $n''=n-n'$ outliers. No moment, boundedness, symmetry or
independence assumption is imposed on the outliers: they need not follow a common
distribution and may even depend on the clean observations. We compare the Huber and Nystr\"om estimators
with their (unobservable) counterparts built from the clean part alone. To the best of our knowledge, this is the first convergence analysis of Huber regression in the presence of arbitrary outliers in the vector-valued RKHS setting.

In Huber regression, the threshold $\sigma$ plays a crucial role: it determines which
samples are down-weighted as outliers and which contribute fully to the loss. As
illustrated in Figure~\ref{fig:sigma_sensitivity}, selecting this threshold is delicate:
too small a value discards useful signal, while too large a value fails to suppress
outliers, and a poor choice in either direction visibly degrades the fit. The most common
way of setting $\sigma$ is the median absolute deviation (MAD) rule
\cite{MAD_HAMPEL}, which estimates the scale of the noise; i.e., given residuals $r_1,\dots,r_n$, it computes
\begin{equation*}
  \mathrm{MAD} = c \cdot \mathrm{med}_{i} \, \bigl| r_i - \mathrm{med}_{j} \, r_j \bigr| ,
\end{equation*}
where $c \approx 1.4826$ rescales the statistic so that it is consistent with the standard
deviation under Gaussian noise. Because it relies on medians rather than means, the
resulting estimate is itself insensitive to a moderate fraction of large residuals, and the
threshold is then set to $\sigma = \mathrm{MAD}$ or a multiple of it. Widespread as
it is, however, it returns a single threshold, with no guarantee that the
corresponding predictor is close to the best one that the family of thresholds can offer.

The vRKHS framework has been well developed for  least squares regression, to handle settings where the response is naturally vector-valued or even infinite-dimensional: functional data analysis, image and signal reconstruction, and multivariate time series forecasting all require estimators that can simultaneously predict several correlated output coordinates, or an entire function, rather than a single scalar (see \cite{VRKHS_REF}, \cite{rastogi2017optimal}, \cite{meunier2024optimal}). In particular, \cite{rastogi2017optimal} established optimal convergence rates for Tikhonov regularization and more general regularization schemes under general source condition, in the setting of trace-class operator-valued kernels, thus generalizing the classical scalar-valued theory to the vector-valued case. Building on this line of work, \cite{meunier2024optimal} developed a unified theoretical framework for vector-valued regularization methods that accommodates both the well-specified and misspecified regimes; within this framework, they derived optimal convergence rates for general multiplicative kernels under interpolation-space conditions expressed in the $\gamma$-norm. Collectively, these contributions highlight the suitability of the vRKHS framework for learning problems---such as multi-task regression and functional data analysis---in which the output space is inherently high- or infinite-dimensional. However, all of these developments are confined to the   square loss, and none of them addresses the Huber loss or its robustness properties in the vector-valued setting.

An obstacle to deploying kernel-based vector-valued estimators, whether built on
the square loss or the Huber loss, is computational cost. The representer
theorem reduces the search over the vRKHS to a finite-dimensional problem
governed by the $n \times n$ scalar Gram matrix, but forming and inverting this
matrix requires $\mathcal{O}(n^{2})$ memory and $\mathcal{O}(n^{3})$
time~\cite{meunier2024optimal}. Such a cost renders full-kernel estimators
infeasible once $n$ reaches the tens of thousands, which is precisely the regime
in which functional and image-valued outputs, such as signals, spectrograms,
images and tomographic reconstructions, are most naturally collected.
The burden is markedly heavier for Huber regression. In kernel ridge regression
(KRR) the system matrix $\textbf{K} + \lambda n I_n$ is fixed, so the cubic cost is
incurred only once: the matrix is inverted a single time. The Huber estimator,
by contrast, admits no closed form and must be computed by iteratively
reweighted least squares, in which the weight matrix $W^{(t)}$ is updated from
the current residuals at every pass. Since the system matrix
$W^{(t)} \textbf{K} + 2 \lambda n I_n$ changes with each update, no inverse can be carried
across iterations and the full $\mathcal{O}(n^{3})$ inversion must be repeated
at every pass, yielding $\mathcal{O}(p n^{3})$ for $p$ iterations.
Several strategies have been proposed to mitigate this bottleneck for KRR. These
include distributed learning
approaches~\cite{Distributed_learning,Distributed_1}, which partition the data
across multiple machines while retaining statistical optimality, and greedy
subset-selection methods~\cite{greedy}. \emph{Nystr\"om
subsampling}~\cite{less_is_more}, in turn, builds the estimator from a low-rank
approximation of the kernel based on $m \ll n$ subsampled points, reducing the
time complexity to $\mathcal{O}(nm^{2} + m^{3})$ and the memory complexity to
$\mathcal{O}(nm)$. In this paper we pursue the Nystr\"om approach for Huber
regression. The resulting estimator attains a time complexity of
$\mathcal{O}(p n m^{2})$ and a memory complexity of $\mathcal{O}(nm)$.

The theoretical analysis of Nystr\"om subsampling has, however, been developed almost exclusively for the square loss in the scalar- or finite-dimensional-output regression setting. Rudi et al.~\cite{less_is_more} were the first to establish minimax-optimal convergence rates, under classical H\"older-type source conditions. This result was later extended by Myleiko et al.~\cite{Myleiko2019RegularizedNS} to the broader splitting class of index functions under adaptive regularization, and by Lu et al.~\cite{shuai_lu} to the operator-monotone class in the misspecified setting, where the target function is not required to lie within the RKHS.  Recent work \cite{op:Nystrom} extends the Nystr\"om analysis to the vector-valued (vRKHS) least-squares setting, establishing minimax-optimal rates for functional and operator-valued outputs under general source conditions characterized by index functions, which subsume the H\"older, operator-monotone, and splitting classes as special cases. However, no Nystr\"om analysis exists for Huber loss to date, leaving scalable, outlier-robust estimation of functional or high-dimensional responses theoretically unaddressed.

In this paper, we address this gap by developing a vector-valued Huber regression framework
within the vRKHS setting, designed to handle high- and infinite-dimensional outputs while
remaining robust to outliers and heterogeneous noise. Since kernel methods
incur memory costs that scale quadratically and time costs that scale cubically with the
sample size, we further equip our framework with \emph{Nystr\"om subsampling}, which
constructs the estimator from a low-rank approximation of the kernel based on $m \ll n$
subsampled points. This reduces the time  and memory complexity significantly, allowing our robust, Huber-based estimator to scale to large, high- or
infinite-dimensional output datasets without sacrificing statistical accuracy. Beyond
extending the classical Huber loss to the vector-valued setting, we introduce an
\emph{adaptive aggregation} scheme that removes the need to commit to a single threshold.
We train a family of predictors, each with a threshold obtained as a scalar multiple of the
MAD value, and combine them into a single aggregated estimator that draws on the strengths
of all of them simultaneously. The scheme can thus be seen as an improvement over MAD-based
calibration: our numerical experiments show that it matches, or comes close to, the
performance of the best threshold-specific predictor selected by an oracle.

\vspace{0.3em}
Our contributions can be summarized as follows.

\begin{itemize}
  \item We formulate the regularized Huber regression estimator in the vector-valued RKHS setting, allowing for infinite-dimensional or high-dimensional response spaces via operator-valued (scalar multiplicative) kernels.
  \item We introduce a Nystr\"om-subsampled version of this estimator, reducing the time complexity from $O(pn^3)$ to $O(pnm^2)$ and the memory complexity from $O(n^2)$ to $O(nm)$, while accommodating infinite-dimensional outputs.
  \item We propose an adaptive scheme that improves upon MAD-based thresholding, and demonstrate
why aggregating over thresholds outperforms committing to a single calibrated value.
  \item {We analyze the proposed estimators when the sample is a mixture of clean
observations and arbitrary outliers, which need not follow any common distribution,
rather than under moment conditions on a single data-generating distribution as in
\cite{Huber_semisupervised,HUBERANA,huberacha}.} We establish optimal convergence rates for the proposed Huber regression estimator as well as the  Nystr\"om estimator, deriving error bounds under general source conditions characterized by general index functions. We also establish error bounds for an aggregated estimator that combines multiple threshold parameter choices. By comparing the Huber and Nystr\"om
estimators with their counterparts computed from the clean part of the sample, we make
the effect of the outliers explicit.
  \item We conduct numerical experiments to illustrate the effectiveness of the proposed framework, comparing it against kernel ridge regression and against Huber regression with a MAD-calibrated threshold, and show that our aggregated scheme and its Nystr\"om approximation achieve improved robustness, predictive accuracy, and computational efficiency in the presence of outliers. 
\end{itemize}

The remainder of the paper is organized as follows. Section~\ref{sec:preliminaries} reviews the necessary background on vector-valued RKHSs and formally defines the regularized vector-valued Huber regression estimator. Section~\ref{sec:nystrom-huber} develops a Nystr\"om algorithm for the Huber loss. Section~\ref{sec:convergence analysis} establishes error bounds and optimal convergence rates for the proposed Huber estimator in the presence of outliers, and Section~\ref{sec:nystrom-convergence} establishes the corresponding results for the Nystr\"om estimator. Section~\ref{sec:aggregation} introduces an aggregation approach for selecting the threshold parameter and provides theoretical convergence guarantees. Section~\ref{sec:experiments} presents numerical experiments assessing the empirical performance, robustness, and computational efficiency of the proposed method. Proofs of the auxiliary lemmas are deferred to Section~\ref{sec:Auxillary_results}.

\begin{table}[!htbp]
\centering
\small
\renewcommand{\arraystretch}{1.1}
\caption{List of notations}\label{tab:notation}
\begin{tabular}{@{}>{$}c<{$} p{0.70\textwidth}@{}}
\toprule
\multicolumn{1}{@{}c}{Notations} & Description\\
\midrule
% ---------- Setting ----------
\mathcal X,\ \mathcal Y & Input space and output space \\
\rho,\ \rho_{\mathcal X} & Joint distribution on $\mathcal X\times\mathcal Y$ and its marginal on $\mathcal X$\\
n',\ n'' & Sizes of the clean and the contaminated part of $z$; $n''=|S|$, $n=n'+n''$\\
z',\ S & Clean part of $z$ and (unknown) index set of the outliers\\
m & Number of subsampled points, $m\ll n$\\
\tilde X=\{\tilde x_j\}_{j=1}^m & Points subsampled uniformly from the training inputs $\{x_i\}_{i=1}^n$\\
\tilde{\mathcal Y} & Span of the training outputs, $\operatorname{span}\{y_1,\dots,y_n\}\subseteq\mathcal Y$\\

f^* & Regression function, $f^*(x)=\int y\,d\rho(y\mid x)$\\
\sigma & Threshold parameter of the Huber loss\\
\ell_\sigma(u) & Huber loss: $\|u\|_{\mathcal Y}^2$ if $\|u\|_{\mathcal Y}\le\sigma$, and $2\sigma\|u\|_{\mathcal Y}-\sigma^2$ otherwise\\
\eta_\sigma(u) & Huber weight $\min\{1,\sigma/\|u\|_{\mathcal Y}\}$\\
\lambda & Regularization parameter\\
\mathcal R_{z,\sigma,\lambda}(f) & Regularized empirical Huber risk $\frac1n\sum_{i=1}^n\ell_\sigma(y_i-f(x_i))+\lambda\|f\|_{\mathcal G}^2$\\ % new
L^2(\rho_{\mathcal X},\mathcal Y) & Bochner space of square-integrable $\mathcal Y$-valued functions\\ % new
\addlinespace
% ---------- vRKHS and the Huber estimator ----------
K,\ k & Operator-valued kernel $K(x,t)=k(x,t)\,\mathrm{Id}_{\mathcal Y}$ and scalar kernel $k$\\
\mathcal G & Vector-valued RKHS (vRKHS) induced by $K$\\ % split from the row below
\mathcal H & Scalar-valued RKHS induced by $k$\\
\phi & Feature map, $\phi(x)=k(\cdot,x)\in\mathcal H$\\
\mathcal S_2(\mathcal H,\mathcal Y) & Hilbert--Schmidt operators from $\mathcal H$ to $\mathcal Y$ (isomorphic to $\mathcal G$)\\
\widehat F_{\sigma,\lambda},\ \widehat C_{\sigma,\lambda} & Huber estimator in $\mathcal G$ and its operator, $\widehat F_{\sigma,\lambda}=\widehat C_{\sigma,\lambda}\phi(\cdot)$\\
\widehat C_{\mathcal X},\ \widehat C_{\mathcal Y,\mathcal X} & Empirical covariance and cross-covariance operators of $z$\\
\boldsymbol\alpha & Coefficients $\alpha_j\in\mathcal Y$ of the kernel expansion of the estimator\\ % new
r_i,\ w_i & Residual $y_i-\widehat F_{\sigma,\lambda}(x_i)$ and Huber weight $w_i=2\,\eta_\sigma(r_i)$\\ % new
\mathbf K,\ W & Gram matrix $(k(x_i,x_j))$ and weight matrix $\operatorname{diag}(w_1,\dots,w_n)$\\
p & Number of iterations\\
\addlinespace
% ---------- Nystrom subsampling ----------
 % new
\tilde{\mathcal G}_m & Nystr\"om subspace $\operatorname{span}\{k(\cdot,\tilde x_j)\,h\}$ of $\mathcal G$, with $h\in\operatorname{span}\{y_1,\dots,y_n\}$\\ % new
\mathcal H_m,\ P & Span of the subsampled features $\phi(\tilde x_j)$ and the orthogonal projection onto it\\
\widehat F_{m,\sigma,\lambda},\ \widehat C_{m,\sigma,\lambda} & Nystr\"om Huber estimator and its operator, $\widehat F_{m,\sigma,\lambda}=\widehat C_{m,\sigma,\lambda}P\phi(\cdot)$\\
\mathbf K_{n,m},\ \mathbf K_{m,m} & Matrices $\bigl(k(x_i,\tilde x_j)\bigr)\in\mathbb R^{n\times m}$ and $\bigl(k(\tilde x_i,\tilde x_j)\bigr)\in\mathbb R^{m\times m}$\\
\addlinespace
% ---------- Convergence analysis ----------
C_{\mathcal X} & Covariance operator on $\mathcal H$\\
\kappa,\ M_{\mathcal Y} & Bounds $k(x,x)\le\kappa^2$ for all $x\in\mathcal X$ and $\|y\|_{\mathcal Y}\le M_{\mathcal Y}$ $\rho$-a.s.\\
C_* & Operator of the regression function, $f^*=C_*\phi(\cdot)$\\
\varphi,\ C_o & Index function and source element, $C_*=C_o\,\varphi(C_{\mathcal X})$\\
\nu & H\"older smoothness index, $\varphi(t)=t^{\nu}$\\
b & Eigenvalue decay rate of $C_{\mathcal X}$, $\mu_i\asymp i^{-b}$\\
\mathcal N(\lambda) & Effective dimension $\operatorname{Tr}\bigl(C_{\mathcal X}(C_{\mathcal X}+\lambda I)^{-1}\bigr)$\\
\mathcal N_\infty(\lambda) & $\sup_{x\in\mathcal X}\|(C_{\mathcal X}+\lambda I)^{-1/2}\phi(x)\|_{\mathcal H}^2$\\
\widehat C_{\sigma,\lambda}',\ \widehat C_{m,\sigma,\lambda}' & Huber and Nystr\"om Huber estimators computed from $z'$\\
\addlinespace
% ---------- Aggregation ----------
\mathbf c,\ f_{\mathbf c} & Weights in $\mathbb R^p$ and aggregate $\sum_{j=1}^p c_jf_j$ of the candidates $f_1,\dots,f_p$\\
\mathcal R_\sigma(\mathbf c),\ \mathbf c^* & Population Huber aggregation risk $\mathcal R_\sigma(f_{\mathbf c})$ and its minimizer\\
\hat{\mathbf c} & Minimizer of the empirical aggregation risk $\mathcal R_{z,\sigma}$\\
\bottomrule
\end{tabular}
\end{table}

\section{Background and Model Formulation}\label{sec:preliminaries}
\subsection{Preliminaries}
Let $\mathcal{X}$ be a second countable, locally compact Hausdorff space equipped with a Borel $\sigma$-field $\mathcal{F}_\mathcal X$, and let $\mathcal Y$ be a real separable Hilbert space $(\mathcal Y, \langle \cdot, \cdot \rangle_{\mathcal Y})$. We assume that the input space $\mathcal{X}$ and output space $\mathcal{Y}$ are linked through a joint distribution $\rho$ on $\mathcal{X}\times \mathcal{Y}$, which, under standard regularity conditions, decomposes into a marginal distribution $\rho_\mathcal X$ on $\mathcal X$ and a conditional distribution $\rho(y\mid x)$ on $\mathcal Y$, i.e.,
\[
\rho(x,y) =\rho_\mathcal X(x)\,\rho(y\mid x),\qquad \forall\, x \in \mathcal  X,\ y \in \mathcal Y.
\]

Our goal is to learn a function $f:\mathcal X\to\mathcal Y$ that predicts the
response $y$ corresponding to a  unseen input $x$. To measure the
error of a function $f:\mathcal X\to\mathcal Y$ used as a predictor, we define
its expected risk
\[
\mathcal R(f):=\int_{\mathcal X\times\mathcal Y}\|f(x)-y\|_{\mathcal Y}^2\,d\rho(x,y).
\]
Under the assumption
$\int_{\mathcal X\times\mathcal Y}\|y\|_{\mathcal Y}^2\,d\rho(x,y)<\infty$, the
regression function
\[
f^*(x):=\int_{\mathcal Y}y\,d\rho(y\mid x),\qquad x\in\mathcal X,
\]
lies in
$L^2(\rho_{\mathcal X},\mathcal Y)$ and minimizes $\mathcal R$ over
$L^2(\rho_{\mathcal X},\mathcal Y)$. Here $L^2(\rho_{\mathcal X},\mathcal Y)$
denotes the Bochner space of $\mathcal Y$-valued functions on $\mathcal X$ that
are square integrable with respect to $\rho_{\mathcal X}$. Indeed, for every
$f\in L^2(\rho_{\mathcal X},\mathcal Y)$,
\[
\mathcal R(f)=\mathcal R(f^*)+\|f-f^*\|_{L^2(\rho_{\mathcal X},\mathcal Y)}^2 ,
\]
so the excess risk of $f$ is exactly its squared distance to $f^*$ in
$L^2(\rho_{\mathcal X},\mathcal Y)$. Accordingly, we measure the quality of an
estimator $f$ by $\|f-f^*\|_{L^2(\rho_{\mathcal X},\mathcal Y)}$ \cite{devito_caponnetto, rastogi2017optimal}.

Since $\rho$ is unknown, $f^*$ cannot be computed directly and has to be
estimated from a sample
$z=\{(x_i,y_i)\}_{i=1}^{n}\subset\mathcal X\times\mathcal Y$. In practice, such
a sample rarely follows $\rho$ entirely. Data collected from sensors, physical
measurements or automated pipelines typically contain outliers, that is,
observations that are not generated by $\rho$ at all, caused for instance by
measurement errors, recording faults or corrupted labels. We therefore model
$z$ as a mixture of clean observations and outliers. Specifically, there is an
index set $S\subset\{1,\dots,n\}$ such that
\begin{itemize}
\item the clean pairs $(x_i,y_i)$, $i\notin S$, are drawn independently from $\rho$;
\item the outliers $(x_i,y_i)$, $i\in S$, are arbitrary points of
$\mathcal X\times\mathcal Y$.
\end{itemize}
We write $n'':=|S|$ for the number of outliers and $n':=n-n''$ for the number
of clean observations. No assumption is imposed on the outliers.
The index set $S$ is unknown to the learner, and the target of estimation
remains the regression function $f^*$ of $\rho$. The case $S=\emptyset$
recovers the standard uncontaminated setting.

The classical approach minimizes the regularized empirical square risk, as in
kernel ridge regression. This approach is not suited to contaminated samples.
Since the square loss grows quadratically in the residual, an outlier with a
large residual $\|y_i-f(x_i)\|_{\mathcal Y}$ contributes a correspondingly large
term to the empirical risk and can pull the minimizer far away from $f^*$. As
no assumption is imposed on the outliers, this influence cannot be controlled.
We therefore replace the square loss by the \emph{Huber loss}, defined for
$u\in\mathcal Y$ and a threshold parameter $\sigma>0$ by
\[
\ell_\sigma(u) =
\begin{cases}
\|u\|_{\mathcal Y}^2, & \text{if } \|u\|_{\mathcal Y} \le \sigma, \\[4pt]
2\sigma \|u\|_{\mathcal Y} - \sigma^2, & \text{if } \|u\|_{\mathcal Y} > \sigma.
\end{cases}
\]
The Huber loss coincides with the square loss for residuals of norm at most
$\sigma$, thereby retaining its favorable statistical behavior on the bulk of
the data, and grows only linearly beyond $\sigma$, so that every observation,
however large its residual, has a bounded influence on the fit. Throughout, we
write
\[
\eta_\sigma(u) := \min\Bigl\{1,\ \frac{\sigma}{\|u\|_{\mathcal Y}}\Bigr\},
\qquad u\in\mathcal Y\setminus\{0\},
\qquad \eta_\sigma(0):=1,
\]
for the associated Huber weight.

Replacing the expected risk by its empirical counterpart computed from $z$,
with the Huber loss in place of the square loss, we consider the
Tikhonov-regularized empirical Huber risk minimization problem
\[
\min_{f \in \Theta}\mathcal{R}_{z,\sigma,\lambda}(f), \qquad
\mathcal{R}_{z,\sigma,\lambda}(f) \;=\; \frac{1}{n}\sum_{i=1}^n
\ell_\sigma\big(y_i - f(x_i)\big) + \lambda \|f\|_{\Theta}^2,
\]
over a pre-defined hypothesis space $\Theta$, where $\lambda>0$ is the
regularization parameter. One such class of hypothesis spaces used in this work is the
vector-valued reproducing kernel Hilbert space (vRKHS), which we introduce
next.

\subsection{Construction of vRKHS}
Consider an operator-valued kernel
\[
K : \mathcal{X} \times \mathcal{X} \to \mathcal L(\mathcal{Y}),
\]
where \( \mathcal L(\mathcal Y) \) denotes the space of bounded linear operators on \( \mathcal Y \). We assume that \( K \) is symmetric and positive-definite, i.e., for every \( n \in \mathbb N \), any collection of points \( \{x_i\}_{i=1}^n \subset \mathcal X \), and vectors \( \{y_i\}_{i=1}^n \subset \mathcal Y \),
\[
\sum_{i=1}^n \sum_{j=1}^n
\left\langle y_i, K(x_i,x_j)y_j \right\rangle_{\mathcal Y} \geq 0.
\]
Given the kernel \(K\), we begin by defining the pre-Hilbert space
\[
\mathcal G_{\mathrm{pre}}
:=
\mathrm{span}\left\{
K_x y := K(\cdot,x)y
\;\middle|\;
x\in\mathcal X,\; y\in\mathcal Y
\right\}.
\]
 An inner product on \( \mathcal G_{\mathrm{pre}} \) is induced by the kernel via
\[
\left\langle K_x y,\; K_{t} v \right\rangle_{\mathcal G}
:=
\left\langle y,\; K(x,t)v \right\rangle_{\mathcal Y},
\]
extended by linearity to all of \( \mathcal G_{\mathrm{pre}} \).
The vector-valued reproducing kernel Hilbert space associated with \(K\), denoted \( \mathcal G \), is then defined as the completion of \( \mathcal G_{\mathrm{pre}} \) under this inner product. Furthermore, operator-valued positive-definite kernels and vRKHSs are known to be in one-to-one correspondence~\cite{one-one}. We refer the reader to~\cite{VRKHS, carmeli2008vectorvaluedreproducingkernel,pedrick1957reproducing,schwartz_VRKHS_ORIGIN} and the references therein for a detailed treatment of vRKHS theory.

Within this vRKHS, that is, with $\Theta=\mathcal G$, we seek to solve
\begin{equation}\label{eq:f_dlambda}
\widehat F_{\sigma,\lambda}= \operatorname*{arg\,min}_{f\in \mathcal{G}}\ \mathcal{R}_{z,\sigma,\lambda}(f)
\end{equation}
for $\sigma,\lambda >0$.
Throughout this paper, the vRKHS $\mathcal{G}$ is taken to be induced by a kernel of the form
\begin{equation}\label{multk}
K(x,t) \;=\; k(x,t)\, \mathrm{Id}_{\mathcal Y},
\end{equation}
which we refer to as a \emph{scalar multiplicative kernel}; here $\mathrm{Id}_{\mathcal Y} :\mathcal Y \to\mathcal Y$ denotes the identity operator on $\mathcal Y$, and $k : \mathcal{X} \times \mathcal{X} \to \mathbb{R}$ is a scalar-valued reproducing kernel, with associated scalar-valued RKHS denoted by $\mathcal{H}$.

Since the integral operator associated with the multiplicative kernel fails to be compact even under the standard boundedness assumption $\sup_{x\in \mathcal{X}}k(x,x)\leq \kappa^2$, classical techniques cannot be directly applied to the analysis. To address this, we recall a key isomorphism between the vRKHS $\mathcal{G}$ and the Hilbert space of Hilbert--Schmidt operators from $\mathcal{H}$ to $\mathcal Y$, denoted $\mathcal{S}_2(\mathcal{H},\mathcal Y)$.

\begin{theorem}[{\cite[Corollary~1]{VRKHS_REF}}]\label{vrkhs-isomorphism}
Let $\phi:\mathcal X\rightarrow \mathcal{H}$ denote the feature map $\phi(x) = k(\cdot,x)$. Then for every function $f \in \mathcal{G}$ there exists a unique operator
$C \in \mathcal S_2(\mathcal{H}, \mathcal{Y})$ such that
\[
f(\cdot) = C\, \phi(\cdot)
\qquad\text{with}\qquad
\|C\|_{\mathcal S_2(\mathcal{H}, \mathcal{Y})} = \|f\|_{\mathcal{G}},
\]
and conversely. Consequently, $\mathcal{G} \simeq \mathcal S_2(\mathcal{H}, \mathcal{Y})$, and $\mathcal{G}$ admits the representation
\[
\mathcal{G} = \{ f : \mathcal{X} \to \mathcal{Y} \mid
    f = C\, \phi(\cdot), \; C \in \mathcal S_2(\mathcal{H}, \mathcal{Y}) \}.
\]
\end{theorem}

By virtue of this isomorphism, the minimization problem in \eqref{eq:f_dlambda} can be equivalently recast over the space of Hilbert--Schmidt operators:
\begin{equation}\label{eq:C_dlam}
\widehat{C}_{\sigma,\lambda}= \operatorname*{arg\,min}_{C\in \mathcal{S}_2(\mathcal{H},\mathcal Y)}  \left\{ \frac{1}{n}\sum_{i=1}^n \ell_\sigma\big(y_i - C\phi(x_i)\big) + \lambda \|C\|_{\mathcal{S}_2(\mathcal{H},\mathcal Y)}^2 \right\}.
\end{equation}
We observe that the objective in
\eqref{eq:C_dlam} is strongly convex and therefore admits a unique minimizer
$\widehat C_{\sigma,\lambda}$ for every $\lambda>0$.

Next, we recall the tensor product of Hilbert spaces; see
\cite{aubin} for details.
Let $\mathcal E_1$ and $\mathcal E_2$ be real separable Hilbert spaces and let
$\mathcal E_1\otimes\mathcal E_2$ denote their tensor product. For $u\in\mathcal E_1$ and
$v\in\mathcal E_2$, the corresponding elementary tensor is the rank-one operator
\[
u\otimes v:\mathcal E_2\to\mathcal E_1,
\qquad
(u\otimes v)\,w \;:=\; \langle w,v\rangle_{\mathcal E_2}\,u,
\qquad w\in\mathcal E_2 .
\]
This correspondence extends to an isometric isomorphism between
$\mathcal E_1\otimes\mathcal E_2$ and $\mathcal S_2(\mathcal E_2,\mathcal E_1)$; we
therefore do not distinguish between the two spaces and use them interchangeably.

\subsection{Construction of our vector-valued algorithm}
The next lemma gives a representation of $\widehat{C}_{\sigma,\lambda}$, followed by a practical operator learning algorithm robust to outliers.

\begin{lemma}
\label{lem:huber-vv-rep}
Let $\widehat C_{\sigma,\lambda} \in \mathcal S_2(\mathcal H,\mathcal Y)$
 denote the  minimizer obtained from \eqref{eq:C_dlam}.
 Then
\[
\widehat C_{\sigma,\lambda}
=
\bigl(\widehat C_{\mathcal Y,\mathcal X} - \widehat W_{\sigma,\lambda}\bigr)\widehat C_{\mathcal X,\lambda}^{-1},
\]
where $\widehat C_{\mathcal X,\lambda}:=\widehat C_{\mathcal X}+\lambda I$,
\[
\widehat C_{\mathcal X} := \frac1n\sum_{i=1}^n \phi(x_i)\otimes \phi(x_i), \qquad
\widehat C_{\mathcal Y,\mathcal X} := \frac1n\sum_{i=1}^n y_i\otimes \phi(x_i),
\]
and
\[
\widehat W_{\sigma,\lambda}
:=
\frac1n
\sum_{i=1}^n
\Bigl[
\eta_\sigma\bigl(y_i- \widehat C_{\sigma,\lambda}\phi(x_i)\bigr)-1
\Bigr]
(\widehat C_{\sigma,\lambda}\phi(x_i)-y_i)\otimes\phi(x_i)
\ \in\
\mathcal S_2(\mathcal H,\mathcal Y).
\]
\end{lemma}

\begin{proof}
Write $\ell_\sigma(u)=\sigma^2 G(\|u\|_{\mathcal Y}^2/\sigma^2)$, where
\[
G(s) =
\begin{cases}
s, & s\le 1,\\[4pt]
2s^{1/2}-1, & s > 1.
\end{cases}
\]
It is easy to see that $G$ is differentiable on
$\mathbb R$, with
\[
G'(s) =
\begin{cases}
1, & s\le 1,\\[4pt]
s^{-1/2}, & s> 1;
\end{cases}
\]
in particular, $G'\bigl(\|u\|_{\mathcal Y}^2/\sigma^2\bigr)=\eta_\sigma(u)$ for every $u\in\mathcal Y$.
For $i=1,\dots,n$, write $r_i(C):=y_i-C\phi(x_i)\in\mathcal Y$ and
$T_i(C):=\sigma^2 G\bigl(\|r_i(C)\|_{\mathcal Y}^2/\sigma^2\bigr)=\ell_\sigma(r_i(C))$, so that
$\mathcal R_{z,\sigma}(C):= \frac1n\sum_{i=1}^n \ell_\sigma\big(y_i-C\phi(x_i)\big) =\frac{1}{n}\sum_i T_i(C)$. We show $T_i$ is Fr\'echet differentiable on
$\mathcal S_2(\mathcal H,\mathcal Y)$ by writing it as a composition of three maps, each of
which is Fr\'echet differentiable at every point of its domain:
\[
T_i = h\circ B\circ A,\qquad
A(C):=r_i(C),\quad
B(r):=\|r\|_{\mathcal Y}^2,\quad
h(s):=\sigma^2 G(s/\sigma^2).
\]
% \begin{itemize}
% \item  $A:\mathcal{S}_2(\mathcal{H},\mathcal{Y})\to\mathcal{Y}$ is affine and bounded, hence Fr\'echet differentiable everywhere. Indeed, $A(C+\Gamma)=A(C)-\Gamma\phi(x_i)$, and the bound $\|\Gamma\phi(x_i)\|_{\mathcal{Y}}\leq\|\Gamma\|_{\mathcal{S}_2(\mathcal{H},\mathcal{Y})}\|\phi(x_i)\|_{\mathcal{H}}$ confirms that $DA(C)[\Gamma]=-\Gamma\phi(x_i)$.
% \item $B:\mathcal Y\to\mathbb R$ satisfies
% $B(r+\delta)-B(r) = 2\langle r,\delta\rangle_{\mathcal Y}+\|\delta\|_{\mathcal Y}^2$; hence $B$ is Fr\'echet
% differentiable everywhere, with $DB(r)[\delta]=2\langle r,\delta\rangle_{\mathcal Y}$.
% \item $h:\mathbb R\to\mathbb R$ is differentiable everywhere on $\mathbb R$ (as $G$ is), and in one real
% dimension Fr\'echet and ordinary differentiability coincide.
% \end{itemize}
By the chain rule for Fr\'echet derivatives, $T_i=h\circ B\circ A$ is Fr\'echet
differentiable at every $C$, with
\[
DT_i(C)[\Gamma]
= Dh(B(A(C)))\big[DB(A(C))[DA(C)[\Gamma]]\big]
= G'\!\left(\frac{\|r_i(C)\|_{\mathcal Y}^2}{\sigma^2}\right)\cdot 2\big\langle r_i(C), -\Gamma\phi(x_i)\big\rangle_{\mathcal Y},
\]
i.e.,
\[
DT_i(C)[\Gamma]
=
-2\,\eta_\sigma\bigl(r_i(C)\bigr)\,\langle r_i(C),\Gamma\phi(x_i)\rangle_{\mathcal Y}
=
-2\,\eta_\sigma\bigl(r_i(C)\bigr)\,
\big\langle r_i(C)\otimes\phi(x_i),\,\Gamma\big\rangle_{\mathcal S_2(\mathcal H,\mathcal Y)},
\]
where we used the Hilbert--Schmidt identity
$\langle a\otimes b, \Gamma\rangle_{\mathcal S_2(\mathcal H,\mathcal Y)} = \langle a, \Gamma b\rangle_{\mathcal Y}$
for $a\in\mathcal Y$, $b\in\mathcal H$.

Since $\widehat C_{\sigma,\lambda}$ minimizes the Fr\'echet differentiable functional
$\mathcal R_{z,\sigma}(C)+\lambda\|C\|_{\mathcal S_2(\mathcal H,\mathcal Y)}^2$ over the Hilbert space
$\mathcal S_2(\mathcal H,\mathcal Y)$, its total derivative vanishes at $\widehat C_{\sigma,\lambda}$ in
every direction $\Gamma$; using $D\big[\lambda\|C\|_{\mathcal S_2(\mathcal{H},\mathcal Y)}^2\big][\Gamma]=2\lambda\langle C,\Gamma\rangle_{\mathcal S_2(\mathcal{H},\mathcal Y)}$
together with the formula for $DT_i$ above and the fact that a vector orthogonal to every
$\Gamma$ in a Hilbert space must vanish, we obtain
\begin{equation}\label{star}
\frac1n\sum_{i=1}^n
\eta_\sigma\bigl(y_i-\widehat C_{\sigma,\lambda}\phi(x_i)\bigr)\,
(\widehat C_{\sigma,\lambda}\phi(x_i)-y_i)\otimes\phi(x_i)
+\lambda \widehat C_{\sigma,\lambda}=0.
\end{equation}
We split $\eta_\sigma(\cdot)=1+\bigl(\eta_\sigma(\cdot)-1\bigr)$ in
\eqref{star} to obtain
\[
\frac1n\sum_{i=1}^n(\widehat C_{\sigma,\lambda}\phi(x_i)-y_i)\otimes\phi(x_i)
+\widehat W_{\sigma,\lambda}+\lambda\widehat C_{\sigma,\lambda}=0.
\]
Since $\widehat C_{\sigma,\lambda}(\phi(x_i)\otimes\phi(x_i)) = (\widehat C_{\sigma,\lambda}\phi(x_i))\otimes\phi(x_i)$, the first sum equals $\widehat C_{\sigma,\lambda}\widehat C_{\mathcal X}-\widehat C_{\mathcal Y,\mathcal X}$, so that
\[
\widehat C_{\sigma,\lambda}\widehat C_{\mathcal X}-\widehat C_{\mathcal Y,\mathcal X}+\widehat W_{\sigma,\lambda}+\lambda\widehat C_{\sigma,\lambda}=0,
\]
i.e.\ $\widehat C_{\sigma,\lambda}\widehat C_{\mathcal X,\lambda}=\widehat C_{\mathcal Y,\mathcal X}-\widehat W_{\sigma,\lambda}$.
As $\widehat C_{\mathcal X,\lambda}=\widehat C_{\mathcal X}+\lambda I$ is boundedly invertible on $\mathcal H$ for
$\lambda>0$, right-multiplying by $\widehat C_{\mathcal X,\lambda}^{-1}$ gives
the desired representation.
\end{proof}

Next, we introduce a lemma required for constructing the representer theorem for Huber loss.

\begin{lemma}\label{lem:span-closed}
Let $\mathcal G$ be the vRKHS induced by the scalar multiplicative kernel
\eqref{multk} and let $x_1,\dots,x_n\in\mathcal X$. Then the subspace
\[
V \;:=\; \operatorname{span}\{K_{x_i}h \;:\; 1\le i\le n,\ h\in\mathcal Y\}=\Big\{\, \textstyle\sum_{j=1}^n k(\cdot,x_j)\,\alpha_j
\;:\; \alpha_1,\dots,\alpha_n\in\mathcal Y \,\Big\}
\]
is closed in $\mathcal G$.
\end{lemma}

\begin{proof}
By Theorem~\ref{vrkhs-isomorphism}, the map
\[
\iota:\mathcal S_2(\mathcal H,\mathcal Y)\longrightarrow\mathcal G,
\qquad \iota(C):=C\phi(\cdot),
\]
is a well-defined isometric isomorphism.
Since, for every $h\in\mathcal Y$ and $t\in\mathcal X$,
\[
\iota\big(h\otimes\phi(x_i)\big)(t)
=\big(h\otimes\phi(x_i)\big)\phi(t)
=\langle \phi(t),\phi(x_i)\rangle_{\mathcal H}\,h
=k(t,x_i)\,h,
\]
we have $\iota\big(h\otimes\phi(x_i)\big)=K_{x_i}h$. Hence, by linearity of $\iota$,
$\iota(V_2)=V$, where
\[
V_2:=\operatorname{span}\{h\otimes\phi(x_i):1\le i\le n,\ h\in\mathcal Y\}
=\Big\{\,\textstyle\sum_{j=1}^n \alpha_j\otimes\phi(x_j)
\;:\;\alpha_j\in\mathcal Y\,\Big\}.
\]
As $\iota$ is an isometric isomorphism, it suffices to show
that $V_2$ is closed in $\mathcal S_2(\mathcal H,\mathcal Y)$.

Let $\mathcal H_n:=\operatorname{span}\{\phi(x_1),\dots,\phi(x_n)\}\subseteq\mathcal H$;
being finite dimensional, say $\dim\mathcal H_n=d\le n$, it is closed. Let $P_n:\mathcal H\to\mathcal H$ denote the orthogonal projection onto
$\mathcal H_n$, fix an orthonormal basis $e_1,\dots,e_d$ of $\mathcal H_n$, and
write $e_r=\sum_{j=1}^n c_{rj}\,\phi(x_j)$ with $c_{rj}\in\mathbb R$.

\emph{Claim 1: $V_2=\ker(I-\Pi)$, where $\Pi(C):=CP_n$.}
Since $P_n^*=P_n$, for $u\in\mathcal Y$ and $v\in\mathcal H$ we have
$(u\otimes v)P_n=u\otimes P_nv$; as $P_n\phi(x_j)=\phi(x_j)$, every
$C=\sum_{j=1}^n\alpha_j\otimes\phi(x_j)$ satisfies $CP_n=C$, whence
$V_2\subseteq\ker(I-\Pi)$. Conversely, let $C=CP_n$. From $P_n=\sum_{r=1}^d e_r\otimes e_r$,
the identity $C\,(e_r\otimes e_r)=(Ce_r)\otimes e_r$, and the linearity of
$u\otimes v$ in $v$, we obtain
\[
C=CP_n=\sum_{r=1}^d (Ce_r)\otimes e_r
=\sum_{j=1}^n \alpha_j\otimes\phi(x_j),
\qquad
\alpha_j:=\sum_{r=1}^d c_{rj}\,Ce_r\in\mathcal Y,
\]
so that $C\in V_2$.

\emph{Claim 2: $V_2$ is closed.} The map $\Pi$ is bounded on
$\mathcal S_2(\mathcal H,\mathcal Y)$, since
$\|CP_n\|_{\mathcal S_2(\mathcal H,\mathcal Y)}\le
\|C\|_{\mathcal S_2(\mathcal H,\mathcal Y)}\|P_n\|\le
\|C\|_{\mathcal S_2(\mathcal H,\mathcal Y)}$. Hence $V_2=\ker(I-\Pi)$ is closed,
being the kernel of a bounded operator.
Consequently $V=\iota(V_2)$ is closed in $\mathcal G$ using the fact that $\iota$ is an isometric isomorphism.
\end{proof}

\begin{proposition}
\label{prop:huber-vv-representer}
Let $\mathcal G$ be the vRKHS induced by the
scalar multiplicative kernel,
then $\widehat F_{\sigma, \lambda}$ admits the finite expansion
\[
\widehat F_{\sigma, \lambda}(x) = \sum_{j=1}^n k(x,x_j)\,\alpha_j, \qquad \alpha_j\in\mathcal Y,
\]
and the coefficient vector $\boldsymbol\alpha=(\alpha_1,\dots,\alpha_n)\in\mathcal Y^n$ satisfies the equation
\begin{equation}\label{eq:huber-fixedpoint}
\mathbf{K}\big(W\mathbf{K} + 2\lambda n I_n\big)\,\boldsymbol\alpha \;=\;\mathbf{K} W\mathbf y.
\end{equation}
Here $\mathbf{K}\in\mathbb R^{n\times n}$ is the Gram matrix $\mathbf{K}_{ij}=k(x_i,x_j)$, $\mathbf y=(y_1,\dots,y_n)\in\mathcal Y^n$, $I_n$ is identity matrix of order $n$ and
$W=\operatorname{diag}(w_1,\dots,w_n)\in\mathbb R^{n\times n}$ is the  weight matrix such that $w_i=2\,\eta_\sigma(r_i)$, where $r_i =y_i- \widehat F_{\sigma,\lambda}(x_i).$
\end{proposition}

\begin{proof}
By Lemma~\ref{lem:span-closed}, every $f\in\mathcal G$ can be written as $f=f_\parallel+f_\perp$ with
$f_\parallel\in\operatorname{span}\{K_{x_i}h : 1\le i\le n,\ h\in\mathcal Y\}$ and $f_\perp$
orthogonal to this span in $\mathcal G$. By the reproducing property,
$\langle f_\perp,K_{x_i}h\rangle_{\mathcal G}=\langle f_\perp(x_i),h\rangle_{\mathcal Y}=0$ for all
$h\in\mathcal Y$ and all $i$, so $f_\perp(x_i)=0$, while
$\|f\|_{\mathcal G}^2=\|f_\parallel\|_{\mathcal G}^2+\|f_\perp\|_{\mathcal G}^2\ge\|f_\parallel\|_{\mathcal G}^2$,
with equality iff $f_\perp=0$. Any minimizer therefore satisfies $f_\perp=0$, giving
the finite expansion.

With this parametrization, $f(x_i)=\sum_{j=1}^n \mathbf{K}_{ij}\alpha_j=(\mathbf{K}\boldsymbol\alpha)_i$,
and by the reproducing property
$\langle K_{x_i}h,K_{x_j}v\rangle_{\mathcal G}=\langle h,K(x_i,x_j)v\rangle_{\mathcal Y}
=k(x_i,x_j)\langle h,v\rangle_{\mathcal Y}$ for $h,v\in\mathcal Y$, so
\[
\|f\|_{\mathcal G}^2 = \sum_{i,j=1}^n \mathbf{K}_{ij}\langle\alpha_i,\alpha_j\rangle_{\mathcal Y}
= \langle\boldsymbol\alpha,\mathbf{K}\boldsymbol\alpha\rangle_{\mathcal Y^n},
\qquad\text{where}\quad
\langle\mathbf u,\mathbf v\rangle_{\mathcal Y^n}:=\sum_{i=1}^n\langle u_i,v_i\rangle_{\mathcal Y},
\quad \mathbf u,\mathbf v\in\mathcal Y^n .
\]
The problem thus reduces to minimizing, over $\boldsymbol\alpha\in\mathcal Y^n$ and with a slight abuse of notation,
\[
\mathcal R_{z,\sigma,\lambda}(\boldsymbol\alpha) = \frac1n\sum_{i=1}^n \ell_\sigma(r_i) + \lambda\langle\boldsymbol\alpha,\mathbf{K}\boldsymbol\alpha\rangle_{\mathcal Y^n},
\qquad r_i := y_i-(\mathbf{K}\boldsymbol\alpha)_i\in\mathcal Y.
\]
Note that, $\ell_\sigma:\mathcal Y\to\mathbb R$ is Fr\'echet differentiable everywhere,
with $\nabla \ell_\sigma(u) = w(u)\,u$, where $w(u):=2\,\eta_\sigma(u)$.
Fix $j\in\{1,\dots,n\}$ and perturb $\alpha_j\mapsto\alpha_j+sh$ for
$h\in\mathcal Y$ and $s\in\mathbb R$; then $r_i(s)=r_i-s\mathbf{K}_{ij}h$ for every $i$, and
\[
\frac{d}{ds}\Big|_{s=0}\ell_\sigma\big(r_i(s)\big)
= \big\langle \nabla\ell_\sigma(r_i),\,-\mathbf{K}_{ij}h\big\rangle_{\mathcal Y}
= -\mathbf{K}_{ij}\,w_i\,\langle r_i,h\rangle_{\mathcal Y},
\qquad w_i:=w(r_i).
\]
Summing over $i$ and using symmetry $\mathbf{K}_{ij}=\mathbf{K}_{ji}$,
\[
\frac{d}{ds}\Big|_{s=0}\frac1n\sum_{i=1}^n\ell_\sigma(r_i(s))
= -\frac1n\Big\langle \big(\mathbf{K}W\mathbf r\big)_j,\,h\Big\rangle_{\mathcal Y},
\]
where $\mathbf r=(r_1,\dots,r_n)\in\mathcal Y^n$ and $(\mathbf{K}W\mathbf r)_j:=\sum_{i}\mathbf{K}_{ji}w_ir_i$. For the penalty term,
\[
\frac{d}{ds}\Big|_{s=0}\langle\boldsymbol\alpha(s),\mathbf{K}\boldsymbol\alpha(s)\rangle_{\mathcal Y^n}
= 2\big\langle (\mathbf{K}\boldsymbol\alpha)_j,\,h\big\rangle_{\mathcal Y}.
\]
Hence the  gradient of $\mathcal R_{z,\sigma,\lambda}$ with respect to $\alpha_j$ is
\[
\nabla_{\alpha_j}\mathcal R_{z,\sigma,\lambda}(\boldsymbol\alpha) = -\frac1n\big(\mathbf{K}W\mathbf r\big)_j + 2\lambda\big(\mathbf{K}\boldsymbol\alpha\big)_j.
\]
Setting $\nabla_{\boldsymbol\alpha}\mathcal R_{z,\sigma,\lambda}(\boldsymbol\alpha)=0$ (componentwise in $\mathcal Y^n$) gives
\[
-\frac1n \mathbf{K}W(\mathbf y-\mathbf{K}\boldsymbol\alpha) + 2\lambda \mathbf{K}\boldsymbol\alpha = 0
\quad\Longleftrightarrow\quad
\mathbf{K}\big(W\mathbf{K}\boldsymbol\alpha+2\lambda n\,\boldsymbol\alpha-W\mathbf y\big) = 0,
\]
which is \eqref{eq:huber-fixedpoint}.
\end{proof}

\begin{remark}[No closed form]\label{Remark:1}
Unlike  kernel ridge regression, \eqref{eq:huber-fixedpoint} is \emph{not} a closed-form solution: the weight matrix $W$ depends on the residuals $\mathbf r = \mathbf y - \mathbf{K}\boldsymbol\alpha$, which in turn depend on $\boldsymbol\alpha$. It is instead a fixed point that is solved by \emph{iteratively reweighted least squares} (IRLS), alternating between updating the weights $W$ at the current $\boldsymbol\alpha$ and solving the resulting weighted linear system; see Algorithm~\ref{algo:1}.
\end{remark}

\begin{algorithm}[H]
\caption{IRLS for kernel Huber regression}\label{algo:1}
\begin{algorithmic}[1]
\State \textbf{Input:} Gram matrix $\mathbf{K}$, outputs $\mathbf y$, regularization parameter $\lambda$, threshold $\sigma$, tolerance $\tau$.
\State Initialize $\boldsymbol\alpha^{(0)}$ (e.g.\ the kernel ridge regression solution $\boldsymbol\alpha^{(0)} = (\mathbf{K}+\lambda n I_n)^{-1}\mathbf y$)
\For{$t = 0,1,2,\dots$}
    \State $r_i^{(t)} \gets y_i - (\mathbf{K}\boldsymbol\alpha^{(t)})_i$ for $i=1,\dots,n$
    \State $w_i^{(t)} \gets 2$ if $\|r_i^{(t)}\|_{\mathcal Y}\le\sigma$, else $w_i^{(t)} \gets 2\sigma/\|r_i^{(t)}\|_{\mathcal Y}$
    \State Set $W^{(t)}=\operatorname{diag}(w_1^{(t)},\dots,w_n^{(t)})$
    \State Solve $\mathbf{K}\big(W^{(t)}\mathbf{K} + 2\lambda n I_n\big)\boldsymbol\alpha^{(t+1)} = \mathbf{K}W^{(t)}\mathbf y$ for $\boldsymbol\alpha^{(t+1)}$
    \If{$\|\boldsymbol\alpha^{(t+1)} - \boldsymbol\alpha^{(t)}\|_{\mathcal Y^n} < \tau$}
        \State \textbf{break}
    \EndIf
\EndFor
\State \textbf{Output:} $\boldsymbol\alpha \gets \boldsymbol\alpha^{(t+1)}$, \quad $\widehat F_{\sigma,\lambda}(x) = \sum_{j=1}^n k(x,x_j)\,\alpha_j$
\end{algorithmic}
\end{algorithm}

\section{Nystr\"om Subsampling for Huber based Operator Learning}
\label{sec:nystrom-huber}

A well-known drawback of kernel methods is their computational cost. Building the
Huber estimator defined in \eqref{eq:f_dlambda}
requires inverting an $n \times n$ Gram matrix, which leads to time complexity
that grows cubically and memory complexity that grows quadratically in the
sample size $n$. This cost becomes impractical for large datasets, limiting the
method's applicability at scale. To address this issue, we investigate
Nystr\"om subsampling within the vRKHS framework, adopting the
subspace-restriction approach used in \cite{op:Nystrom}. Crucially, Nystr\"om subsampling alleviates \emph{both} bottlenecks simultaneously: restricting the estimator to a subspace spanned by $m \ll n$ subsample points reduces the time complexity to $O(pnm^2 + pm^3)$ and the memory complexity to $O(nm)$, avoiding the need to ever form or invert the full $n \times n$ Gram matrix, while retaining the statistical accuracy of the full estimator under suitable choices of $m$.

\subsection*{Nystr\"om framework}
Let $\tilde X=\{\tilde x_1,\dots,\tilde x_m\}\subset\{x_1,\dots,x_n\}$
be a set of $m\ll n$ points sampled uniformly from the training inputs, that is,
$\tilde X=\{x_j:\ j\in J\}$ for an index set $J\subset\{1,\dots,n\}$ with $|J|=m$
drawn uniformly at random among all subsets of size $m$, independently of the sample,
and let $\tilde{\mathcal Y}=\mathrm{span}\{y_1,\dots,y_n\}\subseteq\mathcal Y$.
Define the Nystr\"om subspace
\[
\tilde{\mathcal G}_m \;:=\; \mathrm{span}\bigl\{K_{\tilde x}\,h \;:\; \tilde x\in\tilde X,\ h\in\tilde{\mathcal Y}\bigr\}
\;\subseteq\; \mathcal G ,
\]
where, as in Section~\ref{sec:preliminaries}, $K_{\tilde x}h = K(\cdot,\tilde x)h = k(\cdot,\tilde x)\,h$.
Using Lemma~2.3 in \cite{op:Nystrom} we have 
\[
\tilde{\mathcal G}_m =\{f=C\,(P\phi(\cdot)) : C\in \mathcal S_2(\mathcal H_m,\tilde{\mathcal Y})\},
\]
where $\mathcal H_m=\mathrm{span}\{\phi(\tilde x):\tilde x\in\tilde X\}$
and $P:\mathcal H\to\mathcal H$ is the orthogonal projection onto $\mathcal H_m$. Hence, we define the regularized
Nystr\"om estimator
\begin{equation}
\widehat F_{m,\sigma,\lambda}
:= \operatorname*{arg\,min}_{f\in\tilde{\mathcal G}_m}\
\frac1n\sum_{i=1}^n \ell_\sigma\bigl(y_i-f(x_i)\bigr) + \lambda\|f\|_{\mathcal G}^2 .
\label{eq:huber-nystrom-obj}
\end{equation}
The following lemma is the counterpart of Lemma~\ref{lem:huber-vv-rep}.

\begin{lemma}
\label{lem:huber-nystrom-operator}
Let $\widehat C_{m,\sigma,\lambda}$ denote
the minimizer of
\[
\mathcal R_{z,\sigma}^P(C) + \lambda\|C\|_{\mathcal S_2(\mathcal H,\mathcal Y)}^2,
\qquad
\mathcal R_{z,\sigma}^P(C):=\frac1n\sum_{i=1}^n \ell_\sigma\bigl(y_i-C(P\phi(x_i))\bigr),
\]
over $C\in \mathcal S_2(\mathcal H_m,\tilde{\mathcal Y})$. Then
\[
\widehat C_{m,\sigma,\lambda}
= \bigl(\widehat C_{\mathcal Y,\mathcal X}^P-\widehat W_{m,\sigma,\lambda}^P\bigr)\bigl(\widehat C_{\mathcal X,\lambda}^P\bigr)^{-1},
\]
where $\widehat C_{\mathcal X,\lambda}^P:=\widehat C_{\mathcal X}^P+\lambda I$,
\[
\widehat C_{\mathcal X}^P := \frac1n\sum_{i=1}^n P\phi(x_i)\otimes P\phi(x_i), \qquad
\widehat C_{\mathcal Y,\mathcal X}^P := \frac1n\sum_{i=1}^n y_i\otimes P\phi(x_i),
\]
and
\[
\widehat W_{m,\sigma,\lambda}^P :=
\frac1n\sum_{i=1}^n
\Bigl[\eta_\sigma\bigl(y_i-\widehat C_{m,\sigma,\lambda}(P\phi(x_i))\bigr)-1\Bigr]
\bigl(\widehat C_{m,\sigma,\lambda}(P\phi(x_i))-y_i\bigr)\otimes P\phi(x_i)
\ \in\
\mathcal S_2(\mathcal H_m,\tilde{\mathcal Y}).
\]
\end{lemma}

\begin{proof}
The proof is analogous to that of Lemma~\ref{lem:huber-vv-rep}, with $\phi(x_i)$
replaced by $P\phi(x_i)$.
% Since $\widehat C_{m,\sigma,\lambda}$ minimizes the Fr\'echet differentiable functional
% $\mathcal R_{z,\sigma}^P(C)+\lambda\|C\|_{\mathcal S_2(\mathcal H,\mathcal Y)}^2$ over the Hilbert space
% $\mathcal S_2(\mathcal H_m,\tilde{\mathcal Y})$, its total derivative vanishes at
% $\widehat C_{m,\sigma,\lambda}$, and we obtain
% \begin{equation}\label{star-nys}
% \frac1n\sum_{i=1}^n
% \eta_\sigma\bigl(y_i-\widehat C_{m,\sigma,\lambda}(P\phi(x_i))\bigr)\,
% \bigl(\widehat C_{m,\sigma,\lambda}(P\phi(x_i))-y_i\bigr)\otimes P\phi(x_i)
% +\lambda\widehat C_{m,\sigma,\lambda}=0.
% \end{equation}
% We split $\eta_\sigma(\cdot)=1+\bigl(\eta_\sigma(\cdot)-1\bigr)$ in
% \eqref{star-nys}. Since $\widehat C_{m,\sigma,\lambda}\bigl(P\phi(x_i)\otimes P\phi(x_i)\bigr)
% =\bigl(\widehat C_{m,\sigma,\lambda}P\phi(x_i)\bigr)\otimes P\phi(x_i)$, this gives
% \[
% \widehat C_{m,\sigma,\lambda}\widehat C_{\mathcal X}^P-\widehat C_{\mathcal Y,\mathcal X}^P+\widehat W_{m,\sigma,\lambda}^P+\lambda\widehat C_{m,\sigma,\lambda}=0,
% \]
% i.e.\ $\widehat C_{m,\sigma,\lambda}\widehat C_{\mathcal X,\lambda}^P = \widehat C_{\mathcal Y,\mathcal X}^P-\widehat W_{m,\sigma,\lambda}^P$.
% Right-multiplying by $\bigl(\widehat C_{\mathcal X,\lambda}^P\bigr)^{-1}$ gives the claim.
\end{proof}

We now present a representer theorem for Nystr\"om subsampling, which yields an
efficient operator learning algorithm. Note that the proof of the representer theorem follows directly using analysis of Proposition~\ref{prop:huber-vv-representer} and Proposition~2 of \cite{op:Nystrom}.

\begin{proposition}[Representer theorem for Nystr\"om subsampling]
\label{prop:huber-nystrom-representer}
The minimizer $\widehat F_{m,\sigma,\lambda}$ of \eqref{eq:huber-nystrom-obj}
admits the finite expansion
\[
\widehat F_{m,\sigma,\lambda}(x) = \sum_{j=1}^m k(x,\tilde x_j)\,\alpha_j,
\qquad \boldsymbol\alpha=(\alpha_1,\dots,\alpha_m)\in\tilde{\mathcal Y}^m,
\]
where $\boldsymbol\alpha$ satisfies
\begin{equation}
\bigl(\mathbf{K}_{n,m}^\top W \mathbf{K}_{n,m} + 2\lambda n\, \mathbf{K}_{m,m}\bigr)\,\boldsymbol\alpha
\;=\; \mathbf{K}_{n,m}^\top W\,\mathbf y,
\label{eq:huber-nystrom-fixedpoint}
\end{equation}
with
\[
  \mathbf K_{n,m}\in\mathbb R^{n\times m},\quad
  (\mathbf K_{n,m})_{ij}=k(x_i,\tilde x_j),
  \qquad
  \mathbf K_{m,m}\in\mathbb R^{m\times m},\quad
  (\mathbf K_{m,m})_{ij}=k(\tilde x_i,\tilde x_j),
\]
and with $\mathbf y$ and the weight matrix $W=\operatorname{diag}(w_1,\dots,w_n)$ as in
Proposition~\ref{prop:huber-vv-representer}, where now
$r_i := y_i - \widehat F_{m,\sigma,\lambda}(x_i)\in\mathcal Y$.
\end{proposition}

As in the full-sample case (Remark \ref{Remark:1}), \eqref{eq:huber-nystrom-fixedpoint} is \emph{not} a closed-form
solution, but a fixed point that is solved by
\emph{iteratively reweighted least squares} (IRLS); see Algorithm~\ref{alg:nystrom-irls-huber}.

\begin{algorithm}[H]
\caption{Nystr\"om--IRLS for Huber based operator learning}
\label{alg:nystrom-irls-huber}
\begin{algorithmic}[1]
\State \textbf{Input:} Gram matrices $\mathbf{K}_{n,m}$, $\mathbf{K}_{m,m}$, outputs $\mathbf y$, regularization parameter $\lambda$, threshold $\sigma$, tolerance $\tau$.
\State Initialize $\boldsymbol\alpha^{(0)}$ by solving the ridge system
$\bigl(\mathbf{K}_{n,m}^\top \mathbf{K}_{n,m}+\lambda n\, \mathbf{K}_{m,m}\bigr)\boldsymbol\alpha^{(0)}=\mathbf{K}_{n,m}^\top\mathbf y$ \ (i.e.\ $W^{(0)}=2I_n$)
\For{$t=0,1,2,\dots$}
    \State $r_i^{(t)} \gets y_i - (\mathbf{K}_{n,m}\boldsymbol\alpha^{(t)})_i$ for $i=1,\dots,n$
    \State $w_i^{(t)} \gets 2$ if $\|r_i^{(t)}\|_{\mathcal Y}\le\sigma$, else $w_i^{(t)}\gets 2\sigma/\|r_i^{(t)}\|_{\mathcal Y}$
    \State Set $W^{(t)}=\operatorname{diag}(w_1^{(t)},\dots,w_n^{(t)})$
    \State Solve $\bigl(\mathbf{K}_{n,m}^\top W^{(t)} \mathbf{K}_{n,m} + 2\lambda n\, \mathbf{K}_{m,m}\bigr)\boldsymbol\alpha^{(t+1)} = \mathbf{K}_{n,m}^\top W^{(t)}\mathbf y$
    \If{$\|\boldsymbol\alpha^{(t+1)}-\boldsymbol\alpha^{(t)}\|_{\mathcal Y^m}<\tau$}
        \State \textbf{break}
    \EndIf
\EndFor
\State \textbf{Output:} $\boldsymbol\alpha \gets \boldsymbol\alpha^{(t+1)}$, \quad
$\widehat F_{m,\sigma,\lambda}(x)=\sum_{j=1}^m k(x,\tilde x_j)\alpha_j$
\end{algorithmic}
\end{algorithm}

\section{Convergence Analysis of Vector-Valued Huber Regression under Contamination}\label{sec:convergence analysis}

This section presents a theoretical study of the proposed framework for Tikhonov regularization under a general source condition. Before introducing the main assumptions and lemmas, we first introduce the covariance operator
$C_\mathcal X : \mathcal{H} \to \mathcal{H}$, given by
\[
C_\mathcal X
:= \mathbb{E}\!\left[(\phi(x)\otimes\phi(x))\right],
\]
with the expectation taken over the marginal distribution $\rho_\mathcal X$.

\begin{assumption}\label{kernel-bound}
Let $k :\mathcal  X \times\mathcal  X \to \mathbb{R}$ denote the reproducing kernel of a scalar-valued RKHS $\mathcal{H}$, then
\[
k(x,x) \le \kappa^2 \quad \text{for all } x \in \mathcal X .
\]
\end{assumption}

\begin{assumption}\label{bound-Y-asssumption}
There exists a constant $M_{\mathcal Y} > 0$ such that $\|y\|_\mathcal Y \le M_{\mathcal Y}$ holds $\rho$-almost surely.
\end{assumption}

Throughout, we assume that the regression function belongs to $\mathcal G$, that is, $f^*=C_*\phi(\cdot)$ for some $C_*\in\mathcal S_2(\mathcal H,\mathcal Y)$, and we set $M:=M_{\mathcal Y}+\kappa\,\|C_*\|_{\mathcal S_2(\mathcal H,\mathcal Y)}$.

To analyze error bounds and establish faster learning rates for learning algorithms, it is crucial to exploit the smoothness of the target function, which is typically characterized through a source condition.  Here we adopt a general source condition, following \cite{holzleitner2026regularizedlearningfunctionaldata}, that broadens the standard H\"older-type source condition.

\begin{assumption}[General source condition]\label{assump:source}
We assume  the operator $C_\ast$ lies in the Hilbert--Schmidt class
$\mathcal S_2(\mathcal H^{\varphi},\mathcal Y)$, where $\varphi$ denotes an index function, that is, $\varphi:[0,\infty)\to[0,\infty)$ is continuous, strictly increasing, and satisfies $\varphi(0)=0$, and the space $\mathcal H^{\varphi}$ is given by
\[
\mathcal H^{\varphi}
:= \left\{ v \in \mathcal H \;:\; v = \varphi(C_\mathcal X) g \quad \text{for some } g \in \mathcal H \right\}.
\]
\end{assumption}

The space $\mathcal H^{\varphi}$ becomes a Hilbert space under the inner product
\[
\big\langle \varphi(C_\mathcal X) g_1,\, \varphi(C_\mathcal X) g_2 \big\rangle_{\mathcal H^{\varphi}}
:= \langle g_1, g_2 \rangle_{\mathcal H},
\qquad g_1, g_2 \in \mathcal H.
\]
By Lemma~8 of \cite{holzleitner2026regularizedlearningfunctionaldata}, Assumption~\ref{assump:source} hold if and only if $C_*=C_o\,\varphi(C_{\mathcal X})$ for some $C_o\in\mathcal S_2(\mathcal H,\mathcal Y)$.

\begin{definition}\label{qualification_covering}
The qualification of Tikhonov regularization is said to \emph{cover} the index function $\varphi$ provided there exists a constant $c_\varphi>0$ satisfying
\begin{equation}\label{eq:cover}
c_\varphi\,\frac{t}{\varphi(t)}
\;\le\;
\inf_{\,t \le u \le s}
\frac{u}{\varphi(u)},
\end{equation}
for every $0 < t \le s$.
\end{definition}

\begin{assumption}\label{eigendecay}
Let $\{(\mu_i,e_i)\}_{i\in\mathbb{N}}$ denote the eigenpairs of $C_\mathcal X$, where the eigenvalues $\mu_i>0$ are strictly positive and the eigenfunctions $\{e_i\}_{i\in\mathbb{N}}$ form an orthonormal basis of $\mathcal H$. We assume that for some $b > 1$,
\[
i^{-b} \;\lesssim\; \mu_i \;\lesssim\; i^{-b},
\qquad \forall\, i \in \mathbb{N}.
\]
\end{assumption}

This condition describes the polynomial rate of decay of the eigenvalues of the integral operator, and enables control of the \emph{effective dimension}
\[
\mathcal{N}(\lambda)
:=
\operatorname{Tr}\!\left(C_\mathcal X\big(C_\mathcal X+ \lambda I\big)^{-1}
\right),
\]
which, under this assumption, satisfies
$\mathcal{N}(\lambda) \lesssim \lambda^{-\frac{1}{b}}$.

\vspace{0.4em}
To analyze the effect of the outliers, we compare the estimators with their counterparts computed from the clean part of $z$.

\begin{definition}[Estimators of the clean part]\label{def:coupling}
Let $z$, $S$, $n'$ and $n''$ be as in Section~\ref{sec:preliminaries}, and let
$z':=\{(x_i,y_i)\}_{i\notin S}$ denote the clean part of $z$. We write
$\widehat C_{\sigma,\lambda}'$ and $\widehat F_{\sigma,\lambda}'=\widehat C_{\sigma,\lambda}'\phi(\cdot)$
for the minimizer of
\[
\mathcal R_{z,\sigma,\lambda}'(C):=\frac1n\sum_{i\notin S}\ell_\sigma\bigl(y_i-C\phi(x_i)\bigr)
+\lambda\|C\|_{\mathcal S_2(\mathcal H,\mathcal Y)}^2
\]
over $C\in\mathcal S_2(\mathcal H,\mathcal Y)$, that is, the estimator \eqref{eq:C_dlam}
computed from $z'$ with the normalization $1/n$ retained, and
\[
\widehat C_{\mathcal X}':=\frac1n\sum_{i\notin S}\phi(x_i)\otimes\phi(x_i),
\qquad
\widehat C_{\mathcal Y,\mathcal X}':=\frac1n\sum_{i\notin S} y_i\otimes\phi(x_i)
\]
for the empirical covariance operators of $z'$.
\end{definition}

Since $S$ is unknown, the operators, $\widehat C_{\mathcal X}'$,
$\widehat C_{\mathcal Y,\mathcal X}'$ and $\widehat C_{\sigma,\lambda}'$ cannot be computed from the clean samples $z'$; they serve only as a tool for  the convergence analysis. We assume $n'\ge1$. Every
probabilistic estimate below concerns with the clean samples $z'$, which is an i.i.d.\ sample of
size $n'$ from $\rho$. Here we use that
Assumption~\ref{kernel-bound} bounds scalar kernel $k$ on all of $\mathcal X$,  whereas Assumption~\ref{bound-Y-asssumption} concerns only the clean outputs. Note that
$\mathbb E\bigl[\widehat C_{\mathcal X}'\bigr]=\frac{n'}{n}\,C_{\mathcal X}$ and that
$\widehat C_{\sigma,\lambda}'$ is the estimator \eqref{eq:C_dlam} of the $n'$
observations in $z'$ with regularization parameter $\lambda n/n'$; this is the origin of
the factor $n/n'$ in the bounds below.

We shall use the following lemmas; the proofs of Lemmas~\ref{operator-norm-lemma}, \ref{lem:stability-G}, \ref{lem:weighted-stability} and~\ref{lem:operator-bound} are deferred to Section~\ref{sec:Auxillary_results}.

\begin{lemma}[\cite{Pinelis1985,yurinsky1995sums}]\label{PINELIS:INEQUALITY}
Let $(\Omega,\mathcal{F},\mathbb{P})$ be a probability space, and let $\xi$ be an $\mathcal{E}$-valued random variable, where $\mathcal E$ is a real separable Hilbert space. Suppose there exist positive constants $L$ and $\varsigma$ such that
\begin{equation}\label{moment-equation}
\mathbb{E}\!\left[\big\|\xi-\mathbb{E}[\xi]\big\|_{\mathcal{E}}^{p}\right]
\le \frac{1}{2} p!\,\varsigma^{2} L^{p-2},
\qquad \forall\, p \ge 2 .
\end{equation}
If $\xi_1,\ldots,\xi_n$ are i.i.d.\ copies of $\xi$, then for every $n \in \mathbb{N}$ and $0<\delta<1$,
\[
\mathbb{P}
\left(
\left\|
\frac{1}{n}\sum_{i=1}^{n} \xi_i - \mathbb{E}[\xi]
\right\|_{\mathcal{E}}
\le
2\left(\frac{L}{n} + \frac{\varsigma}{\sqrt{n}}\right)
\log \left(\frac{2}{\delta}\right)
\right)
\ge 1-\delta .
\]
Furthermore, the moment condition~\eqref{moment-equation} is satisfied whenever
\[
\|\xi(\omega)\|_{\mathcal{E}} \le \frac{L}{2} \quad \text{almost surely},
\quad \text{and} \quad
\mathbb{E}\!\left[\|\xi\|_{\mathcal{E}}^{2}\right] \le \varsigma^{2}.
\]
\end{lemma}

\begin{lemma}\label{operator-norm-lemma}
Let Assumptions~\ref{kernel-bound} and~\ref{bound-Y-asssumption} hold true, and let
$\lambda >0$ and $\delta\in(0,1)$. Then, with probability at least $1-\delta$, we have
\[
\bigl\|
( \widehat{C}_{\mathcal Y,\mathcal X}'-{C_*}\widehat C_{\mathcal X}')\,
(C_\mathcal X+\lambda I)^{-1/2}
\bigr\|_{\mathcal  S_2(\mathcal H, \mathcal Y)}
\;\leq\;
\frac{4M\kappa}{n\sqrt{\lambda}}
\log\,\left( \frac{2}{\delta} \right)
+ 2M
\sqrt{
\frac{\mathcal{N}(\lambda)}{n}
}\log\,\left( \frac{2}{\delta} \right).
\]
\end{lemma}

\begin{lemma}\label{lem:stability-G}
Let Assumption~\ref{kernel-bound} hold true. If $\widehat C_{\sigma,\lambda}$ and $\widehat C_{\sigma,\lambda}'$ denote the minimizers of
$\mathcal R_{z,\sigma,\lambda}$ and  $\mathcal R_{z,\sigma,\lambda}'$ over $\mathcal S_2(\mathcal{H},\mathcal{Y})
$ respectively, then
\[
\|\widehat F_{\sigma,\lambda}-\widehat F_{\sigma,\lambda}'\|_{\mathcal G}
=\|\widehat C_{\sigma,\lambda}-\widehat C_{\sigma,\lambda}'\|_{\mathcal S_2(\mathcal H,\mathcal Y)}
\le\frac{\kappa\sigma|S|}{\lambda n}.
\]
\end{lemma}

\begin{lemma}\label{lem:weighted-stability}
Let Assumption~\ref{kernel-bound} hold true 
and $|S|$ denote the number of outliers. Let
$r_i':=y_i-\widehat C_{\sigma,\lambda}'\phi(x_i)$, $i\notin S$.
Suppose that
\begin{enumerate}
\item[(a)] $\|r_i'\|_{\mathcal Y}\le\sigma/2$ for all $i\notin S$;
\item[(b)] $|S|/n\le\lambda/(4\kappa^2)$.
\end{enumerate}
Then
\[
\bigl\|(\widehat C_{\sigma,\lambda}-\widehat C_{\sigma,\lambda}')\bigl(\widehat C_{\mathcal X}'+\lambda I\bigr)^{1/2}\bigr\|_{\mathcal S_2(\mathcal H,\mathcal Y)}
\le\frac{\kappa\sigma}{\sqrt{\lambda}}\cdot\frac{|S|}{n}.
\]
\end{lemma}

\begin{lemma}\label{lem:operator-bound}
Let Assumption~\ref{kernel-bound} hold true. Suppose that $\lambda >0$ and $\delta\in (0,1)$ satisfy the following condition 
\begin{equation}\label{eq:lambda-condition}
\biggl(\frac{2\kappa^2}{\lambda n}
+\sqrt{\frac{\kappa^2\mathcal N(\lambda)}{\lambda n}}\biggr)
\log\Bigl(\frac{2}{\delta}\Bigr)\le\frac14 .
\end{equation}
Then with probability at least $1-\delta$, we have
\begin{equation}\label{eq:D-half}
\frac{n'}{2n}\,(C_{\mathcal X}+\lambda I)
\;\preceq\;\widehat C_{\mathcal X}'+\lambda I
\;\preceq\;\frac32\,(C_{\mathcal X}+\lambda I)
\end{equation}
and consequently
\begin{equation}\label{eq:compare}
\bigl\|\bigl(\widehat C_{\mathcal X}'+\lambda I\bigr)^{-1/2}(C_{\mathcal X}+\lambda I)^{1/2}\bigr\|_{\mathrm{op}}
\le \sqrt{\frac{2n}{n'}}.
\end{equation}
\end{lemma}

The following lemma bounds the distance between the estimator $\widehat C_{\sigma,\lambda}$,
computed from the whole (contaminated) sample $z$, and its counterpart
$\widehat C'_{\sigma,\lambda}$, computed from the clean part $z'$, in the
$\mathcal S_2(L^2(\rho_{\mathcal X}),\mathcal Y)$ norm. Here $L^2 = L^2(\rho_{\mathcal X})$ denotes the space of square-integrable functions $f : \mathcal{X} \to \mathbb{R}$ with respect to the marginal distribution $\rho_{\mathcal X}$. For $\Gamma\in\mathcal S_2(\mathcal H,\mathcal Y)$, this norm is understood as
$\|\Gamma\|_{\mathcal S_2(L^2(\rho_{\mathcal X}),\mathcal Y)}
:=\|\Gamma C_{\mathcal X}^{1/2}\|_{\mathcal S_2(\mathcal H,\mathcal Y)}
=\|\Gamma\phi(\cdot)\|_{L^2(\rho_{\mathcal X},\mathcal Y)}$.

\begin{lemma}
[Stability in $L^2(\rho_{\mathcal X},\mathcal Y)$]\label{thm:stability-L2}
Let Assumption~\ref{kernel-bound} hold true, and let $\lambda >0$ and $\delta\in(0,1)$ satisfy 
\eqref{eq:lambda-condition}. Suppose that conditions (a) and (b) of
Lemma~\ref{lem:weighted-stability} are satisfied. Then, with probability
at least $1-\delta$, we have
\[
\|\widehat F_{\sigma,\lambda}-\widehat F_{\sigma,\lambda}'\|_{L^2(\rho_{\mathcal X},\mathcal Y)}
=\bigl\|\widehat C_{\sigma,\lambda}-\widehat C_{\sigma,\lambda}'\bigr\|_{\mathcal S_2(L^2(\rho_{\mathcal X}),\mathcal Y)}
\le\frac{\sqrt{2}\kappa\sigma|S|}{\sqrt{nn'\lambda}}.
\]
\end{lemma}

\begin{proof}
We have
\begin{align*}
\|\widehat F_{\sigma,\lambda}-\widehat F_{\sigma,\lambda}'\|_{L^2(\rho_{\mathcal X},\mathcal Y)}
&=\bigl\|(\widehat C_{\sigma,\lambda}-\widehat C_{\sigma,\lambda}')C_{\mathcal X}^{1/2}\bigr\|_{\mathcal S_2(\mathcal H,\mathcal Y)}\\
&\le\bigl\|(\widehat C_{\sigma,\lambda}-\widehat C_{\sigma,\lambda}')\bigl(\widehat C_{\mathcal X}'+\lambda I\bigr)^{1/2}\bigr\|_{\mathcal S_2(\mathcal H,\mathcal Y)}\,
\bigl\|\bigl(\widehat C_{\mathcal X}'+\lambda I\bigr)^{-1/2}(C_{\mathcal X}+\lambda I)^{1/2}\bigr\|_{\mathrm{op}}\\
&\qquad\times
\bigl\|(C_{\mathcal X}+\lambda I)^{-1/2}C_{\mathcal X}^{1/2}\bigr\|_{\mathrm{op}}.
\end{align*}
Under (a) and (b),
Lemma~\ref{lem:weighted-stability} bounds the first factor by
$\frac{\kappa\sigma}{\sqrt{\lambda}}\cdot\frac{|S|}{n}$. By
Lemma~\ref{lem:operator-bound}, the second factor is at
most $\sqrt{2n/n'}$ with probability at least $1-\delta$. Combining these estimates
completes the proof.
\end{proof}

Using the key lemmas and assumptions introduced above, the following theorem establishes an error bound for the proposed algorithm in the $\mathcal{S}_2(L^2, \mathcal{Y})$ norm.

\begin{theorem}[Error bound]\label{thm:huber-error}
Suppose that Assumptions~\ref{kernel-bound}--\ref{assump:source} hold true, that
the qualification of Tikhonov regularization covers the index function
$\varphi(t)\sqrt{t}$, and that $\lambda>0$ satisfies
\eqref{eq:lambda-condition} with $\delta$ replaced by $\delta/2$, that is,
\begin{equation}\label{eq:lambda-condition-half}
2\biggl(\frac{2\kappa^2}{\lambda n}
+\sqrt{\frac{\kappa^2\mathcal N(\lambda)}{\lambda n}}\biggr)
\log\Bigl(\frac{4}{\delta}\Bigr)\le\frac12 .
\end{equation}
Let $z$, $z'$ and $S$ be as in Definition~\ref{def:coupling}, and suppose
that conditions (a) and (b) of Lemma~\ref{lem:weighted-stability} are
satisfied. Then, with probability at
least $1-\delta$,
\begin{align*}
\bigl\|C_*-\widehat C_{\sigma,\lambda}\bigr\|_{\mathcal S_2(L^2(\rho_{\mathcal X}),\mathcal Y)}
\le{}& \frac{2n}{n'}\max\Bigl(1,\frac{1}{c_\varphi}\Bigr)\sqrt{\lambda}\,\varphi(\lambda)\,
   \|C_o\|_{\mathcal S_2(\mathcal H,\mathcal Y)}
 + \frac{\sqrt{2}\kappa\sigma|S|}{\sqrt{nn'\lambda}} \\
&+ \frac{n}{n'}\biggl(\frac{8M\kappa}{n\sqrt{\lambda}}
   + 4M\sqrt{\frac{\mathcal N(\lambda)}{n}}\biggr)
   \log\Bigl(\frac{4}{\delta}\Bigr).
\end{align*}
\end{theorem}

\begin{proof}
The proof uses two probabilistic estimates, each applied with $\delta/2$
in place of $\delta$.

First, by \eqref{eq:lambda-condition-half}, Lemma~\ref{lem:operator-bound}
applies with $\delta/2$ in place of $\delta$. Hence, with probability at
least $1-\delta/2$, both conclusions of Lemma~\ref{lem:operator-bound}
hold. Since the proof of Lemma~\ref{thm:stability-L2} uses no other
probabilistic estimate, its conclusion holds as well, that is,
\[
\bigl\|\widehat C_{\sigma,\lambda}'-\widehat C_{\sigma,\lambda}\bigr\|_{\mathcal S_2(L^2(\rho_{\mathcal X}),\mathcal Y)}
\le \sqrt{\frac{2n}{n'}}\cdot\frac{\kappa\sigma}{\sqrt{\lambda}}\cdot\frac{|S|}{n}.
\]

\noindent
By the triangle inequality and the stability bound above, we  have
\[
\bigl\|C_*-\widehat C_{\sigma,\lambda}\bigr\|_{\mathcal S_2(L^2(\rho_{\mathcal X}),\mathcal Y)}
\le \bigl\|C_*-\widehat C_{\sigma,\lambda}'\bigr\|_{\mathcal S_2(L^2(\rho_{\mathcal X}),\mathcal Y)}
  + \sqrt{\frac{2n}{n'}}\cdot\frac{\kappa\sigma}{\sqrt{\lambda}}\cdot\frac{|S|}{n}.
\]
Set $\bar C':=C_*\widehat C_{\mathcal X}'(\widehat C_{\mathcal X}'+\lambda I)^{-1}$.
Since $\|\Gamma\|_{\mathcal S_2(L^2(\rho_{\mathcal X}),\mathcal Y)}
=\|\Gamma C_{\mathcal X}^{1/2}\|_{\mathcal S_2(\mathcal H,\mathcal Y)}$ for every
$\Gamma\in\mathcal S_2(\mathcal H,\mathcal Y)$,
\[
\bigl\|C_*-\widehat C_{\sigma,\lambda}'\bigr\|_{\mathcal S_2(L^2(\rho_{\mathcal X}),\mathcal Y)}
\le T_1+T_2,
\]
where
\begin{align*}
T_1&:=\bigl\|(C_*-\bar C')C_{\mathcal X}^{1/2}\bigr\|_{\mathcal S_2(\mathcal H,\mathcal Y)},\\
T_2&:=\bigl\|(\bar C'-\widehat C_{\sigma,\lambda}')C_{\mathcal X}^{1/2}\bigr\|_{\mathcal S_2(\mathcal H,\mathcal Y)}.
\end{align*}

\smallskip
\noindent\emph{Bound for $T_1$.}
We have $C_*-\bar C'=\lambda C_*(\widehat C_{\mathcal X}'+\lambda I)^{-1}$,
and $C_*=C_o\varphi(C_{\mathcal X})$.
Factorizing through $(C_{\mathcal X}+\lambda I)^{\pm1/2}$ and
$(\widehat C_{\mathcal X}'+\lambda I)^{\pm1/2}$ and applying
\eqref{eq:compare} twice gives
\begin{align*}
T_1
&\le \frac{2n}{n'}\,\lambda\,\bigl\|(C_{\mathcal X}+\lambda I)^{-1/2}\varphi(C_{\mathcal X})\bigr\|_{\mathrm{op}}
   \,\|C_o\|_{\mathcal S_2(\mathcal H,\mathcal Y)}\\
&\le \frac{2n}{n'}\max\Bigl(1,\frac{1}{c_\varphi}\Bigr)\sqrt{\lambda}\,\varphi(\lambda)\,
   \|C_o\|_{\mathcal S_2(\mathcal H,\mathcal Y)}.
\end{align*}
The last step follows from Lemma~2 of \cite{Gupta_2025}, since the
qualification $1/2$ covers $\varphi$ whenever the qualification $1$ covers
$\varphi(t)\sqrt{t}$.

\smallskip
\noindent\emph{Bound for $T_2$.}
By condition (a), $\|r_i'\|_{\mathcal Y}\le\sigma$ for all $i\notin S$, so that
$\eta_\sigma(r_i')=1$ and the first-order condition \eqref{star} for
$\mathcal R_{z,\sigma,\lambda}'$, that is, with the sum restricted to $i\notin S$, reads
$\widehat C_{\sigma,\lambda}'\widehat C_{\mathcal X}'-\widehat C_{\mathcal Y,\mathcal X}'
+\lambda\widehat C_{\sigma,\lambda}'=0$. Hence
$\widehat C_{\sigma,\lambda}'=\widehat C_{\mathcal Y,\mathcal X}'
(\widehat C_{\mathcal X}'+\lambda I)^{-1}$ and
\[
\bar C'-\widehat C_{\sigma,\lambda}'
=(C_*\widehat C_{\mathcal X}'-\widehat C_{\mathcal Y,\mathcal X}')
 (\widehat C_{\mathcal X}'+\lambda I)^{-1}.
\]
Applying \eqref{eq:compare} twice yields
$\|(C_{\mathcal X}+\lambda I)^{1/2}(\widehat C_{\mathcal X}'+\lambda I)^{-1}
C_{\mathcal X}^{1/2}\|_{\mathrm{op}}\le 2n/n'$, so that
\[
T_{2}
\le \frac{2n}{n'}\,\bigl\|(C_*\widehat C_{\mathcal X}'-\widehat C_{\mathcal Y,\mathcal X}')
(C_{\mathcal X}+\lambda I)^{-1/2}\bigr\|_{\mathcal S_2(\mathcal H,\mathcal Y)}.
\]
Since $z'$ is an i.i.d.\ sample from $\rho$, Lemma~\ref{operator-norm-lemma},
applied with $\delta/2$ in place of $\delta$, gives, with
probability at least $1-\delta/2$,
\[
T_{2}\le \frac{n}{n'}\biggl(\frac{8M\kappa}{n\sqrt{\lambda}}
   + 4M\sqrt{\frac{\mathcal N(\lambda)}{n}}\biggr)\log\Bigl(\frac{4}{\delta}\Bigr).
\]

\smallskip
Collecting the bounds for $T_1$ and $T_{2}$ together with the
stability bound proves the claim.
\end{proof}

To apply Theorem~\ref{thm:huber-error}, the threshold $\sigma$ must be large
enough for condition (a) to hold. The following lemma shows that an explicit
choice suffices, and that for this choice the Huber estimator of the clean
part coincides with the kernel ridge regression estimator. The proof is
deferred to Section~\ref{sec:Auxillary_results}.

\begin{lemma}\label{lem:condition_a}
Let Assumptions~\ref{kernel-bound} and~\ref{bound-Y-asssumption} hold true, let $\lambda>0$ and
$\sigma \ge 2M_{\mathcal Y}\bigl(1+\tfrac{\kappa}{2\sqrt{\lambda}}\bigr)$. Then, 
$\widehat C_{\sigma,\lambda}'=\widehat C_{\mathcal Y,\mathcal X}'(\widehat C_{\mathcal X}'+\lambda I)^{-1}$ and
$\|r_i'\|_{\mathcal{Y}}\le \sigma/2$ for all $i\notin S$; that is,
condition (a) of Lemma~\ref{lem:weighted-stability} is satisfied almost surely.
\end{lemma}

Combining Lemma~\ref{lem:condition_a} with Theorem~\ref{thm:huber-error}, and noting
that condition (b) gives $n/n'\le 4/3$ whenever $\lambda\le\kappa^2$,
yields the following convergence rates.

\begin{corollary}[Rates under a general source condition]\label{cor:general}
Suppose that Assumptions~\ref{kernel-bound}--\ref{assump:source} hold true and that
the qualification of Tikhonov regularization covers $\varphi(t)\sqrt{t}$. Also, let Assumption \ref{eigendecay} hold, i.e.,
$\mathcal N(\lambda)\le c_b\lambda^{-1/b}$ for all $\lambda\in(0,1]$ and
some $b>1$, $c_b>0$. Set $\Psi(t):=t^{\frac12+\frac1{2b}}\varphi(t)$, and let
\[
\lambda=\Psi^{-1}\bigl(n^{-1/2}\bigr)
\qquad\text{and}\qquad
\sigma=2M_{\mathcal Y}\Bigl(1+\frac{\kappa}{2\sqrt{\lambda}}\Bigr).
\]
If, moreover,
\[
\frac{|S|}{n}\le\min\Bigl\{\frac{\lambda}{4\kappa^2},\ \lambda^{3/2}\varphi(\lambda)\Bigr\},
\]
then for every $\delta\in(0,1)$ and all sufficiently large $n$, with probability
at least $1-\delta$,
\[
\bigl\|C_*-\widehat C_{\sigma,\lambda}\bigr\|_{\mathcal S_2(L^2(\rho_{\mathcal X}),\mathcal Y)}
\le c_1\Bigl(\Psi^{-1}\bigl(n^{-1/2}\bigr)\Bigr)^{1/2}
\varphi\Bigl(\Psi^{-1}\bigl(n^{-1/2}\bigr)\Bigr)\log\Bigl(\frac{4}{\delta}\Bigr),
\]
where
\[
c_1:=\frac43\Bigl[2\max\{1,1/c_\varphi\}\,\|C_o\|_{\mathcal S_2(\mathcal H,\mathcal Y)}
+3\kappa(2+\kappa)M_{\mathcal Y}+8M\kappa\varphi(1)+4M\sqrt{c_b}\Bigr].
\]
\end{corollary}

\begin{corollary}[Rates under H\"older's source condition]\label{cor:holder}
Suppose that the assumptions of Corollary~\ref{cor:general} hold true with
$\varphi(t)=t^\nu$ for some $0<\nu\le\frac12$, so that
$\lambda=n^{-\frac{b}{2b\nu+b+1}}$.
If
\[
\frac{|S|}{n}\le\min\Bigl\{\frac{1}{4\kappa^2}\,n^{-\frac{b}{2b\nu+b+1}},\
n^{-\frac{2b\nu+3b}{4b\nu+2b+2}}\Bigr\},
\]
then, for all sufficiently large $n$, with probability at least $1-\delta$,
\[
\bigl\|C_*-\widehat C_{\sigma,\lambda}\bigr\|_{\mathcal S_2(L^2(\rho_{\mathcal X}),\mathcal Y)}
\le c_2\, n^{-\frac{2b\nu+b}{4b\nu+2b+2}}\log\Bigl(\frac{4}{\delta}\Bigr),
\]
where
$c_2:=\frac43\bigl[2\|C_o\|_{\mathcal S_2(\mathcal H,\mathcal Y)}+3\kappa(2+\kappa)M_{\mathcal Y}
+8M\kappa+4M\sqrt{c_b}\bigr]$.
\end{corollary}

\begin{remark}\label{rem:optimal}
Under the polynomial eigenvalue decay assumption, the convergence rates
obtained in Corollaries~\ref{cor:general} and~\ref{cor:holder} coincide
with the minimax optimal rates reported in \cite{rastogi2017optimal} and
\cite{blanchard2016optimalratesHolders} for the general and H\"older's source
condition, respectively. Since the uncontaminated model ($|S|=0$) is a
special case of the contaminated one, these lower bounds also apply in
the present setting. Hence the rates of Corollaries~\ref{cor:general}
and~\ref{cor:holder} are optimal, which confirms that the Huber estimator
attains the optimal rate of convergence under the stated assumptions, provided the number of outliers satisfies the restriction discussed in Remark~\ref{rem:contamination}. Moreover, without the polynomial
eigenvalue decay assumption, one can still use the trivial bound
$\mathcal N(\lambda)\le\kappa^2/\lambda$ in Theorem~\ref{thm:huber-error}
and derive estimates similar to those in Theorem~10 of
\cite{regularization}.
\end{remark}

\begin{remark}\label{rem:contamination}
Under H\"older's source condition, Corollary~\ref{cor:holder} shows that, for large $n$,
the Huber estimator retains the minimax optimal rate in the presence of up to
\[
  |S|\le n^{\theta},\qquad \theta:=\frac{2b\nu-b+2}{4b\nu+2b+2},
\]
outliers, that is, a fraction $|S|/n\le n^{\theta-1}$, with no assumption on the outliers.
The number of admissible outliers grows polynomially in $n$ whenever
$\nu>\frac12-\frac1b$, which holds for every $0<\nu\le\frac12$ if $1<b\le2$, and it
reaches $n^{1/(2b+1)}$ at $\nu=\frac12$; for $\nu<\frac12-\frac1b$ the result reduces to
the uncontaminated case. Enlarging this range through a sharper choice of the threshold
$\sigma$ is left for future work.
\end{remark}

{
\begin{remark}[Choice of the threshold $\sigma$]\label{rem:choice_sigma}
The choice of $\sigma$ is crucial for the Huber loss: it must be large enough for the
clean observations to receive full weight, but small enough for the outliers to be
down-weighted. For $i\in S$ let $r_i:=y_i-\widehat F_{\sigma,\lambda}(x_i)$, and let
$d_i:=\|y_i-\widehat F_{\sigma,\lambda}'(x_i)\|_{\mathcal Y}$ be the distance of the
$i$-th outlier from the fit of the clean part. Under
Assumptions~\ref{kernel-bound} and~\ref{bound-Y-asssumption} and condition~(b) of
Lemma~\ref{lem:weighted-stability}, if $\sigma$ falls in the range
\[
2M_{\mathcal Y}\Bigl(1+\frac{\kappa}{2\sqrt\lambda}\Bigr)\;\le\;\sigma\;<\;\frac45\min_{i\in S}d_i,
\]
then every clean observation receives full weight and every outlier is down-weighted,
i.e.\ $\|r_i\|_{\mathcal Y}>\sigma$ for all $i\in S$. The lower bound gives full weight
to the clean part by Lemma~\ref{lem:condition_a}, and the upper bound suffices because
Lemma~\ref{lem:stability-G} and~(b) give
$\bigl|\|r_i\|_{\mathcal Y}-d_i\bigr|\le\kappa^2\sigma|S|/(\lambda n)\le\sigma/4$.
The same estimate shows that if $\sigma\ge\frac43 d_i$, the $i$-th outlier enters the
estimator with full weight, as in kernel ridge regression. A threshold below the lower
bound, on the other hand, may discard useful clean samples.
\end{remark}}

\section{Convergence Analysis for Nystr\"om Subsampling}\label{sec:nystrom-convergence}

This section extends the analysis of Section~\ref{sec:convergence analysis} to
the Huber based Nystr\"om estimator $\widehat C_{m,\sigma,\lambda}$ of
Lemma~\ref{lem:huber-nystrom-operator}, which is computed by
Algorithm~\ref{alg:nystrom-irls-huber}. Throughout, $z$, $z'$ and $S$ are as in
Definition~\ref{def:coupling}, and the index set $J$ of the subsamples is
drawn randomly from $z$.
The $m$ subsamples are drawn from all $n$ observed inputs, without knowledge of
$S$, so some of them may be  outliers. We split $J$ into its clean and
contaminated parts,
\[
J':=J\setminus S,\qquad J'':=J\cap S,\qquad
m':=|J'|,\qquad m'':=|J''|,\qquad m=m'+m''.
\]

\noindent
\textbf{Nystr\"om estimator of the clean part}
Let $\widehat C_{m,\sigma,\lambda}'$ be the minimizer of
\[
\frac1n\sum_{i\notin S}\ell_\sigma\bigl(y_i-C(P\phi(x_i))\bigr)
+\lambda\|C\|_{\mathcal S_2(\mathcal H,\mathcal Y)}^2
\]
over $C\in\mathcal S_2(\mathcal H_m,\tilde{\mathcal Y})$, and set
\[
\widehat F_{m,\sigma,\lambda}':=\widehat C_{m,\sigma,\lambda}'\,P\phi(\cdot),\qquad
r_{m,i}':=y_i-\widehat C_{m,\sigma,\lambda}'\,P\phi(x_i),\quad i\notin S .
\]

Thus $\widehat C_{m,\sigma,\lambda}$ and $\widehat C_{m,\sigma,\lambda}'$ are
the counterparts of $\widehat C_{\sigma,\lambda}$ and
$\widehat C_{\sigma,\lambda}'$ associated with the feature map
$P\phi:\mathcal X\to\mathcal H_m$, which satisfies
$\|P\phi(x)\|_{\mathcal H}\le\kappa$ under Assumption~\ref{kernel-bound}, and
with the output space $\tilde{\mathcal Y}$, which contains $y_1,\dots,y_n$. We
shall use the following counterparts of conditions (a) and (b) of
Lemma~\ref{lem:weighted-stability}:
\begin{enumerate}
\item[(a$'$)] $\|r_{m,i}'\|_{\mathcal Y}\le\sigma/2$ for all $i\notin S$;
\item[(b)] $|S|/n\le\lambda/(4\kappa^2)$.
\end{enumerate}

The following lemma bounds the distance between the Nystr\"om estimator
computed from the contaminated sample and its counterpart for the clean part.
The proof is deferred to Section~\ref{sec:Auxillary_results}.

\begin{lemma}[Stability of the Nystr\"om estimator]\label{thm:nys-stability}
Let Assumption~\ref{kernel-bound} hold true. Then
\[
\|\widehat F_{m,\sigma,\lambda}-\widehat F_{m,\sigma,\lambda}'\|_{\mathcal G}
=\|\widehat C_{m,\sigma,\lambda}-\widehat C_{m,\sigma,\lambda}'\|_{\mathcal S_2(\mathcal H,\mathcal Y)}
\le\frac{\kappa\sigma|S|}{\lambda n}.
\]
If, in addition, $\lambda>0$ and $\delta\in(0,1)$ satisfy \eqref{eq:lambda-condition} and
conditions \textup{(a$'$)} and \textup{(b)} are satisfied, then, with
probability at least $1-\delta$,
\[
\|\widehat F_{m,\sigma,\lambda}-\widehat F_{m,\sigma,\lambda}'\|_{L^2(\rho_{\mathcal X},\mathcal Y)}
=\bigl\|\widehat C_{m,\sigma,\lambda}-\widehat C_{m,\sigma,\lambda}'\bigr\|_{\mathcal S_2(L^2(\rho_{\mathcal X}),\mathcal Y)}
\le\sqrt{\frac{2n}{n'}}\cdot\frac{\kappa\sigma}{\sqrt{\lambda}}\cdot\frac{|S|}{n}.
\]
\end{lemma}

\noindent
Lemma~\ref{thm:nys-stability} hold for every realization of $J$ and therefore
requires no condition on $m$, $m'$ or $m''$. Let
\[
\mathcal H_{m'}:=\operatorname{span}\{\phi(x_j):j\in J'\}\subseteq\mathcal H_m ,
\]
and let $P_c$ denote the orthogonal projection onto $\mathcal H_{m'}$. Note that only the
clean subsamples are distributed according to $\rho_{\mathcal X}$, so only they
can be controlled by Lemma~\ref{lem:proj-bound} below. 
Alongside $\mathcal N(\lambda)$, we also recall $\mathcal{N}_\infty(\lambda)$ as
\[
\mathcal N_\infty(\lambda)
:= \sup_{x\in\mathcal X}\bigl\|(C_\mathcal X+\lambda I)^{-1/2}\phi(x)\bigr\|_{\mathcal H}^2,
\qquad
\mathcal N_\infty(\lambda)\;\le\;\frac{\kappa^2}{\lambda},
\]
the last bound following from Assumption~\ref{kernel-bound}.

\begin{lemma}[{\cite[Lemma~6]{less_is_more}}]\label{lem:proj-bound}
Let Assumption~\ref{kernel-bound} hold  true, let $\tilde x_1,\dots,\tilde x_m$ be i.i.d.\ with
distribution $\rho_{\mathcal X}$, and let $P$ denote the orthogonal projection onto
$\mathcal H_m$.
If, for $0<\lambda\le\|C_{\mathcal X}\|_{\mathrm{op}}$ and $\delta\in(0,1)$, the number of subsamples satisfies
\begin{equation}\label{condition}
m \;\ge\; \bigl(67 \vee 5\,\mathcal N_\infty(\lambda)\bigr)\,
\log\,\left(\frac{4\kappa^2}{\lambda\delta}\right),
\end{equation}
then with probability at least $1-\delta$,
\[
\bigl\|(I-P)(C_\mathcal X+\lambda I)^{1/2}\bigr\|_{\mathrm{op}}^2 \;\le\; 3\lambda .
\]
\end{lemma}

Lemma~\ref{lem:proj-bound} requires subsamples drawn from $\rho_{\mathcal X}$.
The next lemma, whose proof is deferred to Section~\ref{sec:Auxillary_results}, is the analog of lemma \ref{lem:proj-bound} in the case of outliers.

\begin{lemma}[Projection bound with contaminated subsamples]\label{lem:nys-subsamples}
Let Assumption~\ref{kernel-bound} hold  true, let
$0<\lambda\le\|C_{\mathcal X}\|_{\mathrm{op}}$ and $\delta\in(0,1)$. Consider the condition 
\begin{equation}\label{eq:nys-mprime}
m'\;\ge\;\bigl(67\vee5\,\mathcal N_\infty(\lambda)\bigr)\,
\log\Bigl(\frac{4\kappa^2}{\lambda\delta}\Bigr).
\end{equation}
 With probability at least $1-\delta$, the
bound
\begin{equation}\label{eq:nys-proj-bound}
\bigl\|(I-P)(C_{\mathcal X}+\lambda I)^{1/2}\bigr\|_{\mathrm{op}}^2\le3\lambda
\end{equation}
holds whenever \eqref{eq:nys-mprime} is satisfied, whatever the value of $m''$.
Moreover, if $n''/n\le1/4$ and
\begin{equation}\label{eq:nys-m-lemma}
m\;\ge\;2\bigl(67\vee5\,\mathcal N_\infty(\lambda)\bigr)\,
\log\Bigl(\frac{8\kappa^2}{\lambda\delta}\Bigr),
\end{equation}
then $m'\ge m/2$ with probability at least $1-\delta/2$, and
\eqref{eq:nys-proj-bound} holds with probability at least $1-\delta$.
\end{lemma}

\begin{theorem}[Error bound for Nystr\"om subsampling]\label{thm:nys-error}
Suppose that Assumptions~\ref{kernel-bound}--\ref{assump:source} hold  true and that
the qualification of Tikhonov regularization covers the index function
$\varphi(t)\sqrt{t}$. Let $0<\lambda\le\|C_{\mathcal X}\|_{\mathrm{op}}$ satisfy
\eqref{eq:lambda-condition} with $\delta$ replaced by $\delta/3$, that is,
\begin{equation}\label{eq:nys-lambda-condition}
2\biggl(\frac{2\kappa^2}{\lambda n}
+\sqrt{\frac{\kappa^2\mathcal N(\lambda)}{\lambda n}}\biggr)
\log\Bigl(\frac{6}{\delta}\Bigr)\le\frac12 ,
\end{equation}
and let the number of subsamples satisfy
\begin{equation}\label{eq:nys-m-condition}
m\;\ge\;2\bigl(67\vee5\,\mathcal N_\infty(\lambda)\bigr)\,
\log\Bigl(\frac{24\kappa^2}{\lambda\delta}\Bigr).
\end{equation}
Let $z$, $z'$ and $S$ be as in Definition~\ref{def:coupling}, and suppose that
conditions \textup{(a$'$)} and \textup{(b)} are satisfied. Then, with
probability at least $1-\delta$,
\begin{align*}
\bigl\|C_*-\widehat C_{m,\sigma,\lambda}\bigr\|_{\mathcal S_2(L^2(\rho_{\mathcal X}),\mathcal Y)}
\le{}& \frac{8n}{n'}\max\Bigl(1,\frac{1}{c_\varphi}\Bigr)\sqrt{\lambda}\,\varphi(\lambda)\,
   \|C_o\|_{\mathcal S_2(\mathcal H,\mathcal Y)}
 + \sqrt{\frac{2n}{n'}}\cdot\frac{\kappa\sigma}{\sqrt{\lambda}}\cdot\frac{|S|}{n} \\
&+ \frac{n}{n'}\biggl(\frac{8M\kappa}{n\sqrt{\lambda}}
   + 4M\sqrt{\frac{\mathcal N(\lambda)}{n}}\biggr)
   \log\Bigl(\frac{6}{\delta}\Bigr).
\end{align*}
\end{theorem}

\begin{proof}
The proof uses three probabilistic estimates, each applied with $\delta/3$ in
place of $\delta$.

First, by \eqref{eq:nys-lambda-condition}, Lemma~\ref{lem:operator-bound}
applies with $\delta/3$. Hence, with probability at least $1-\delta/3$, both
of its conclusions hold, and so do \eqref{eq:compare} (see the proof of
Theorem~\ref{thm:huber-error}) and the conclusion of
Lemma~\ref{thm:nys-stability}, whose proof uses no other probabilistic
estimate. Moreover, \eqref{eq:D-half} implies
$(C_{\mathcal X}+\lambda I)^{-1/2}(\widehat C_{\mathcal X}'+\lambda I)(C_{\mathcal X}+\lambda I)^{-1/2}\preceq\frac32 I$,
and hence
\begin{equation}\label{eq:nys-compare}
\bigl\|(C_{\mathcal X}+\lambda I)^{-1/2}(\widehat C_{\mathcal X}'+\lambda I)^{1/2}\bigr\|_{\mathrm{op}}\le\sqrt{3/2}.
\end{equation}
Second, since $z'$ is an i.i.d.\ sample from $\rho$,
Lemma~\ref{operator-norm-lemma}, applied with $\delta/3$ in place of $\delta$,
gives, with probability at least $1-\delta/3$,
\begin{equation}\label{eq:nys-concentration}
\bigl\|(C_*\widehat C_{\mathcal X}'-\widehat C_{\mathcal Y,\mathcal X}')(C_{\mathcal X}+\lambda I)^{-1/2}\bigr\|_{\mathcal S_2(\mathcal H,\mathcal Y)}
\le\biggl(\frac{4M\kappa}{n\sqrt{\lambda}}
+2M\sqrt{\frac{\mathcal N(\lambda)}{n}}\biggr)\log\Bigl(\frac{6}{\delta}\Bigr).
\end{equation}
Third, \textup{(b)} and $\lambda\le\|C_{\mathcal X}\|_{\mathrm{op}}\le\kappa^2$
give $|S|/n\le1/4$, so \eqref{eq:nys-m-condition} and
Lemma~\ref{lem:nys-subsamples}, applied with $\delta/3$, yield, with
probability at least $1-\delta/3$,
\begin{equation}\label{eq:nys-proj}
\bigl\|(I-P)(C_{\mathcal X}+\lambda I)^{1/2}\bigr\|_{\mathrm{op}}
=\bigl\|(C_{\mathcal X}+\lambda I)^{1/2}(I-P)\bigr\|_{\mathrm{op}}\le\sqrt{3\lambda}.
\end{equation}
Recall
also that
$\|(C_{\mathcal X}+\lambda I)^{-1/2}C_{\mathcal X}^{1/2}\|_{\mathrm{op}}\le1$ by
spectral calculus.

By the triangle inequality and Lemma~\ref{thm:nys-stability},
\[
\bigl\|C_*-\widehat C_{m,\sigma,\lambda}\bigr\|_{\mathcal S_2(L^2(\rho_{\mathcal X}),\mathcal Y)}
\le\bigl\|C_*-\widehat C_{m,\sigma,\lambda}'\bigr\|_{\mathcal S_2(L^2(\rho_{\mathcal X}),\mathcal Y)}
+\sqrt{\frac{2n}{n'}}\cdot\frac{\kappa\sigma}{\sqrt{\lambda}}\cdot\frac{|S|}{n}.
\]
By \textup{(a$'$)}, all Huber weights of $\widehat C_{m,\sigma,\lambda}'$ are
equal to one. Hence  the sum restricted to $i\notin S$, gives
\[
\widehat C_{m,\sigma,\lambda}'
=\widehat C_{\mathcal Y,\mathcal X}'P\bigl(P\widehat C_{\mathcal X}'P+\lambda I\bigr)^{-1}.
\]
Consequently,
\[
\bigl\|C_*-\widehat C_{m,\sigma,\lambda}'\bigr\|_{\mathcal S_2(L^2(\rho_{\mathcal X}),\mathcal Y)}\le T_1+T_2,
\]
where
\begin{align*}
T_1&:=\bigl\|C_*\bigl[I-\widehat C_{\mathcal X}'P\bigl(P\widehat C_{\mathcal X}'P+\lambda I\bigr)^{-1}\bigr]
C_{\mathcal X}^{1/2}\bigr\|_{\mathcal S_2(\mathcal H,\mathcal Y)},\\
T_2&:=\bigl\|\bigl(C_*\widehat C_{\mathcal X}'-\widehat C_{\mathcal Y,\mathcal X}'\bigr)
P\bigl(P\widehat C_{\mathcal X}'P+\lambda I\bigr)^{-1}C_{\mathcal X}^{1/2}\bigr\|_{\mathcal S_2(\mathcal H,\mathcal Y)}.
\end{align*}
Since $P$ commutes with $P\widehat C_{\mathcal X}'P+\lambda I$, we have
$P\bigl(P\widehat C_{\mathcal X}'P+\lambda I\bigr)^{-1}
=P\bigl(P\widehat C_{\mathcal X}'P+\lambda I\bigr)^{-1}P$. Hence
\eqref{eq:nys-rudi} with $A=\widehat C_{\mathcal X}'$, together with
\eqref{eq:compare}, gives
\begin{equation}\label{eq:nys-sandwich}
\bigl\|(C_{\mathcal X}+\lambda I)^{1/2}P\bigl(P\widehat C_{\mathcal X}'P+\lambda I\bigr)^{-1}
(C_{\mathcal X}+\lambda I)^{1/2}\bigr\|_{\mathrm{op}}
\le\bigl\|(C_{\mathcal X}+\lambda I)^{1/2}(\widehat C_{\mathcal X}'+\lambda I)^{-1/2}\bigr\|_{\mathrm{op}}^2
\le\frac{2n}{n'} .
\end{equation}

\smallskip
\noindent\emph{Bound for $T_2$.}
By \eqref{eq:nys-sandwich} and \eqref{eq:nys-concentration},
\[
T_2\le\frac{2n}{n'}\,\bigl\|(C_*\widehat C_{\mathcal X}'-\widehat C_{\mathcal Y,\mathcal X}')
(C_{\mathcal X}+\lambda I)^{-1/2}\bigr\|_{\mathcal S_2(\mathcal H,\mathcal Y)}
\le\frac{n}{n'}\biggl(\frac{8M\kappa}{n\sqrt{\lambda}}
+4M\sqrt{\frac{\mathcal N(\lambda)}{n}}\biggr)\log\Bigl(\frac{6}{\delta}\Bigr).
\]

\smallskip
\noindent\emph{Bound for $T_1$.}
Since
$P-P\widehat C_{\mathcal X}'P\bigl(P\widehat C_{\mathcal X}'P+\lambda I\bigr)^{-1}
=\lambda P\bigl(P\widehat C_{\mathcal X}'P+\lambda I\bigr)^{-1}$, we have
\[
I-\widehat C_{\mathcal X}'P\bigl(P\widehat C_{\mathcal X}'P+\lambda I\bigr)^{-1}
=(I-P)\bigl[I-\widehat C_{\mathcal X}'P\bigl(P\widehat C_{\mathcal X}'P+\lambda I\bigr)^{-1}\bigr]
+\lambda P\bigl(P\widehat C_{\mathcal X}'P+\lambda I\bigr)^{-1},
\]
and hence $T_1\le T_{11}+T_{12}$, where
\begin{align*}
T_{11}&:=\bigl\|C_*(I-P)\bigl[I-\widehat C_{\mathcal X}'P\bigl(P\widehat C_{\mathcal X}'P+\lambda I\bigr)^{-1}\bigr]
C_{\mathcal X}^{1/2}\bigr\|_{\mathcal S_2(\mathcal H,\mathcal Y)},\\
T_{12}&:=\lambda\,\bigl\|C_*P\bigl(P\widehat C_{\mathcal X}'P+\lambda I\bigr)^{-1}
C_{\mathcal X}^{1/2}\bigr\|_{\mathcal S_2(\mathcal H,\mathcal Y)}.
\end{align*}
As in the bound for $T_1$ in the proof of Theorem~\ref{thm:huber-error},
\begin{equation}\label{eq:nys-source}
\bigl\|C_*(C_{\mathcal X}+\lambda I)^{-1/2}\bigr\|_{\mathcal S_2(\mathcal H,\mathcal Y)}
\le\max\Bigl(1,\frac{1}{c_\varphi}\Bigr)\frac{\varphi(\lambda)}{\sqrt{\lambda}}\,
\|C_o\|_{\mathcal S_2(\mathcal H,\mathcal Y)} .
\end{equation}
Together with \eqref{eq:nys-sandwich}, this gives
\[
T_{12}\le\frac{2n}{n'}\max\Bigl(1,\frac{1}{c_\varphi}\Bigr)\sqrt{\lambda}\,\varphi(\lambda)\,
\|C_o\|_{\mathcal S_2(\mathcal H,\mathcal Y)} .
\]
For $T_{11}$, since $(I-P)P=0$, we may replace $\widehat C_{\mathcal X}'$ by
$\widehat C_{\mathcal X}'+\lambda I$ inside the square brackets, and
\begin{multline*}
I-(\widehat C_{\mathcal X}'+\lambda I)P\bigl(P\widehat C_{\mathcal X}'P+\lambda I\bigr)^{-1}P\\
=(\widehat C_{\mathcal X}'+\lambda I)^{1/2}
\Bigl[I-(\widehat C_{\mathcal X}'+\lambda I)^{1/2}P\bigl(P\widehat C_{\mathcal X}'P+\lambda I\bigr)^{-1}P
(\widehat C_{\mathcal X}'+\lambda I)^{1/2}\Bigr]
(\widehat C_{\mathcal X}'+\lambda I)^{-1/2}.
\end{multline*}
By \eqref{eq:nys-rudi} with $A=\widehat C_{\mathcal X}'$, the positive operator
subtracted from $I$ in the square brackets has norm at most one, and hence so
does the operator in square brackets. Writing $I-P=(I-P)^2$ and using
\eqref{eq:nys-source}, \eqref{eq:nys-proj} twice, \eqref{eq:nys-compare} and
\eqref{eq:compare}, together with the fact that the operator in square brackets
and $(C_{\mathcal X}+\lambda I)^{-1/2}C_{\mathcal X}^{1/2}$ have norm at most
one, we obtain
\begin{align*}
T_{11}
&\le\bigl\|C_*(C_{\mathcal X}+\lambda I)^{-1/2}\bigr\|_{\mathcal S_2(\mathcal H,\mathcal Y)}\,
\bigl\|(C_{\mathcal X}+\lambda I)^{1/2}(I-P)\bigr\|_{\mathrm{op}}\,
\bigl\|(I-P)(C_{\mathcal X}+\lambda I)^{1/2}\bigr\|_{\mathrm{op}}\\
&\qquad\times
\bigl\|(C_{\mathcal X}+\lambda I)^{-1/2}(\widehat C_{\mathcal X}'+\lambda I)^{1/2}\bigr\|_{\mathrm{op}}\,
\bigl\|(\widehat C_{\mathcal X}'+\lambda I)^{-1/2}(C_{\mathcal X}+\lambda I)^{1/2}\bigr\|_{\mathrm{op}}\\
&\le\max\Bigl(1,\frac{1}{c_\varphi}\Bigr)\frac{\varphi(\lambda)}{\sqrt{\lambda}}\,
\|C_o\|_{\mathcal S_2(\mathcal H,\mathcal Y)}\cdot3\lambda\cdot\sqrt{3/2}\cdot\sqrt{2n/n'}
\le\frac{6n}{n'}\max\Bigl(1,\frac{1}{c_\varphi}\Bigr)\sqrt{\lambda}\,\varphi(\lambda)\,
\|C_o\|_{\mathcal S_2(\mathcal H,\mathcal Y)} ,
\end{align*}
where the last step uses $n/n'\ge1$.

\smallskip
Collecting the bounds for $T_{11}$, $T_{12}$ and $T_2$ together with the
stability bound proves the claim.
\end{proof}

For the threshold $\sigma$ of Corollary~\ref{cor:general}, condition (a$'$)
is satisfied as well: the proof of Lemma~\ref{lem:condition_a} applies with
$\phi$ replaced by $P\phi$ (see Section~\ref{sec:Auxillary_results}). Moreover,
since $\lambda\to0$ as $n\to\infty$, the requirement
$\lambda\le\|C_{\mathcal X}\|_{\mathrm{op}}$ of Theorem~\ref{thm:nys-error} hold
for all sufficiently large $n$. Theorem~\ref{thm:nys-error}, together with
$n/n'\le4/3$, therefore yields the following convergence rates.

\begin{corollary}[Rates for Nystr\"om subsampling]\label{cor:nys-rates}
Suppose that the assumptions of Corollary~\ref{cor:general} hold  true, including the
bound on $|S|/n$, and let $\widehat C_{m,\sigma,\lambda}$ be the Huber based
Nystr\"om estimator with $\lambda$ and $\sigma$ as in that corollary and with
\begin{equation}\label{eq:nys-m-rate}
m\;\ge\;2\Bigl(67\vee\frac{5\kappa^2}{\lambda}\Bigr)
\log\Bigl(\frac{24\kappa^2}{\lambda\delta}\Bigr)
\end{equation}
subsamples. Then, for all sufficiently large $n$, with probability at least
$1-\delta$,
\[
\bigl\|C_*-\widehat C_{m,\sigma,\lambda}\bigr\|_{\mathcal S_2(L^2(\rho_{\mathcal X}),\mathcal Y)}
\le\tilde c_1\Bigl(\Psi^{-1}\bigl(n^{-1/2}\bigr)\Bigr)^{1/2}
\varphi\Bigl(\Psi^{-1}\bigl(n^{-1/2}\bigr)\Bigr)\log\Bigl(\frac{6}{\delta}\Bigr),
\]
where
$\tilde c_1:=c_1+8\max(1,1/c_\varphi)\|C_o\|_{\mathcal S_2(\mathcal H,\mathcal Y)}$.
In particular, under the assumptions of Corollary~\ref{cor:holder}, including
its bound on $|S|/n$, and with
$m\ge2\bigl(67\vee5\kappa^2n^{\frac{b}{2b\nu+b+1}}\bigr)
\log\bigl(\frac{24\kappa^2}{\delta}\,n^{\frac{b}{2b\nu+b+1}}\bigr)$,
\[
\bigl\|C_*-\widehat C_{m,\sigma,\lambda}\bigr\|_{\mathcal S_2(L^2(\rho_{\mathcal X}),\mathcal Y)}
\le\tilde c_2\,n^{-\frac{2b\nu+b}{4b\nu+2b+2}}\log\Bigl(\frac{6}{\delta}\Bigr),
\qquad
\tilde c_2:=c_2+8\|C_o\|_{\mathcal S_2(\mathcal H,\mathcal Y)} .
\]
\end{corollary}

\begin{remark}\label{rem:nys-optimal}
The rates of Corollary~\ref{cor:nys-rates} coincide with those of
Corollaries~\ref{cor:general} and~\ref{cor:holder} and are therefore optimal
(see Remark~\ref{rem:optimal}), under the same restriction on the
contamination level. They are attained with
$m\asymp\lambda^{-1}\log(1/\lambda)$ subsamples, that is,
$m\asymp n^{\frac{b}{2b\nu+b+1}}\log n\ll n$ under H\"older's source condition,
so that Algorithm~\ref{alg:nystrom-irls-huber} requires
$O(pnm^2+pm^3)$ operations and $O(nm)$ memory. The contamination affects the
analysis in three places. First, through the loss, which is controlled by
Lemma~\ref{thm:nys-stability} independently of the projection and for every
realization of $J$. Second, through the size $n'$ of the clean part, which
costs the factor $n/n'\le4/3$. Third, through the $m''$ contaminated
subsamples, which only reduce the number $m'$ of subsamples entering the
projection bound (Lemma~\ref{lem:nys-subsamples}). This costs at most the
factor $2$ in \eqref{eq:nys-m-lemma}, and in the regime of
Corollary~\ref{cor:nys-rates} the projection bound holds for every realization
of $J$, even if all outliers are subsampled. For $S=\emptyset$,
Theorem~\ref{thm:nys-error} and Corollary~\ref{cor:nys-rates} yield the
corresponding results for the uncontaminated model.
\end{remark}

\section{Aggregation in Huber Regression}
\label{sec:aggregation}

\begin{figure}[t]
    \centering
    \includegraphics[width=0.75\linewidth]{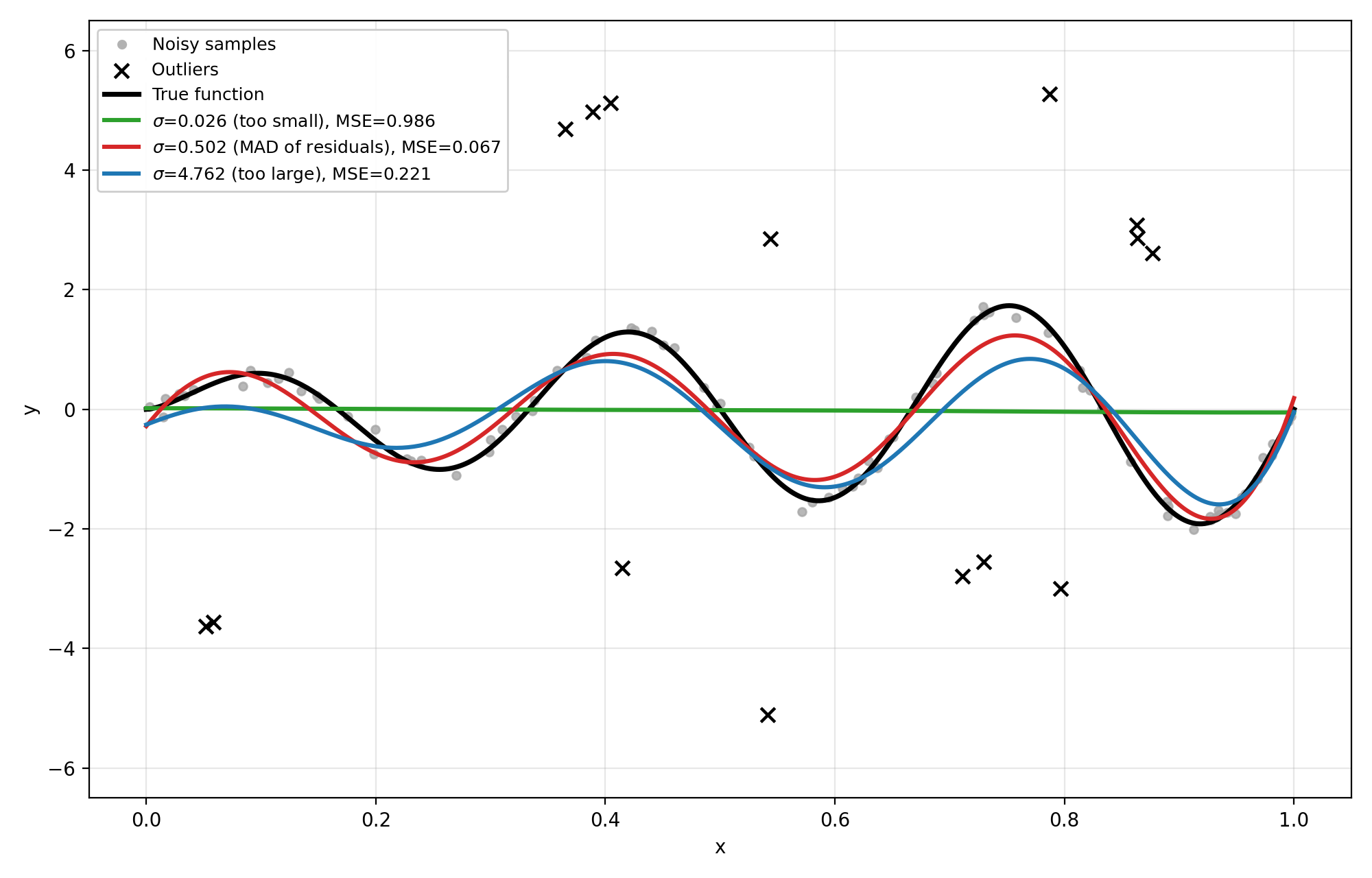}
    \caption{Sensitivity of the Huber fit to the threshold $\sigma$ on the $2\sqrt{x}\sin(6\pi x)$ function with outliers.  A too-small $\sigma$ underfits the clean signal; a too-large $\sigma$ fails to suppress the outliers; only a well-chosen $\sigma$ (via MAD) achieves the low error.}
    \label{fig:sigma_sensitivity}
\end{figure}

Careful selection of the threshold parameter $\sigma$ in the Huber loss plays a crucial role in the performance of adaptive Huber regression. Yet, selecting $\sigma$ appropriately is particularly delicate: too small a value discards useful information from samples, while too large a value fails to suppress the influence of outlying observations, and the optimal trade-off depends on unknown noise characteristics that are rarely available a priori. To demonstrate this, we consider $2\sqrt{x}\sin(6\pi x)$ as our true function and approximate it in the presence of outliers using three thresholds, as shown in Figure~\ref{fig:sigma_sensitivity}. The results show that $\sigma = 0.026$ (too small) underfits the signal
(MSE $= 0.986$), $\sigma = 4.762$ (too large) is dragged toward the outliers
(MSE $= 0.221$), while the intermediate $\sigma = 0.502$, obtained as the MAD of
the residuals of a preliminary KRR fit, balances the two effects
(MSE $= 0.067$), confirming the delicacy of threshold selection.

In the scalar setting, an aggregation approach has been developed for least squares to handle regularization parameter selection \cite{DBLP:conf/iclr/DinuHBNHEMPHZ23}, whereby a family of candidate estimators, indexed by the tuning parameter of interest, is combined into a single aggregated predictor whose risk adapts to the best choice within the family. Moreover, this idea was extended to infinite-dimensional outputs in \cite{holzleitner2026regularizedlearningfunctionaldata}, where a two-level aggregation approach was developed, allowing simultaneous aggregation over the choice of kernel as well as the regularization parameter $\lambda$.

Motivated by this observation, we adopt the aggregation approach
of~\cite{DBLP:conf/iclr/DinuHBNHEMPHZ23} to reduce the sensitivity of the Huber loss
to its threshold parameter. Specifically, given a base threshold $\sigma$ and
a finite grid of scalars $\{a_1,\dots,a_p\}$, we construct the Huber estimators
$\{f_1,\dots,f_p\}$ associated with the thresholds $\{a_1\sigma,\dots,a_p\sigma\}$ and
aggregate them to form a final predictor. One may consider the base threshold $\sigma$ as
the MAD of the residuals of a preliminary fit. Other popular choices are $1.345$ times
the normalized MAD, which corresponds to $95\%$ efficiency under Gaussian noise
\cite{huber2009robust}, an empirical quantile of the absolute residuals,
cross-validation, or a data-driven choice adapted to the sample size and the noise
moments \cite{sun2020adaptive,wang2021tuningfree}. As the results demonstrate, the
proposed aggregated predictor nearly attains the performance of the best estimator
chosen via oracle.

Let $\{f_1,\ldots,f_p\}$ be a fixed collection of
candidate predictors ($f_j \in \mathcal{G}$). We seek an aggregated predictor
\begin{equation*}
f_{\mathbf c}(x)=\sum_{j=1}^{p}c_jf_j(x)\in\mathcal Y,
\qquad \mathbf c=[c_1,\ldots,c_p]^{\top}\in\mathbb R^{p},
\end{equation*}
chosen to minimize the population Huber aggregation risk
\begin{equation*}
\mathcal R_{\sigma}(\mathbf c)
:=\mathcal R_{\sigma}(f_{\mathbf c})
=\mathbb E_{(X,Y)\sim\rho}\big[\ell_\sigma\big(Y-f_{\mathbf c}(X)\big)\big],
\end{equation*}
where $\sigma>0$ is the base threshold. We write $\mathbf c^{*}$ for a
minimizer of $\mathcal R_{\sigma}$ over $\mathbb R^p$.

\noindent
The Huber loss is convex, nonnegative and Fr\'echet differentiable, with gradient
\begin{equation}
\nabla\ell_\sigma(u)=2\,\eta_\sigma(u)\,u,
\label{eq:influence}
\end{equation}
where $\eta_\sigma$ is the Huber weight of Section~\ref{sec:preliminaries}, so that $\|\nabla\ell_\sigma(u)\|_{\mathcal Y}\le 2\sigma$ for every $u\in\mathcal Y$.

\subsubsection*{Empirical Weights}
Let the sample $z=\{(x_i,y_i)\}_{i=1}^n$ consist of $n'$ clean pairs and $n''=|S|$
outliers as in Section~\ref{sec:preliminaries}, with clean part
$z'=\{(x_i,y_i)\}_{i\notin S}$, where the clean pairs are drawn i.i.d.\ from $\rho$ and are independent of the candidates
$f_1,\ldots,f_p$. The outliers $\{(x_i,y_i)\}_{i\in S}\subset\mathcal X\times\mathcal Y$ are not drawn from $\rho$, and we make no assumption on their distribution. The empirical analogue of $\mathbf c^*$ is
\begin{equation}
\hat{\mathbf c}\in\arg\min_{\mathbf c\in\mathbb R^p} \mathcal R_{z,\sigma}(\mathbf c),
\qquad
\mathcal R_{z,\sigma}(\mathbf c):=\mathcal R_{z,\sigma}(f_{\mathbf c})
=\frac{1}{n}\sum_{i=1}^n \ell_\sigma\big(r_i(\mathbf c)\big),
\label{eq:huberobjective}
\end{equation}
where $r_i(\mathbf c)=y_i-f_{\mathbf c}(x_i)\in\mathcal Y$.

Let $F:\mathbb R^p\to\mathcal Y^{n}$, $F\mathbf c=(f_{\mathbf c}(x_1),\ldots,f_{\mathbf c}(x_n))$, where $\mathcal Y^{n}$ carries the inner product $\langle\mathbf u,\mathbf v\rangle_{\mathcal Y^n}=\sum_{i=1}^n\langle u_i,v_i\rangle_{\mathcal Y}$, and let $F^*:\mathcal Y^{n}\to\mathbb R^p$, $(F^*\mathbf u)_j=\sum_{i=1}^n\langle f_j(x_i),u_i\rangle_{\mathcal Y}$, be its adjoint.

\begin{proposition}[Characterization of $\mathbf c^*$ and $\hat{\mathbf c}$]
\label{prop:pop-optimal}
\label{prop:emp-optimal}
\begin{enumerate}
\item[(i)] If $\mathbb E\|f_j(X)\|_{\mathcal Y}^2<\infty$ for all $j$, then $\mathbf c^{*}$ minimizes $\mathcal R_\sigma$ if and only if
\begin{equation}
\mathbb E\big[\big\langle \nabla\ell_\sigma\big(Y-f_{\mathbf c^{*}}(X)\big),\,f_j(X)\big\rangle_{\mathcal Y}\big]=0,
\qquad j=1,\ldots,p.
\label{eq:pop-optimality}
\end{equation}
\item[(ii)] A vector $\hat{\mathbf c}$ minimizes $\mathcal R_{z,\sigma}$ if and only if
\begin{equation}
\frac{1}{n}\sum_{i=1}^n \big\langle\nabla\ell_\sigma\big(r_i(\hat{\mathbf c})\big),\,f_j(x_i)\big\rangle_{\mathcal Y}
=0,
\qquad j=1,\ldots,p.
\label{eq:empirical-optimality}
\end{equation}

\end{enumerate}
\end{proposition}
\begin{proof}
Since $\mathbf c\mapsto y-f_{\mathbf c}(x)$ is affine and $\ell_\sigma$ is convex, both risks are convex in $\mathbf c$. They are differentiable (for $\mathcal R_\sigma$ by dominated convergence, as $\|\nabla\ell_\sigma\|_{\mathcal Y}\le2\sigma$), so their minimizers are exactly the zeros of their gradients.

\end{proof}

\paragraph{Matrix form.} Let $W=\mathrm{diag}(w_1,\ldots,w_n)$ act on $\mathcal Y^{n}$ by $(W\mathbf u)_i=w_iu_i$, with
\begin{equation}
w_i = 2\,\eta_\sigma\big(r_i(\hat{\mathbf c})\big)=2\min\left\{1,\frac{\sigma}{\|r_i(\hat{\mathbf c})\|_{\mathcal Y}}\right\}.
\end{equation}
Then \eqref{eq:empirical-optimality} reads $F^*W(\mathbf y-F\hat{\mathbf c})=\mathbf 0$, or equivalently
\begin{equation}
F^*WF\,\hat{\mathbf c}=F^*W\mathbf y,
\label{eq:stationarity-matrix}
\end{equation}
where $(F^*WF)_{jk}=\sum_{i=1}^n w_i\langle f_j(x_i),f_k(x_i)\rangle_{\mathcal Y}$ and $(F^*W\mathbf y)_j=\sum_{i=1}^n w_i\langle f_j(x_i),y_i\rangle_{\mathcal Y}$. Since all weights are positive, $F^*WF$ is invertible whenever $F^*F$ is.

\begin{algorithm}[H]
\caption{Huber Aggregation}
\label{alg:rhla}
\begin{algorithmic}[1]
\Require Models $f_1,\ldots,f_p$ with $F^*F$ invertible,
threshold $\sigma>0$, tolerance $\tau>0$.
\State $F_{ij}\leftarrow f_j(x_i)$
\State $\mathbf c^{(0)}\leftarrow\big(F^*F\big)^{-1}F^*\mathbf y$
\Comment{least-squares aggregation, i.e.\ $W^{(0)}=2I_n$}
\For{$t=0,1,2,\ldots$}
  \State $r_i^{(t)}\leftarrow y_i-\sum_{j=1}^p c_j^{(t)}f_j(x_i)$,
  $\quad i=1,\ldots,n$
  \State $w_i^{(t)}\leftarrow 2\min\{1,\ \sigma/\|r_i^{(t)}\|_{\mathcal Y}\}$
  \State $W^{(t)}\leftarrow\mathrm{diag}(w_1^{(t)},\ldots,w_n^{(t)})$
  \State $\mathbf c^{(t+1)}\leftarrow\big(F^*W^{(t)}F\big)^{-1}F^*W^{(t)}\mathbf y$
  \If{$\|\mathbf c^{(t+1)}-\mathbf c^{(t)}\|_2<\tau$}
    \State \textbf{break}
  \EndIf
\EndFor
\State \Return $\hat{\mathbf c}\leftarrow\mathbf c^{(t+1)}$;
aggregated predictor $f_{\hat{\mathbf c}}=\sum_{j=1}^p \hat c_j f_j$
\end{algorithmic}
\end{algorithm}

\subsection{Risk Bound for Huber Aggregation}
\label{sec:huber-risk-bound}

We now turn to establishing error bounds for our aggregation-based adaptive Huber algorithm. Throughout, for $x\in\mathcal X$ let
$\Phi(x):\mathbb R^p\to\mathcal Y$ denote the linear map
$\Phi(x)\mathbf c = f_{\mathbf c}(x)=\sum_{j=1}^p c_jf_j(x)$, with
adjoint $\Phi(x)^*:\mathcal Y\to\mathbb R^p$,
$\big(\Phi(x)^*y\big)_j = \langle f_j(x),y\rangle_{\mathcal Y}$.

By Assumption~\ref{kernel-bound}, each $\|f_j(x)\|_{\mathcal{Y}}$ is bounded. Thus, there exists $B > 0$ such that
$\|f_j(x)\|_{\mathcal{Y}} \le B$ for every $1 \le j \le p$ and every $x\in\mathcal X$. Setting
$B_p := \sqrt{p}\,B$, we have
\begin{equation}\label{ass:bounded-features}
  \|\Phi(x)^*y\|_2 \le B_p \|y\|_{\mathcal{Y}},
  \qquad
  \|\Phi(x)\mathbf c\|_{\mathcal Y}\le B_p\|\mathbf c\|_2 .
\end{equation}

Next, we state a concentration lemma that follows from \cite{Pinelis1992,JMLR:onlearning}.

\begin{lemma}[Concentration lemma]
\label{lem:vector-bernstein}
Let $\mathcal E$ be a separable Hilbert space and let
$\xi_1,\ldots,\xi_n$ be i.i.d.\ zero-mean random elements of
$\mathcal E$ with $\|\xi_i\|_{\mathcal E}\le D$ almost surely. Then
for any $\delta\in(0,1)$, with probability at least $1-\delta$,
\begin{equation}
\Big\|\frac1n\sum_{i=1}^n \xi_i\Big\|_{\mathcal E} \;\le\;
\frac{D\sqrt{2\log(2/\delta)}}{\sqrt n}.
\end{equation}
\end{lemma}

\noindent
The proof technique for the risk bound follows from the analysis of \cite{DBLP:conf/iclr/DinuHBNHEMPHZ23,holzleitner2026regularizedlearningfunctionaldata}. Consider the Gram matrices and vectors
\begin{gather*}
  G=\Big(\langle f_j,f_k\rangle_{L^2(\rho_{\mathcal X},\mathcal Y)}\Big)_{j,k=1}^p,
  \qquad
  \widetilde G=\Big(\frac1n\sum_{i\notin S}\langle f_j(x_i),f_k(x_i)\rangle_{\mathcal Y}\Big)_{j,k=1}^p,
  \\
  \mathbf g=\Big(\langle f^*,f_j\rangle_{L^2(\rho_{\mathcal X},\mathcal Y)}\Big)_{j=1}^p,
  \qquad
  \widetilde{\mathbf g}=\Big(\frac1n\sum_{i\notin S}\langle y_i,f_j(x_i)\rangle_{\mathcal Y}\Big)_{j=1}^p .
\end{gather*}
In terms of $\Phi$, we have $\widetilde G=\frac1n\sum_{i\notin S}\Phi(x_i)^*\Phi(x_i)$ and $\widetilde{\mathbf g}=\frac1n\sum_{i\notin S}\Phi(x_i)^*y_i$.

As in these works, we assume that $\widetilde G$ is invertible with $\|\widetilde G^{-1}\|_{\mathrm{op}}\le C_G$ for a constant $C_G>0$. This is a condition on the candidates $f_1,\dots,f_p$, which must not be (nearly) linearly dependent. In practice, the conditioning of the empirical Gram matrix can be inspected, and nearly redundant candidates can be removed before aggregation with little loss, since their span is almost unchanged.  We also assume that $n$ is large enough and $|S|/n$ is small enough that
\begin{equation}
\label{eq:neumann-condition}
  \|G-\widetilde G\|_{\mathrm{op}} < \|\widetilde G^{-1}\|_{\mathrm{op}}^{-1}
\end{equation}
holds with probability at least $1-\delta$. Then $G$ is invertible, and
$\mathbf c^\dagger=G^{-1}\mathbf g
 =\arg\min_{\mathbf c\in\mathbb R^p}\|f_{\mathbf c}-f^*\|_{L^2(\rho_{\mathcal X},\mathcal Y)}$. We further assume that $\sigma$ dominates the residuals of the clean data, i.e., almost surely for $(X,Y)\sim\rho$,
\begin{equation}
\label{eq:sigma-condition}
\|Y-f_{\mathbf c^\dagger}(X)\|_{\mathcal Y}\le\frac\sigma2 .
\end{equation}
No such condition is imposed on the outliers. Under \eqref{eq:sigma-condition}, $\nabla\ell_\sigma(Y-f_{\mathbf c^\dagger}(X))=2(Y-f_{\mathbf c^\dagger}(X))$, so the left-hand side of \eqref{eq:pop-optimality} at $\mathbf c^\dagger$ equals $2(\mathbf g-G\mathbf c^\dagger)_j=0$. Hence $\mathbf c^\dagger$ also minimizes $\mathcal R_\sigma$.

\begin{theorem}[Error bound]
\label{thm:huber-excess-risk}
Let Assumptions~\ref{kernel-bound} and~\ref{bound-Y-asssumption}, equations \eqref{eq:neumann-condition} and \eqref{eq:sigma-condition} hold true, and let $\|\widetilde G^{-1}\|_{\mathrm{op}}\le C_G$. For $\delta\in(0,1)$, set
\begin{equation*}
\varepsilon_n:=\sqrt{\frac{2\log(2/\delta)}{n}}+\frac{|S|}{n},
\qquad
C:=\sigma B_p^2\,C_G,
\end{equation*}
and let $C\varepsilon_n\le\sigma/2$, that is, $B_p^2\,C_G\,\varepsilon_n\le 1/2$. Then, with probability at least $1-\delta$,
\begin{equation}
\label{eq:oracle}
\|f_{\hat{\mathbf c}}-f^*\|_{L^2(\rho_{\mathcal X},\mathcal Y)}
\;\le\;\min_{\mathbf c\in\mathbb R^p}\|f_{\mathbf c}-f^*\|_{L^2(\rho_{\mathcal X},\mathcal Y)}+C\varepsilon_n .
\end{equation}
\end{theorem}
\begin{proof}
Recall that $\ell_\sigma(u)=\|u\|_{\mathcal Y}^2$ and $\nabla\ell_\sigma(u)=2u$ for $\|u\|_{\mathcal Y}\le\sigma$. Let $\bar{\mathbf c}$ denote the minimizer of
\begin{equation*}
J(\mathbf c):=\frac1n\sum_{i\notin S}\|r_i(\mathbf c)\|_{\mathcal Y}^2+\frac1n\sum_{i\in S}\ell_\sigma(r_i(\mathbf c)).
\end{equation*}
The first sum has Hessian $2\widetilde G$, which is positive definite, and the second sum is convex, so $J$ is strongly convex and $\bar{\mathbf c}$ is unique. Setting the gradient to zero, we get
\begin{equation*}
\widetilde G\,\bar{\mathbf c}=\widetilde{\mathbf g}+\mathbf b,
\qquad
\mathbf b=\frac1{2n}\sum_{i\in S}\Phi(x_i)^*\nabla\ell_\sigma(r_i(\bar{\mathbf c})),
\qquad
\|\mathbf b\|_2\le\sigma B_p\frac{|S|}{n},
\end{equation*}
where the last bound uses $\|\nabla\ell_\sigma\|_{\mathcal Y}\le2\sigma$ and \eqref{ass:bounded-features}. Subtracting $\widetilde G\mathbf c^\dagger$ from both sides and inverting $\widetilde G$, we obtain
\begin{equation*}
\|\bar{\mathbf c}-\mathbf c^\dagger\|_2
\le C_G\Big(\|\widetilde{\mathbf g}-\widetilde G\mathbf c^\dagger\|_2+\|\mathbf b\|_2\Big).
\end{equation*}
Moreover, $\widetilde{\mathbf g}-\widetilde G\mathbf c^\dagger=\frac1n\sum_{i\notin S}\Phi(x_i)^*\big(y_i-f_{\mathbf c^\dagger}(x_i)\big)$, where the $n'\le n$ summands are i.i.d.\ with mean $\mathbf g-G\mathbf c^\dagger=\mathbf 0$ and, by \eqref{eq:sigma-condition}, norm at most $\sigma B_p/2$. Hence Lemma~\ref{lem:vector-bernstein} gives, with probability at least $1-\delta$,
\begin{equation}
\label{eq:coef-bound}
\|\bar{\mathbf c}-\mathbf c^\dagger\|_2
\le C_G\bigg(\frac{\sigma B_p}2\sqrt{\frac{2\log(2/\delta)}{n}}+\sigma B_p\frac{|S|}{n}\bigg)
<\frac{C\varepsilon_n}{B_p}.
\end{equation}
It follows that, for all $i\notin S$,
\begin{equation*}
\|r_i(\bar{\mathbf c})\|_{\mathcal Y}
\le\|y_i-f_{\mathbf c^\dagger}(x_i)\|_{\mathcal Y}+B_p\|\bar{\mathbf c}-\mathbf c^\dagger\|_2
<\frac\sigma2+C\varepsilon_n<\sigma .
\end{equation*}
By continuity, there exists a neighborhood $U$ of $\bar{\mathbf c}$ such that $\|r_i(\mathbf c)\|_{\mathcal Y}<\sigma$ for all $i\notin S$ and all $\mathbf c\in U$. Hence, $\mathcal R_{z,\sigma}=J$ on $U$. As $J$ is strongly convex, $\bar{\mathbf c}$ is a strict local minimizer of the convex function $\mathcal R_{z,\sigma}$, and hence its unique global minimizer, i.e.\ $\bar{\mathbf c}=\hat{\mathbf c}$.

Using the triangle inequality, \eqref{ass:bounded-features} and \eqref{eq:coef-bound}, we obtain
\begin{equation*}
\|f_{\hat{\mathbf c}}-f^*\|_{L^2(\rho_{\mathcal X},\mathcal Y)}
\le\|f_{\mathbf c^\dagger}-f^*\|_{L^2(\rho_{\mathcal X},\mathcal Y)}
+\|f_{\hat{\mathbf c}}-f_{\mathbf c^\dagger}\|_{L^2(\rho_{\mathcal X},\mathcal Y)}
\le\|f_{\mathbf c^\dagger}-f^*\|_{L^2(\rho_{\mathcal X},\mathcal Y)}+C\varepsilon_n,
\end{equation*}
and \eqref{eq:oracle} follows from the definition of $\mathbf c^\dagger$.
\end{proof}

\begin{corollary}
\label{cor:rates}
Under the assumptions of Theorem~\ref{thm:huber-excess-risk}, let $|S|/n\lesssim n^{-1/2}$. Then, with probability at least $1-\delta$,
\begin{equation*}
\|f_{\hat{\mathbf c}}-f^*\|_{L^2(\rho_{\mathcal X},\mathcal Y)}
\le\min_{\mathbf c\in\mathbb R^p}\|f_{\mathbf c}-f^*\|_{L^2(\rho_{\mathcal X},\mathcal Y)}+C'\sqrt{\log(2/\delta)}\;n^{-1/2},
\end{equation*}
where $C'>0$ is independent of $n$ and $\delta$.
\end{corollary}

Note that condition \ref{eq:sigma-condition} concerns only the threshold $\sigma$ used in the
aggregation step; the candidates $f_1,\dots,f_p$ may be computed
with any thresholds, including multiples of the MAD.

\section{Numerical Experiments}\label{sec:experiments}
We assess the practical benefit of the Huber-loss estimator with the proposed aggregated threshold selection. Section~\ref{sec:huber-vs-KRR} compares the aggregated Huber estimator, Huber(Agg), with kernel ridge regression (KRR) on a collection of synthetic toy problems with outlier contamination. Section~\ref{sec:mad-vs-agg} then keeps the Huber loss fixed and compares the MAD (median absolute deviation) threshold alone with aggregation approach, on toy problems and on a signal-denoising task under severe contamination. There we also compare the full-sample aggregated estimator with a Nystr\"om-subsampled version, to assess the trade-off between reconstruction fidelity and computational cost. Finally, Section~\ref{Image_section} applies the framework to a high-dimensional operator-learning problem, CT image reconstruction, in which the inverse Radon transform is learned as a map from sinograms in $\mathbb{R}^{9940}$ to images in $\mathbb{R}^{10000}$; there we compare KRR, Huber regression with the MAD threshold, and the aggregated Huber estimator together with its Nystr\"om approximation, under region-corruption and salt-and-pepper outliers. In every comparison, the competing estimators are trained on identical contaminated data and tuned with matched hyperparameter-selection procedures, so that any difference in test performance can be attributed to the choice of loss function and threshold parameter.

\subsection{Huber Regression versus KRR}
\label{sec:huber-vs-KRR}

We first compare the Huber estimator, with its threshold selected by the proposed aggregation approach, against KRR on synthetic toy datasets. Both use the RBF kernel $k(x,t) = \exp(-\gamma (x-t)^2)$. The comparison spans nine target functions of varying smoothness and shape (e.g.\ damped sinusoids, the Runge function, a sigmoid step), evaluated on $n=100$ points $x_i \sim \mathrm{Uniform}(0,1)$. Each target is corrupted by Gaussian noise $\mathcal{N}(0,0.1^2)$, after which $15\%$ of the $100$ points ($15$ points) are randomly selected and given an additional shock of $\pm 4$ to simulate outliers. Both estimators are fit to this same corrupted response, so any difference in performance reflects the estimator rather than differences in the training data.

Data are split $70/30$ into training and validation sets, with outliers free to fall in either split. The ridge penalty $\lambda$ is chosen from a $25$-point logarithmic grid on $[10^{-5},10^{-1}]$ by minimizing the validation error.
% TODO: confirm that lambda is tuned separately for each threshold, and cite the section defining the aggregation procedure.
For Huber(Agg), a base Huber predictor is fit for each candidate threshold, and the resulting predictors are combined by the proposed aggregation procedure, so that no single value of $\sigma$ has to be fixed in advance. Test performance is measured by MSE against the noise-free target function on a dense grid of $400$ points.

\begin{figure}[h!]
    \centering
    \includegraphics[width=1\linewidth,height=1\textheight,keepaspectratio]{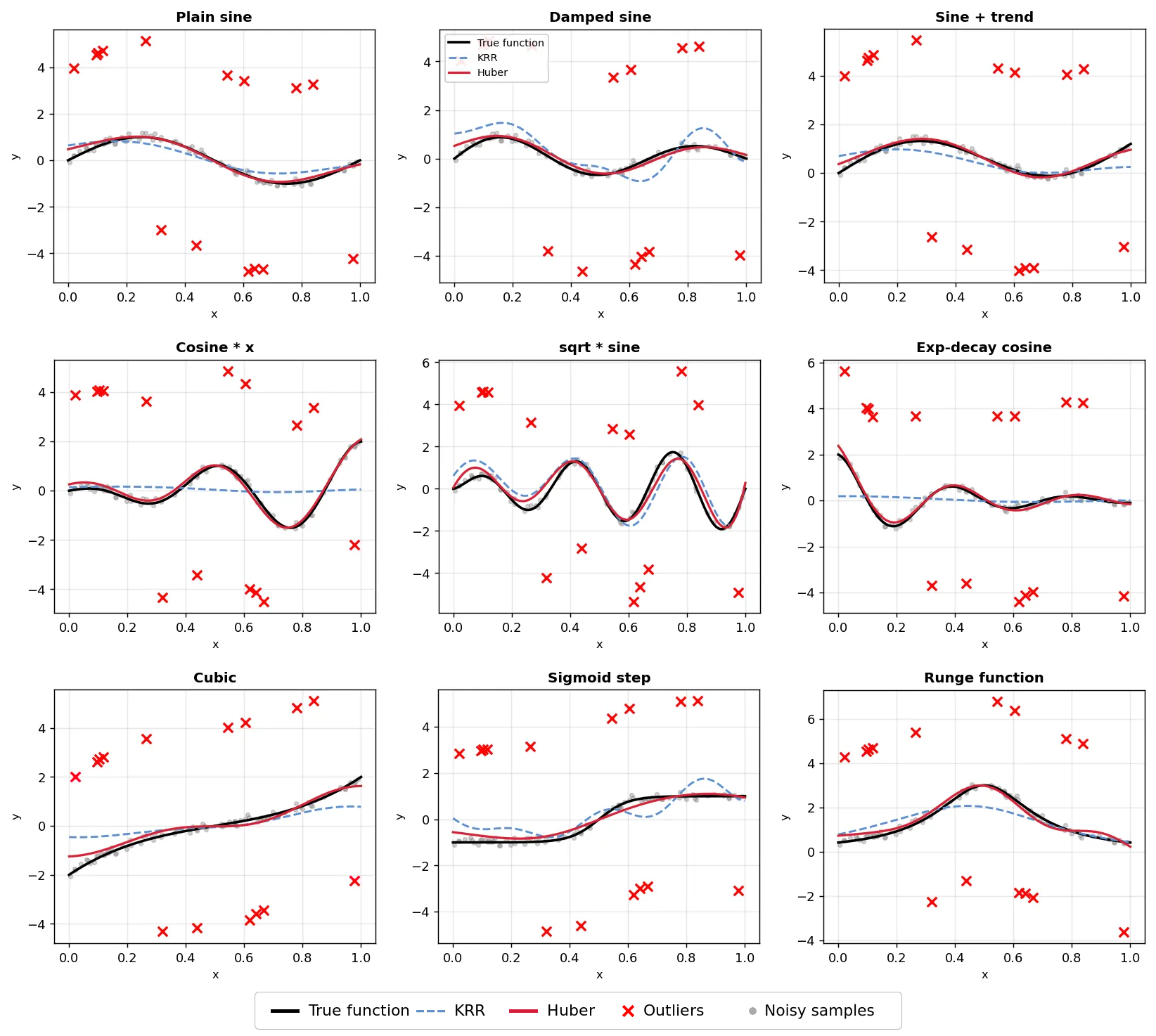}
    \caption{Nine target functions, each fit by KRR and by Huber(Agg) on the same $15\%$-outlier-contaminated data.}
    \label{Huber_synthetic}
\end{figure}

Table~\ref{tab:results} and Figure~\ref{Huber_synthetic} report the results. Huber(Agg) attains lower test MSE than KRR on \emph{all nine} functions. The average test MSE falls from $0.2093$ for KRR to $0.0344$ for Huber(Agg), a reduction of about $83.6\%$, with per-function gains ranging from about $67\%$ (sqrt$\times$sine) to about $97\%$ (exp-decay cosine). These gains reflect the fact that the Huber loss down-weights large-residual points during fitting, which limits the influence of the injected outliers relative to a square-loss fit on the same contaminated data.

\begin{table}[h!]
\centering
\begin{tabular}{lccc}
\toprule
Target function & KRR (MSE) & Huber(Agg) (MSE) & Reduction \\
\midrule
Damped sine         & 0.1089 & 0.0221 & 80\% \\
Plain sine          & 0.0641 & 0.0160 & 75\% \\
Runge function      & 0.2251 & 0.0313 & 86\% \\
Cubic               & 0.1794 & 0.0441 & 75\% \\
Sine + trend        & 0.0975 & 0.0125 & 87\% \\
Sigmoid step        & 0.2584 & 0.0439 & 83\% \\
Cosine $\times$ $x$ & 0.2785 & 0.0222 & 92\% \\
sqrt $\times$ sine  & 0.3257 & 0.1065 & 67\% \\
Exp-decay cosine    & 0.3465 & 0.0113 & 97\% \\
\midrule
\textbf{Average}    & \textbf{0.2093} & \textbf{0.0344} & \textbf{83.6\%} \\
\bottomrule
\end{tabular}
\caption{Test MSE of KRR and Huber(Agg), both trained on the same outlier-contaminated data.}
\label{tab:results}
\end{table}

\newpage

\subsection{Aggregation versus the MAD Threshold}
\label{sec:mad-vs-agg}

Having compared Huber(Agg) with KRR, we next demonstrate that the proposed aggregation approach outperforms Huber regression with the threshold selected by the standard MAD rule. Here the loss function is the same for all methods, so any difference in performance is due to how the threshold is chosen. We compare three estimators: Huber(MAD), where $\sigma$ is set to the scaled median absolute deviation of the residuals; Huber(Agg), our aggregated predictor; and Huber(Best), which uses the single threshold with the lowest test error. Since Huber(Best) requires access to the test set, it is not a practical method and serves only as a single-threshold oracle. The comparison is carried out in the toy setting (Section~\ref{sec:toy}) and in a signal-denoising setting (Section~\ref{signal_severe}), the latter under a much heavier degree of contamination to stress-test the approach.

\subsubsection{Toy Datasets}\label{sec:toy}

\begin{figure}[h!]
    \centering
    \includegraphics[width=1\linewidth,height=1\textheight,keepaspectratio]{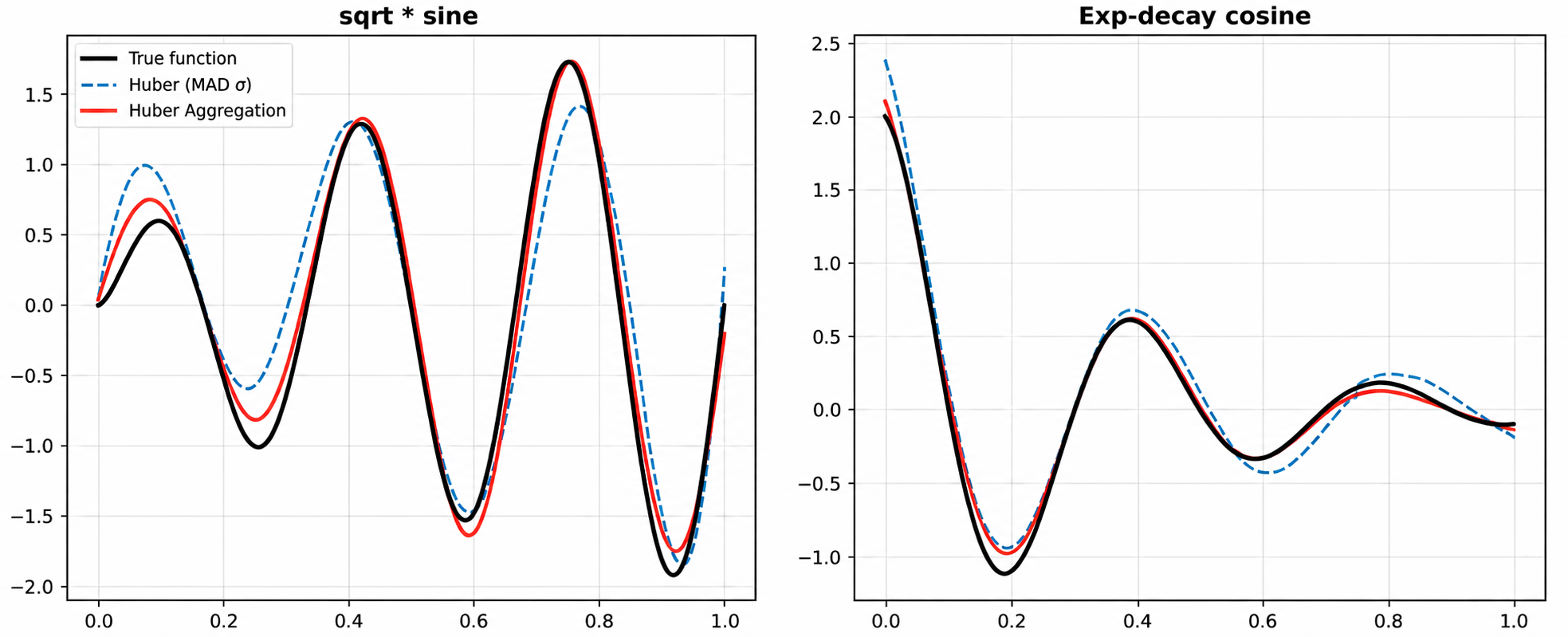}
    \caption{Comparison of Huber regression with $\sigma$ chosen via MAD vs.\ via aggregation.}
    \label{Huber_aggregation}
\end{figure}

We consider two of the toy datasets from Section~\ref{sec:huber-vs-KRR}, sqrt$\times$sine and exp-decay cosine, with the same contaminated data and tuning protocol. For Huber(MAD), $\sigma$ is computed once per function and held fixed while $\lambda$ is selected. The results are summarized in Table~\ref{tab:huber_results} and Figure~\ref{Huber_aggregation}. Huber(Agg) reduces test MSE relative to Huber(MAD) by $44.0\%$ on sqrt$\times$sine and by $74.0\%$ on exp-decay cosine.

\begin{table}[htbp]
\centering
\begin{tabular}{lccc}
\toprule
Function & Huber(MAD) & Huber(Best) & Huber(Agg) \\
\midrule
sqrt $\times$ sine & 0.1902 & 0.1045 & 0.1065 \\
Exp-decay cosine   & 0.0435 & 0.0102 & 0.0113 \\
\bottomrule
\end{tabular}
\caption{Test MSE for the three Huber predictors.}
\label{tab:huber_results}
\end{table}

\textbf{Remark.} Huber(Agg) reduces the test MSE relative to Huber(MAD) by about $44\%$ on sqrt$\times$sine and $74\%$ on exp-decay cosine, and stays within about $2\%$ and $11\%$, respectively, of the single-threshold oracle Huber(Best), without access to the test set.

\subsubsection{Signal Denoising under Severe Contamination}\label{signal_severe}

This experiment evaluates the robustness of KRR and the Huber based estimators under a heavy degree of outlier contamination, and tests whether the aggregated threshold-selection approach helps in this setting. The task is to map noisy discrete cosine transform (DCT) features back to their clean time-domain signal segments. The synthetic one-dimensional signals are sampled at $f_s = 1000$~Hz, with each signal a superposition of two sinusoids with randomly drawn frequencies ($f_1 \in [30,90]$~Hz, $f_2 \in [100,220]$~Hz), amplitudes, and phases; each signal contains $16{,}384$ samples, sliced into $128$ non-overlapping segments of length $L=128$. The input features are the $128$ orthonormal DCT coefficients of the noisy segments, the targets are the corresponding clean time-domain segments, and all features are standardized to zero mean and unit variance using training-set statistics prior to training.

The training set consists of $20$ full signals ($2{,}560$ segments) with background additive Gaussian noise at standard deviation $0.5$ applied to the inputs, further split chronologically into an $80\%$ sub-training set and a $20\%$ validation set for hyperparameter tuning. To probe the limits of robust regression, severe outliers are injected exclusively into the targets of the training set, with $50\%$ of the training target segments corrupted by impulsive spikes, affecting between $10$ and $40$ samples per corrupted segment; the inputs are left unchanged by this corruption. The test set comprises $100$ full signals ($12{,}800$ segments) with background Gaussian noise at standard deviation $0.7$ applied to the inputs and contains no outlier spikes, so that evaluation purely measures each model's ability to recover the true underlying signal despite being trained on heavily corrupted data. All methods employ an RBF kernel and are tuned over an identical grid of $10$ logarithmically spaced values each for the kernel bandwidth $\gamma \in [10^{-4},10^{2}]$ and the regularization parameter $\lambda \in [10^{-6},10^{-2}]$, selected by validation MSE. The Huber estimators are solved via iteratively reweighted least squares (IRLS), and Huber(MAD) denotes the variant whose threshold is estimated via the median absolute deviation (MAD). The experiment is repeated $100$ times to assess the stability of the results, and performance is reported as test MSE. Note that this contamination level lies well outside the regime covered by our analysis, which requires $|S|/n\le\lambda/(4\kappa^2)\le 1/4$; the experiment is therefore a stress test of the method rather than an illustration of the bounds.

The results highlight the limitations of standard threshold estimation under severe contamination and the effectiveness of the proposed aggregation approach. Full KRR gave a baseline test MSE of $0.655023$. Under this $50\%$ contamination rate the standard Huber(MAD) approach also struggled, only modestly improving on the baseline at $0.489201$. In contrast, our proposed Huber(Agg) approach achieved a substantially lower error of $0.193710$, far outperforming Huber(MAD). Huber(Agg) performed nearly identically to Huber(Best) ($0.185976$) --- the single-threshold oracle obtained by selecting the optimal threshold with direct access to the test set --- indicating that the aggregated approach recovers near-oracle performance even under severe label contamination.

We next evaluate whether this Huber(Agg) estimator can be approximated with a Nystr\"om subsample without materially sacrificing accuracy, while substantially reducing training cost. The full Huber(Agg) model is fit on the $2{,}048$ sub-training segments, while the Nystr\"om variants approximate the kernel using random subsamples equal to $1\%$, $2\%$, $5\%$, and $10\%$ of the sub-training set ($20$, $41$, $102$, and $205$ subsamples, respectively). Note that, after obtaining Nystr\"om predictors (for a fixed subsample) for different thresholds, we aggregate them in the same fashion. Each of the  base Huber predictors (one per threshold) was obtained with $30$ IRLS iterations, and the final aggregated predictor was likewise obtained with $30$ IRLS iterations. Table~\ref{tab:nystrom-huber-agg} reports test MSE and training time for each configuration, averaged over $100$ independent trials.

Test error decreases monotonically as the subsample fraction grows, with the $10\%$ configuration ($m=205$) achieving a test MSE of $0.194221$, close to the full Huber(Agg) model's $0.193710 $ obtained using all $2{,}048$ sub-training points. This near-identical accuracy is achieved at a fraction of the computational cost: training time falls from $74.084$s for the full model to $5.442$s at $10\%$ subsamples, a $13.61\times$ speedup. These results indicate that the aggregated Huber threshold-selection procedure is compatible with Nystr\"om approximation, and that a subsample fraction of around $10\%$ offers a favorable trade-off between robustness and computational efficiency under severe contamination.

\begin{table}[h]
\centering
\caption{Full Huber(Agg) vs.\ Nyström Huber(Agg) for signal denoising.}
\label{tab:nystrom-huber-agg}
\begin{tabular}{lrrr}
\toprule
Method & $m$ & Test MSE & Time (s) \\
\midrule
Full Huber(Agg)        & 2048 & 0.193710 & 74.084 \\
Nyström Huber(Agg) 1\%  & 20   & 0.579467 & 1.882 \\
Nyström Huber(Agg) 2\%  & 41   & 0.531304 & 2.192 \\
Nyström Huber(Agg) 5\%  & 102  & 0.335469 & 3.071 \\
Nyström Huber(Agg) 10\% & 205  & 0.194221 & 5.442 \\
\bottomrule
\end{tabular}
\end{table}

\subsection{Image Reconstruction}\label{Image_section}
A natural and practically significant application of our Huber based operator learning framework is found in computed tomography (CT) image reconstruction, where the operator of interest is the Radon transform $\mathcal{R}$, which maps an image $f$ to its sinogram $\mathcal{R}f$ acquired over a finite collection of projection angles. Instead of analytically inverting this map, we formulate CT reconstruction as the task of \emph{learning the inverse Radon transform directly from data}, treating $\mathcal{R}^{-1}$ as the target operator to be estimated using Huber estimator together with its Nystr\"om approximation. We employ the \emph{Faces} dataset~\cite{bainbridge2013intrinsic}, resizing each image uniformly to $100 \times 100$ pixels and converting it to grayscale. For each image $f$, the associated sinogram $\mathcal{R}f$ is obtained using $70$ projection angles evenly spaced over $[0^\circ,180^\circ]$, with $142$ detectors per projection, resulting in input-output pairs $(\mathcal{R}f, f) \in \mathbb{R}^{9940} \times \mathbb{R}^{10000}$. The learning problem thus consists of approximating the map $\mathcal{R}f \mapsto f$ — the inverse Radon transform — directly from these paired observations, using a Gaussian radial basis function (RBF) kernel.

To assess robustness to label corruption, we inject outliers into the training set only. We randomly select $5\%$ of the $6{,}800$ training pairs and corrupt their target images, leaving the corresponding sinograms unchanged, so that the selected pairs no longer follow the relation $\mathcal{R}f\mapsto f$. Each selected target receives one of two outlier types: (1) \emph{region corruption}, in which a rectangular region covering approximately $35\%$ of the image area is overwritten with a solid black, solid white, or random-noise block; and (2) \emph{salt-and-pepper} corruption, in which approximately $8\%$ of the pixels are randomly set to $0$ or $1$. The $500$ test pairs are left uncorrupted, and PSNR is computed against the clean test images. This controlled contamination allows a direct comparison of the robustness of Huber regression and standard KRR at a known level of label corruption.

\begin{figure}[h]
\centering
\includegraphics[width=1\linewidth]{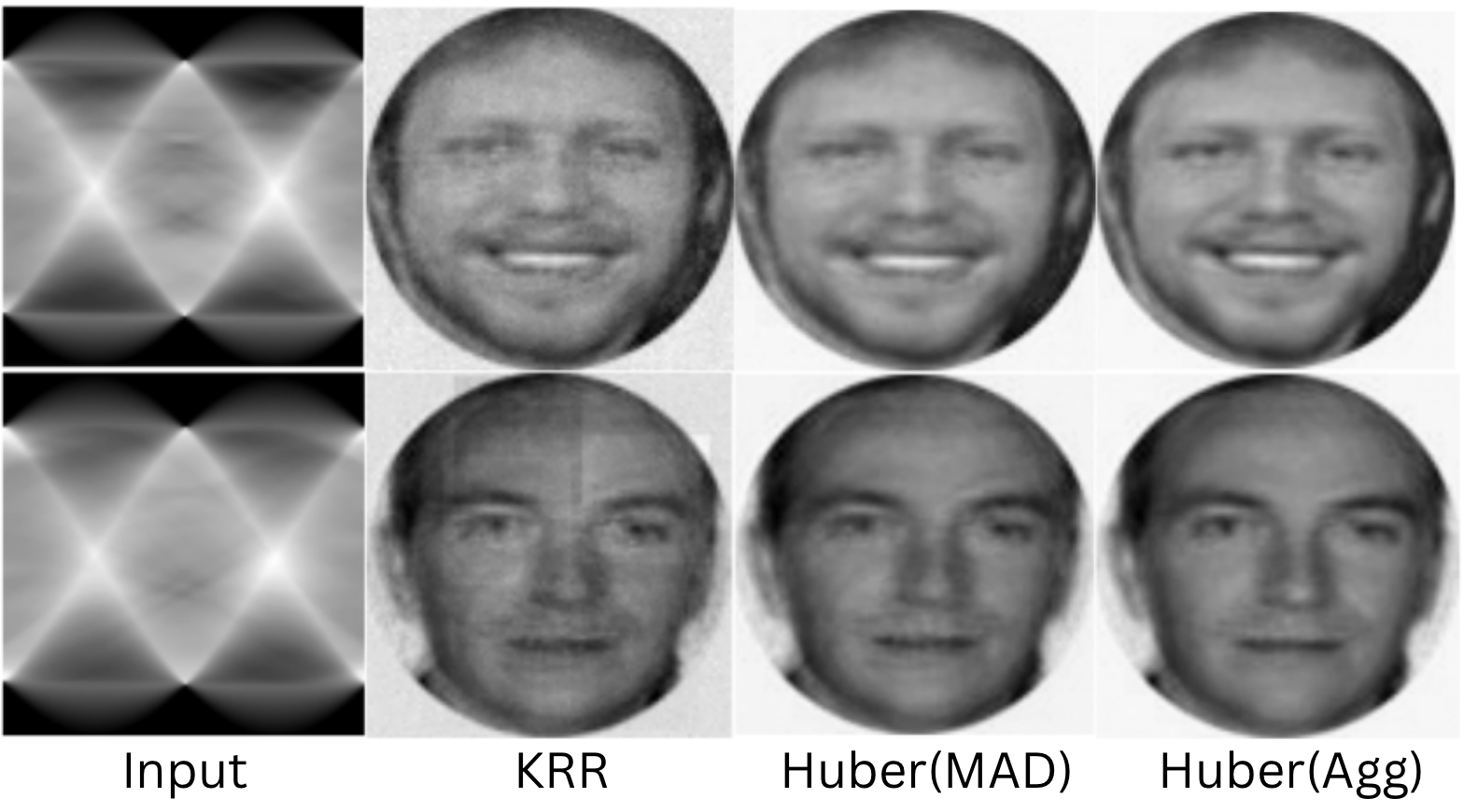}
\caption{Reconstructions of two clean test sinograms by KRR, Huber (MAD) and Huber (Agg), all trained on the same contaminated training set. The KRR reconstructions inherit the training outliers: salt-and-pepper noise (top) and a block artifact (bottom).}
\label{fig:image_reconstruction}
\end{figure}

Moreover, we compare the Huber estimator with the threshold $\sigma$ chosen via the MAD rule against the proposed adaptive Huber estimator(Huber Agg). Each of the  base Huber predictors (one per threshold) was obtained with $30$ IRLS iterations, and the final aggregated predictor was likewise obtained with $30$ IRLS iterations. For demonstration, we present two reconstructed sample images obtained via each method in Figure~\ref{fig:image_reconstruction}. Table~\ref{tab:psnr_comparison} reports the average PSNR for each method.

\begin{table}[h]
\centering
\caption{PSNR comparison across methods}
\label{tab:psnr_comparison}
\begin{tabular}{lccc}
\toprule
Method & KRR & Huber (MAD) & Huber (Agg) \\
\midrule
PSNR (dB) & 23.4 & 25.9 & 27.21 \\
\bottomrule
\end{tabular}
\end{table}

We further evaluate whether the Huber(Agg) estimator can be approximated with a Nystr\"om subsampling method, while substantially reducing training cost. The full Huber(Agg) model is fit on the entire $6{,}800$-image base training set, while the Nystr\"om variants approximate the kernel using random subsamples equal to $10\%$, $20\%$, and $30\%$ of the base training set ($680$, $1{,}360$, and $2{,}040$ subsamples, respectively). Table~\ref{tab:nystrom-image-agg} reports test PSNR and training time for each configuration, evaluated on the held-out $500$-image test set.

Reconstruction quality improves monotonically with subsample size, with PSNR rising from $24.98$~dB at $10\%$ to $26.28$~dB at $30\%$, approaching the full model's $27.21$~dB. At $30\%$ subsampling, the model attains PSNR within about $0.93$~dB of the full Huber(Agg) estimator while reducing training time from $5399.4$s to $753.6$s, a $7.2\times$ speedup; at $10\%$ subsampling, training time drops to $478.4$s, a $11.3\times$ speedup, at the cost of a larger PSNR gap. Hence, the results demonstrate that the Nystr\"om approximation  offers a substantial and controllable trade-off between reconstruction fidelity and computational cost.

\begin{table}[h]
\centering
\caption{Full Huber(Agg) vs.\ Nyström Huber(Agg) for CT image reconstruction.}
\label{tab:nystrom-image-agg}
\begin{tabular}{lrrr}
\toprule
Method & $m$ & PSNR (dB) & Train time (s) \\
\midrule
Full Huber(Agg)         & 6800 & 27.2065 & 5399.373 \\
Nyström Huber(Agg) 10\% & 680  & 24.9803 & 478.420 \\
Nyström Huber(Agg) 20\% & 1360 & 26.0882 & 590.538 \\
Nyström Huber(Agg) 30\% & 2040 & 26.2774 & 753.638 \\
\bottomrule
\end{tabular}
\end{table}

\section{Proof of Auxiliary Results}\label{sec:Auxillary_results}

\begin{proof}[Proof of Lemma \ref{operator-norm-lemma}]

To establish this bound, define the random variable
\[
\xi : \mathcal X \times \mathcal  Y \to \mathcal S_2(\mathcal H, \mathcal Y), 
\qquad
\xi(x,y)
=
\bigl(y-C_*\phi(x)\bigr)
\otimes
(C_\mathcal X+\lambda I)^{-1/2}\phi(x).
\]

By Assumption~\ref{bound-Y-asssumption}, $\|y\|_{\mathcal Y}\le M_{\mathcal Y}$ $\rho$-almost surely, so
$\|y-C_*\phi(x)\|_{\mathcal Y}\le M_{\mathcal Y}+\kappa\|C_*\|_{\mathcal S_2(\mathcal H,\mathcal Y)}=M$.
Hence
\[
  \|\xi(x,y)\|_{\mathcal S_2(\mathcal H,\mathcal Y)}
  = \|y-C_*\phi(x)\|_{\mathcal Y}\,\big\|(C_{\mathcal X}+\lambda I)^{-1/2}\phi(x)\big\|_{\mathcal H}
  \le \frac{M\kappa}{\sqrt{\lambda}} .
\]
Furthermore,
\[
  \mathbb E\big[\|\xi\|^2_{\mathcal S_2(\mathcal H,\mathcal Y)}\big]
  \le M^2\!\int_{\mathcal X}\big\|(C_{\mathcal X}+\lambda I)^{-1/2}\phi(x)\big\|^2_{\mathcal H}\,d\rho_{\mathcal X}(x).
\]
By Lemma~17 of \cite{meunier2024optimal}, this yields
\[
  \mathbb E\big[\|\xi\|^2_{\mathcal S_2(\mathcal H,\mathcal Y)}\big] \le M^2\,\mathcal N(\lambda).
\]
Moreover, $\mathbb E[\xi]=0$ because $\mathbb E[y\mid x]=C_*\phi(x)$, and
$\frac1n\sum_{i\notin S} \xi(x_i,y_i)
 = (\widehat C_{\mathcal Y,\mathcal X}'-C_*\widehat C_{\mathcal X}')(C_{\mathcal X}+\lambda I)^{-1/2}$.

\noindent
Invoking Lemma~\ref{PINELIS:INEQUALITY} for the $n'$ i.i.d.\ observations $(x_i,y_i)$, $i\notin S$,
and using $\frac1n\sum_{i\notin S}=\frac{n'}{n}\cdot\frac{1}{n'}\sum_{i\notin S}$ and $n'\le n$,
we conclude that with probability at least $1-\delta$,
\begin{align*}
\bigl\|
( \widehat{C}_{\mathcal Y,\mathcal X}'-{C_*}\widehat C_{\mathcal X}')\,
(C_\mathcal X+\lambda I)^{-1/2}
\bigr\|_{\mathcal  S_2(\mathcal H, \mathcal Y)}
&\;\leq\;
\frac{n'}{n}\biggl(\frac{4M\kappa}{n'\sqrt{\lambda}}
+ 2M\sqrt{\frac{\mathcal{N}(\lambda)}{n'}}\biggr)
\log\,\left( \frac{2}{\delta} \right)\\
&\;\leq\;
\frac{4M\kappa}{n\sqrt{\lambda}}
\log\,\left( \frac{2}{\delta} \right)
+ 2M
\sqrt{
\frac{\mathcal{N}(\lambda)}{n}
}\log\,\left( \frac{2}{\delta} \right).
\end{align*}
\end{proof}

\begin{proof}[Proof of Lemma \ref{lem:stability-G}]
Throughout this proof we write $\hC:=\widehat C_{\sigma,\lambda}$ and
$\hC':=\widehat 
C_{\sigma,\lambda}'$.

\noindent
Define $\mathcal{R}_{z,\sigma}$ by
\[
\mathcal{R}_{z,\sigma}(C) \;=\; \frac{1}{n}\sum_{i=1}^n
\ell_\sigma\big(y_i - C\phi(x_i)\big), \qquad C\in\Sb.
\]
Since the Huber loss is convex and Fr\'echet differentiable, so is
$\mathcal R_{z,\sigma}$, and the optimality of $\hC$ for
$\mathcal R_{z,\sigma,\lambda}$ gives
$\nabla\mathcal R_{z,\sigma}(\hC)=-2\lambda\hC$. Hence, by convexity,
\[
\mathcal R_{z,\sigma,\lambda}(\hC')-\mathcal R_{z,\sigma,\lambda}(\hC)
\ge\bigl\langle\nabla\mathcal R_{z,\sigma}(\hC),\hC'-\hC\bigr\rangle_{\Sb}
+\lambda\|\hC'\|_{\Sb}^2-\lambda\|\hC\|_{\Sb}^2
=\lambda\|\hC'-\hC\|_{\Sb}^2 .
\]

\noindent
Similarly, $\hC'$ minimizes $\mathcal R_{z,\sigma,\lambda}'$, so the same
argument gives
\[
\mathcal R_{z,\sigma,\lambda}'(\hC)-\mathcal R_{z,\sigma,\lambda}'(\hC')
\ge\bigl\langle\nabla\mathcal R_{z,\sigma}'(\hC'),\hC-\hC'\bigr\rangle_{\Sb}
+\lambda\|\hC\|_{\Sb}^2-\lambda\|\hC'\|_{\Sb}^2
=\lambda\|\hC-\hC'\|_{\Sb}^2 .
\]

\noindent
Setting $\Delta:=\hC'-\hC$ and adding the two inequalities, we obtain
\begin{equation}\label{eq:stab-sum}
2\lambda\|\Delta\|_{\Sb}^2
\le\bigl(\mathcal R_{z,\sigma,\lambda}-\mathcal R_{z,\sigma,\lambda}'\bigr)(\hC')
-\bigl(\mathcal R_{z,\sigma,\lambda}-\mathcal R_{z,\sigma,\lambda}'\bigr)(\hC).
\end{equation}
Since for any $C\in\Sb,$ we have
\[
\bigl(\mathcal R_{z,\sigma,\lambda}-\mathcal R_{z,\sigma,\lambda}'\bigr)(C)
=\frac1n\sum_{i\in S}\ell_\sigma\bigl(y_i-C\phi(x_i)\bigr),
\]
the right-hand side of \eqref{eq:stab-sum} equals
\[
\frac1n\sum_{i\in S}\Bigl[\ell_\sigma\bigl(y_i-\hC'\phi(x_i)\bigr)
-\ell_\sigma\bigl(y_i-\hC\phi(x_i)\bigr)\Bigr].
\]
In each bracket the two arguments differ by $\Delta\phi(x_i)$. Since $\ell_\sigma$ is $2\sigma$-Lipschitz
on $\Y$ and $\|\Delta\phi(x)\|_{\Y}\le\kappa\|\Delta\|_{\Sb}$ for every
$x\in\X$, each bracket is bounded in absolute value by
$2\sigma\kappa\|\Delta\|_{\Sb}$. Consequently,
\[
2\lambda\|\Delta\|_{\Sb}^2\le\frac{2\sigma\kappa|S|}{n}\,\|\Delta\|_{\Sb}.
\]
The claim is trivial if $\Delta=0$; otherwise, dividing by
$2\lambda\|\Delta\|_{\Sb}$ yields
$\|\Delta\|_{\Sb}\le \kappa\sigma|S|/(\lambda n)$.
\end{proof}

\begin{proof}[Proof of Lemma \ref{lem:weighted-stability}]
As in the previous proof, we write $\hC:=\widehat C_{\sigma,\lambda}$ and
$\hC':=\widehat C_{\sigma,\lambda}'$.
Let $r_i:=y_i-\hC\phi(x_i)$ and denote the Huber weights of the sample $z$
by $\eta_i:=\eta_\sigma(r_i)$. Recall that, for every
$r\in\Y$,
\begin{equation}\label{eq:weight-props}
\eta_\sigma(r)=1\ \text{ whenever } \|r\|_{\Y}\le\sigma,
\qquad
\bigl\|\eta_\sigma(r)\,r\bigr\|_{\Y}\le\sigma .
\end{equation}
For $i\notin S$ we have
\begin{equation}\label{eq:residual-relation}
r_i=y_i-\hC'\phi(x_i)-(\hC-\hC')\phi(x_i)=r_i'-(\hC-\hC')\phi(x_i).
\end{equation}
By Lemma~\ref{lem:stability-G},
$\|\hC-\hC'\|_{\Sb}\le \kappa\sigma|S|/(\lambda n)$. Together with conditions (a) and
(b), this gives, for every $i\notin S$,
\[
\|r_i\|_{\Y}
\le\|r_i'\|_{\Y}+\kappa\|\hC-\hC'\|_{\Sb}
\le\frac{\sigma}{2}+\frac{\kappa^2\sigma|S|}{\lambda n}
\le\sigma .
\]
Consequently, by \eqref{eq:weight-props}, $\eta_i=1$ for all $i\notin S$.
Condition (a) also implies that every Huber weight of $\hC'$ on the clean part $z'$
equals one.

We next derive an operator equation for the difference of the two
estimators. The first-order optimality conditions for $\hC$ and $\hC'$ read
\begin{equation}\label{eq:first-order}
\lambda\hC=\frac1n\sum_{i=1}^n \eta_i\,r_i\otimes\phi(x_i),
\qquad
\lambda\hC'=\frac1n\sum_{i\notin S} r_i'\otimes\phi(x_i).
\end{equation}
Fix $i\notin S$. Since $\eta_i=1$, identity
\eqref{eq:residual-relation} yields
\[
\eta_i\,r_i\otimes\phi(x_i)-r_i'\otimes\phi(x_i)
=(r_i-r_i')\otimes\phi(x_i)
=-(\hC-\hC')\bigl(\phi(x_i)\otimes\phi(x_i)\bigr).
\]
Subtracting the two identities in \eqref{eq:first-order} and rearranging,
we obtain
\begin{equation}\label{eq:diff-eq}
(\hC-\hC')\bigl(\widehat C_{\mathcal X}'+\lambda I\bigr)
=\frac1n\sum_{i\in S}\eta_i\,r_i\otimes\phi(x_i).
\end{equation}

We now bound the difference in the norm weighted by
$\widehat C_{\mathcal X}'+\lambda I$, which is self-adjoint and positive. By
\eqref{eq:diff-eq},
\begin{align*}
\bigl\|(\hC-\hC')\bigl(\widehat C_{\mathcal X}'+\lambda I\bigr)^{1/2}\bigr\|_{\Sb}^2
&=\Bigl\langle(\hC-\hC')\bigl(\widehat C_{\mathcal X}'+\lambda I\bigr),\,\hC-\hC'\Bigr\rangle_{\Sb}\\
&=\frac1n\sum_{i\in S}\bigl\langle \eta_i r_i,(\hC-\hC')\phi(x_i)\bigr\rangle_{\Y}\\
&\le\frac1n\sum_{i\in S}\|\eta_i\,r_i\|_{\Y}\,
\sup_{x\in\X}\bigl\|(\hC-\hC')\phi(x)\bigr\|_{\Y}\\
&\le\frac{\sigma|S|}{n}\,\sup_{x\in\X}\bigl\|(\hC-\hC')\phi(x)\bigr\|_{\Y},
\end{align*}
where the last inequality follows from \eqref{eq:weight-props}. The claim follows directly after applying lemma \ref{lem:stability-G}.

\end{proof}

\begin{proof}[Proof of Lemma \ref{lem:operator-bound}]
Set $C_\lambda:=\Cx+\lambda I$, $\lambda':=\lambda n/n'$ and
$C_{\lambda'}:=\Cx+\lambda' I$, and let
\[
\widehat C_{\mathcal X}^{(n')}:=\frac{1}{n'}\sum_{i\notin S}\phi(x_i)\otimes\phi(x_i)
=\frac{n}{n'}\,\widehat C_{\mathcal X}',
\qquad\text{so that}\qquad
\widehat C_{\mathcal X}'+\lambda I=\frac{n'}{n}\bigl(\widehat C_{\mathcal X}^{(n')}+\lambda' I\bigr).
\]
Since the inputs $x_i$, $i\notin S$, are $n'$ i.i.d.\ points with
distribution $\rho_{\mathcal X}$, Lemma~9 of
\cite{holzleitner2026regularizedlearningfunctionaldata}, applied with
$\beta\equiv1$, with $n'$ in place of $n$ and with $\lambda'$ in place of $\lambda$,
gives, with probability at least $1-\delta$,
\[
\bigl\|C_{\lambda'}^{-1/2}(\Cx-\widehat C_{\mathcal X}^{(n')})\bigr\|_{\mathrm{op}}
\le 2\biggl(\frac{2\kappa^2}{\sqrt{\lambda'}\,n'}
+\sqrt{\frac{\kappa^2\mathcal N(\lambda')}{n'}}\biggr)
\log\Bigl(\frac{2}{\delta}\Bigr).
\]
Since  $\lambda' n'=\lambda n$ and
$\mathcal N(\lambda')\le\mathcal N(\lambda)$, which holds because $\lambda'\ge\lambda$, the operator
$D:=C_{\lambda'}^{-1/2}(\Cx-\widehat C_{\mathcal X}^{(n')})C_{\lambda'}^{-1/2}$ then
satisfies
\[
\|D\|_{\mathrm{op}}
\le 2\biggl(\frac{2\kappa^2}{\lambda n}
+\sqrt{\frac{\kappa^2\mathcal N(\lambda)}{\lambda n}}\biggr)
\log\Bigl(\frac{2}{\delta}\Bigr)
\le\frac12
\]
by \eqref{eq:lambda-condition}. Since $D$ is self-adjoint with $\|D\|_{\mathrm{op}}\le\frac12$, we have
$-\frac12 I\preceq D\preceq\frac12 I$, and hence
$\frac12 I\preceq I-D\preceq\frac32 I$. As
$C_{\lambda'}^{-1/2}\bigl(\widehat C_{\mathcal X}^{(n')}+\lambda' I\bigr)C_{\lambda'}^{-1/2}=I-D$,
multiplying on both sides with $C_{\lambda'}^{1/2}$ gives
\[
\frac12\,C_{\lambda'}\;\preceq\;\widehat C_{\mathcal X}^{(n')}+\lambda' I\;\preceq\;\frac32\,C_{\lambda'} .
\]
Multiplying by $n'/n$ and using
$\widehat C_{\mathcal X}'+\lambda I=\frac{n'}{n}\bigl(\widehat C_{\mathcal X}^{(n')}+\lambda' I\bigr)$
and $\frac{n'}{n}C_{\lambda'}=\frac{n'}{n}\Cx+\lambda I$, we obtain
\[
\frac12\Bigl(\frac{n'}{n}\,\Cx+\lambda I\Bigr)\;\preceq\;\widehat C_{\mathcal X}'+\lambda I
\;\preceq\;\frac32\Bigl(\frac{n'}{n}\,\Cx+\lambda I\Bigr).
\]
Since $n'\le n$,
\[
\frac{n'}{n}\,C_\lambda\;\preceq\;\frac{n'}{n}\,\Cx+\lambda I\;\preceq\;C_\lambda ,
\]
and applying the first inequality on the left and the second on the right
yields \eqref{eq:D-half}.

Now set
$A:=C_\lambda^{-1/2}\bigl(\widehat C_{\mathcal X}'+\lambda I\bigr)C_\lambda^{-1/2}$.
By \eqref{eq:D-half}, $A\succeq\frac{n'}{2n}I$, and hence
$\|A^{-1}\|_{\mathrm{op}}\le 2n/n'$. Finally, let
$U:=C_\lambda^{1/2}\bigl(\widehat C_{\mathcal X}'+\lambda I\bigr)^{-1/2}$. Then
$UU^*=C_\lambda^{1/2}\bigl(\widehat C_{\mathcal X}'+\lambda I\bigr)^{-1}C_\lambda^{1/2}=A^{-1}$,
and therefore
\[
\bigl\|\bigl(\widehat C_{\mathcal X}'+\lambda I\bigr)^{-1/2}C_\lambda^{1/2}\bigr\|_{\mathrm{op}}
=\|U^*\|_{\mathrm{op}}=\|UU^*\|_{\mathrm{op}}^{1/2}\le \sqrt{2n/n'} .
\]
\end{proof}

\begin{proof}[Proof of Lemma \ref{lem:condition_a}]
Define $Z_x:\mathcal{H}\to\mathbb{R}^{n'}$, $Z_xh=n^{-1/2}(\langle h,\phi(x_i)\rangle_{\mathcal{H}})_{i\notin S}$,
and $Z_y:\mathbb{R}^{n'}\to\mathcal{Y}$, $Z_y a=n^{-1/2}\sum_{i\notin S} a_i y_i$.
Then $\widehat C_{\mathcal X}'=Z_x^*Z_x$, $\widehat C_{\mathcal Y,\mathcal X}'=Z_yZ_x$, and
$\|Z_y\|_{\mathrm{op}}\le (n^{-1}\sum_{i\notin S}\|y_i\|_{\mathcal{Y}}^2)^{1/2}\le M_{\mathcal Y}$.
Let $\widetilde{C}:=\widehat C_{\mathcal Y,\mathcal X}'(\widehat C_{\mathcal X}'+\lambda I)^{-1}=Z_yZ_x(Z_x^*Z_x+\lambda I)^{-1}$.
By spectral calculus,
$\|Z_x(Z_x^*Z_x+\lambda I)^{-1}\|_{\mathrm{op}}\le\sup_{s\ge 0}\sqrt{s}/(s+\lambda)=1/(2\sqrt{\lambda})$,
so $\|\widetilde{C}\|_{\mathrm{op}}\le M_{\mathcal Y}/(2\sqrt{\lambda})$ and, for every $i\notin S$,
\[
\|y_i-\widetilde{C}\phi(x_i)\|_{\mathcal{Y}}
\le M_{\mathcal Y}+\frac{\kappa M_{\mathcal Y}}{2\sqrt{\lambda}}\le\frac{\sigma}{2}\le\sigma .
\]
Hence $\eta_\sigma=1$ at all residuals of $\widetilde{C}$ on the clean part $z'$, and the
first-order condition of $\mathcal R_{z,\sigma,\lambda}'$, that is, \eqref{star} with the sum
restricted to $i\notin S$, reduces to
$\widetilde{C}\,\widehat C_{\mathcal X}'-\widehat C_{\mathcal Y,\mathcal X}'+\lambda\widetilde{C}=0$, which holds by
definition of $\widetilde{C}$. Since $\mathcal R_{z,\sigma,\lambda}'$ is convex and differentiable
with a unique minimizer, $\widetilde{C}=\widehat C_{\sigma,\lambda}'$.
For the Nystr\"om estimator, one may repeat the argument with $Z_x$ replaced by $Z_xP$, using
$\|P\phi(x)\|_{\mathcal{H}}\le\kappa$.
\end{proof}

\begin{proof}[Proof of Lemma \ref{thm:nys-stability}]
The proofs of Lemmas~\ref{lem:stability-G} and~\ref{lem:weighted-stability}
involve the feature map only through the bound
$\|\phi(x)\|_{\mathcal H}\le\kappa$, and the output space only through the
fact that it contains $y_1,\dots,y_n$. Hence both lemmas apply to the pair
$(\widehat C_{m,\sigma,\lambda},\widehat C_{m,\sigma,\lambda}')$, with $\phi$,
$\mathcal H$ and $\mathcal Y$ replaced by $P\phi$, $\mathcal H_m$ and
$\tilde{\mathcal Y}$. This gives the first
claim. Moreover, since
$\frac1n\sum_{i\notin S}P\phi(x_i)\otimes P\phi(x_i)=P\widehat C_{\mathcal X}'P$, it
gives, under \textup{(a$'$)} and \textup{(b)},
\begin{equation}\label{eq:nys-weighted}
\bigl\|(\widehat C_{m,\sigma,\lambda}-\widehat C_{m,\sigma,\lambda}')
\bigl(P\widehat C_{\mathcal X}'P+\lambda I\bigr)^{1/2}\bigr\|_{\mathcal S_2(\mathcal H,\mathcal Y)}
\le\frac{\kappa\sigma}{\sqrt{\lambda}}\cdot\frac{|S|}{n}.
\end{equation}
To pass to the $L^2(\rho_{\mathcal X},\mathcal Y)$ norm, we recall from
Lemma~8 of \cite{less_is_more} that, for every bounded, positive, self-adjoint
operator $A$ on $\mathcal H$,
\begin{equation}\label{eq:nys-rudi}
\bigl\|(A+\lambda I)^{1/2}P\,(PAP+\lambda I)^{-1}P\,(A+\lambda I)^{1/2}\bigr\|_{\mathrm{op}}\le 1 .
\end{equation}
Indeed, if $V:\operatorname{ran}P\to\mathcal H$ denotes the inclusion, then
$P(PAP+\lambda I)^{-1}P=V(V^*AV+\lambda I)^{-1}V^*$. With
$Z:=(A+\lambda I)^{1/2}V$ we have $Z^*Z=V^*AV+\lambda I$, so the operator in
\eqref{eq:nys-rudi} equals $Z(Z^*Z)^{-1}Z^*$, which is an orthogonal
projection. Since
$\widehat C_{m,\sigma,\lambda}-\widehat C_{m,\sigma,\lambda}'
=(\widehat C_{m,\sigma,\lambda}-\widehat C_{m,\sigma,\lambda}')P$ and $P$
commutes with $P\widehat C_{\mathcal X}'P$,
\begin{align*}
\|\widehat F_{m,\sigma,\lambda}-\widehat F_{m,\sigma,\lambda}'\|_{L^2(\rho_{\mathcal X},\mathcal Y)}
&=\bigl\|(\widehat C_{m,\sigma,\lambda}-\widehat C_{m,\sigma,\lambda}')\,C_{\mathcal X}^{1/2}\bigr\|_{\mathcal S_2(\mathcal H,\mathcal Y)}\\
&\le\bigl\|(\widehat C_{m,\sigma,\lambda}-\widehat C_{m,\sigma,\lambda}')
\bigl(P\widehat C_{\mathcal X}'P+\lambda I\bigr)^{1/2}\bigr\|_{\mathcal S_2(\mathcal H,\mathcal Y)}\\
&\qquad\times
\bigl\|\bigl(P\widehat C_{\mathcal X}'P+\lambda I\bigr)^{-1/2}P\bigl(\widehat C_{\mathcal X}'+\lambda I\bigr)^{1/2}\bigr\|_{\mathrm{op}}\\
&\qquad\times
\bigl\|\bigl(\widehat C_{\mathcal X}'+\lambda I\bigr)^{-1/2}(C_{\mathcal X}+\lambda I)^{1/2}\bigr\|_{\mathrm{op}}\,
\bigl\|(C_{\mathcal X}+\lambda I)^{-1/2}C_{\mathcal X}^{1/2}\bigr\|_{\mathrm{op}} .
\end{align*}
The first factor is bounded by \eqref{eq:nys-weighted}. The square of the
second factor is the left-hand side of \eqref{eq:nys-rudi} with
$A=\widehat C_{\mathcal X}'$, so this factor is at most $1$. By
Lemma~\ref{lem:operator-bound}, the third factor is at most $\sqrt{2n/n'}$
with probability at least $1-\delta$, and the last factor is at most $1$.
\end{proof}

\begin{proof}[Proof of Lemma \ref{lem:nys-subsamples}]
 The clean inputs $x_i$, $i\notin S$, are
i.i.d.\ with distribution $\rho_{\mathcal X}$, and $J$ is independent of $z$.
Hence,  the $m'$ clean subsamples $x_j$, $j\in J'$, are
i.i.d.\ with distribution $\rho_{\mathcal X}$. The proof of
Lemma~\ref{lem:proj-bound} (Lemma~6 of \cite{less_is_more}) uses the
subsamples only through this fact and, via Proposition~8 of
\cite{less_is_more}, requires $\lambda\le\|C_{\mathcal X}\|_{\mathrm{op}}$.
Applying it to the $m'$ clean subsamples conditionally on $J$, we find that the probability that \eqref{eq:nys-mprime} holds while
$\|(I-P_c)(C_{\mathcal X}+\lambda I)^{1/2}\|_{\mathrm{op}}^2>3\lambda$ is at most
$\delta$. Since
$\operatorname{ran}P_c\subseteq\operatorname{ran}P$, we have $I-P\preceq I-P_c$,
and therefore
\begin{align*}
\bigl\|(I-P)(C_{\mathcal X}+\lambda I)^{1/2}\bigr\|_{\mathrm{op}}^2
\leq \bigl\|(I-P_c)(C_{\mathcal X}+\lambda I)^{1/2}\bigr\|_{\mathrm{op}}^2 .
\end{align*}
Hence the probability that \eqref{eq:nys-mprime} holds while
\eqref{eq:nys-proj-bound} fails is at most $\delta$.

It remains to prove the second statement. The count
$m''=\sum_{j\in J}\mathbf 1\{j\in S\}$ depends on the subsampling only. As $J$
is a uniformly random subset of $\{1,\dots,n\}$ of size $m$, $m''$ is the sum
of $m$ values drawn without replacement from the population
$\bigl(\mathbf 1\{i\in S\}\bigr)_{i=1}^n\subset\{0,1\}$, whose mean is
$n''/n\le1/4$. Hoeffding's inequality for sampling without replacement
\cite{hoeffding1963} gives
\[
\mathbb P\Bigl(m'\le\frac m2\Bigr)=\mathbb P\Bigl(m''\ge\frac m2\Bigr)
\le\mathbb P\Bigl(m''\ge m\Bigl(\frac{n''}{n}+\frac14\Bigr)\Bigr)
\le e^{-m/8}\le\frac\delta2 ,
\]
because \eqref{eq:nys-m-lemma} and
$\lambda\le\|C_{\mathcal X}\|_{\mathrm{op}}\le\kappa^2$ imply
$m\ge134\log(8/\delta)$. If $m'>m/2$, then \eqref{eq:nys-m-lemma} gives
\eqref{eq:nys-mprime} with $\delta/2$ in place of $\delta$. By the first
statement, applied with $\delta/2$ in place of $\delta$, the probability that
$m'>m/2$ while \eqref{eq:nys-proj-bound} fails is therefore at most
$\delta/2$. Together with $\mathbb P(m'\le m/2)\le\delta/2$, this shows that
\eqref{eq:nys-proj-bound} holds with probability at least $1-\delta$.
\end{proof}

\section{ Declaration of generative AI and AI-assisted technologies in the manuscript preparation process}

During the preparation of this work, the authors used Claude Opus 5.6
(Anthropic, 2026) for two limited purposes. First, it was used to
improve the grammar, clarity, and readability of the manuscript text.
Second, in the numerical experiments,
Claude Opus 5.6 was used to assist in debugging and checking code written
by the authors; it was not used to generate the code, the numerical
results, or their interpretation. No other AI tools were used at any
stage of this work. 
After each use of the tool, the authors carefully reviewed,
edited, and verified the output, and take full responsibility for the
content of the article.

\section*{ACKNOWLEDGMENT}

Vaibhav Silmana thanks the University Grants Commission (UGC), Government of India, for its financial assistance (Student ID. 221610001628).

\bibliographystyle{abbrv}\bibliography{ref} 

\end{document}